\documentclass[12pt]{article}
\usepackage[a4paper,margin=25mm]{geometry}
\usepackage{amsmath,amssymb,amsthm}
\usepackage[mathscr]{eucal}
\usepackage{xcolor}
\usepackage{hyperref}
\usepackage{enumerate}
\usepackage{array}
\usepackage{mathtools}
\usepackage{cite}
\usepackage{tikz}
\usetikzlibrary{arrows.meta,positioning}

\newtheorem{theorem}{Theorem}
\newtheorem{proposition}[theorem]{Proposition}
\newtheorem{corollary}[theorem]{Corollary}
\newtheorem{lemma}[theorem]{Lemma}

\theoremstyle{definition}
\newtheorem{definition}[theorem]{Definition}
\newtheorem{conjecture}[theorem]{Conjecture}
\newtheorem{remark}[theorem]{Remark}
\newtheorem{assumption}[theorem]{Assumption}

\numberwithin{theorem}{section}
\numberwithin{equation}{section}

\DeclareMathOperator{\Aut}{Aut}
\DeclareMathOperator{\Sym}{Sym}
\DeclareMathOperator{\dist}{dist}
\DeclareMathOperator{\supp}{supp}
\DeclareMathOperator{\motion}{motion}
\DeclareMathOperator{\tr}{tr}

\title{Motion of primitive coherent configurations}
\author{Bohdan Kivva\thanks{Email: \texttt{bkivva@gmail.com}. This work was carried out independently of the author's industry employment; the views expressed and any errors are solely those of the author and do not represent his employer.}}

\begin{document}
\maketitle

\begin{abstract}
We prove that every primitive coherent configuration (PCC) $\mathfrak{X}$ of rank $r\ge3$ on $n\ge3$ vertices that is not a \emph{Cameron sandwich}---an association scheme lying between $\mathfrak{J}(m,k)^{\otimes\ell}$ and the Cameron scheme of $S_m^{(k)}\wr S_\ell$---satisfies
\[\motion(\mathfrak{X})\ge\gamma_r\,n\quad(\text{for }n>n_0(r))\qquad\text{and}\qquad \motion(\mathfrak{X})\ge n / \exp\!\big(13\sqrt{\ln n}\big),\]
where $\gamma_r=10^{-16}r^{-9}$. This establishes the fixed-rank case of Babai's motion conjecture \cite{Babai-Tucker} (as revised by Eberhard \cite{Eberhard-sandwich}), together with a uniform near-linear bound for arbitrary rank. Prior to this work, only the cases of rank~$3$ \cite{Babai-str-reg} and rank~$4$ \cite{kivva-rank4}, as well as distance-regular graphs \cite{kivva-geometric,Pyber-Skresanov,Kramer26}, had been resolved.

Via Wielandt's theorem, we obtain the corresponding bounds on the alternating thickness $\theta(\Aut(\mathfrak{X}))$ of every non-sandwich PCC:
\[\theta(\Aut(\mathfrak{X}))=O(r^9\log n) \qquad\text{and}\qquad \theta(\Aut(\mathfrak{X}))\le\exp\!\big(O(\sqrt{\ln n})\big).\]
This resolves the $n^\varepsilon$ form of Babai's Thickness Conjecture \cite{Babai-str-reg-2} (with Eberhard's revision) for every $\varepsilon>0$, and confirms Babai's stronger polylogarithmic thickness conjecture \cite{Babai-ICM} for every fixed rank. Specialized to orbital configurations, these results yield the corresponding motion and thickness bounds for primitive permutation groups without using the classification of finite simple groups.

Along the way, we develop several tools of independent interest, including a rank-free local spectral approximation for homogeneous coherent configurations, a distinguishing-from-multiplicity bound, and a harmonic fission theorem for product systems.
\end{abstract}

\tableofcontents

\section{Introduction}\label{sec-results}

\subsection{The problem and main results}

Coherent configurations form a natural combinatorial relaxation of permutation groups. For a permutation group $G\le\Sym(V)$, the orbits of its induced action on $V\times V$ (the \emph{orbitals} of $G$) form a Schurian coherent configuration $\mathfrak{X}(G)$. General coherent configurations (Definition~\ref{def-cc}) -- abstracted from permutation groups by Schur \cite{Schur33}, Weisfeiler and Leman \cite{WL68}, and Higman \cite{Higman75} (see also \cite{Chen-Ponomarenko}) -- are defined in terms of combinatorial intersection equations satisfied by orbitals, without assuming an underlying group action. For instance, a primitive coherent configuration (PCC) of rank~$3$ is equivalent to a strongly regular graph or a doubly regular tournament.

The relationship between permutation groups and coherent configurations lies at the heart of Babai's \emph{Symmetry vs. Regularity} program \cite{Babai-annals,Babai-str-reg-2,Babai-ICM}. While global symmetry (the action of an automorphism group) always entails local regularity (uniform intersection parameters), the converse fails: strong combinatorial regularity severely restricts the possible automorphisms and rarely allows for large automorphism groups.

To quantify symmetry for a configuration $\mathfrak{X}$ on $n$ vertices, we study three parameters of its automorphism group $\Aut(\mathfrak{X})$: 
 \begin{itemize}\setlength{\itemsep}{2pt}\setlength{\parskip}{0pt}
    \item the \emph{order} $|\Aut(\mathfrak{X})|$;
    \item the $\text{\emph{motion}}(\mathfrak{X})$, the minimum number of vertices moved by a non-identity
    automorphism \cite{RS-motion} (the minimal degree of $\Aut(\mathfrak{X})$; $\motion(\mathfrak{X})=\infty$ if
    $\Aut(\mathfrak{X})$ is trivial);
    \item the \emph{thickness} $\theta(\Aut(\mathfrak{X}))$, the largest integer $t$ such that the alternating group
    $A_t$ is involved in $\Aut(\mathfrak{X})$ as a section \cite{Babai-str-reg-2,Babai-ICM}.
    \end{itemize}
Thickness is the central group-theoretic parameter in Luks's and Babai's Graph Isomorphism framework \cite{Babai-GI,Babai-ICM} (controlling the orders of primitive permutation groups via the Babai--Cameron--P\'alfy bound \cite{BCP82}), and is bounded in terms of motion by Wielandt~\cite{Wielandt}.

For primitive permutation groups, strong order and motion bounds were established via CFSG. Writing $S_m^{(k)}$ for $S_m$ acting on $k$-subsets of an $m$-set, a primitive group $G$ with $(A_m^{(k)})^\ell\le G\le S_m^{(k)}\wr S_\ell$ in product action is a \emph{Cameron group} (its orbital configuration is a \emph{Cameron scheme}, specializing to Johnson schemes $\mathfrak{J}(m,k)$ for $\ell=1$ and Hamming schemes $\mathfrak{H}(\ell,m)$ for $k=1$). Cameron \cite{Cameron} classified the large primitive groups, and Mar\'oti \cite{Maroti} proved that every primitive group of degree $n>24$ other than a Cameron group has order at most $n^{1+\lfloor\log_2 n\rfloor}$; meanwhile, Liebeck and Saxl \cite{Liebeck-Saxl} (improving Liebeck \cite{Liebeck}, and later sharpened to $n/2$ with explicit extra exceptions by Guralnick and Magaard~\cite{Guralnick-Magaard}) proved that every such group has minimal degree at least $n/3$. 

Babai \cite{Babai-annals,Babai-str-reg,Babai-str-reg-2,Babai-ICM} conjectured that combinatorial analogues of these results hold for PCCs.

To state the conjectures and our main results, we first recall a few definitions, following the terminology of \cite{Babai-annals,Babai-GI}.

\begin{definition}\label{def-cc}
A \emph{coherent configuration} $\mathfrak{X}=(V,c)$ of rank $r$ on a finite vertex set $V$ is given by a surjective coloring map $c:V\times V\to\{0,1,\ldots,r-1\}$ (partitioning $V\times V$ into non-empty relations $R_i=\{(u,v):c(u,v)=i\}$, called \emph{colors}) such that:
\begin{enumerate}
\item $c(v,v)\ne c(u,w)$ for all $v,u,w\in V$ with $u\ne w$ (the diagonal is a union of colors);
\item for every $i<r$, there is a reverse color $i^*<r$ such that $c(u,v)=i\iff c(v,u)=i^*$ (i.e.\ $R_{i^*}=R_i^*$);
\item for all $i,j,t<r$, the number $p^t_{i,j}$ of vertices $w\in V$ with $c(u,w)=i$ and $c(w,v)=j$ depends only on $t=c(u,v)$.
\end{enumerate}
The digraphs $X_i=(V,R_i)$ are the \emph{constituents} (called \emph{undirected} if $i=i^*$ and \emph{oriented} if $i\ne i^*$), and the $p^t_{i,j}$ are the \emph{intersection numbers}. The configuration is \emph{homogeneous} if the diagonal is a single color, which we always label $0$; in this case each $X_i$ is regular of out- and in-degree $k_i$. A homogeneous configuration is \emph{primitive} if every non-diagonal constituent is strongly connected (equivalently, the symmetrized graph $X_{i,i^*}=(V,R_i\cup R_{i^*})$ is connected for every $i\ne0$). It is an \emph{association scheme} if every color is undirected ($i=i^*$ for all $i$).
\end{definition}

Babai originally suggested that, for coherent configurations, the natural family of exceptions with large order (or small motion) is the class of Cameron schemes. However, Eberhard \cite{Eberhard-sandwich} constructed non-Schurian primitive Hamming sandwiches ($k=1$ in Def.~\ref{def-E}) with at least $\exp(n^{1/8})$ automorphisms, showing that the exceptional class in Babai's conjectures must contain the  \emph{Cameron sandwiches}.

\begin{definition}\label{def-E}
For integers $k,\ell\ge1$ and $m\ge2k$, let $\mathfrak{J}(m,k)$ denote the Johnson scheme on $\binom{[m]}{k}$, let $\mathfrak{K}(m,k,\ell):=\mathfrak{J}(m,k)^{\otimes\ell}$ be its $\ell$-fold tensor power on $\binom{[m]}{k}^\ell$, and let $\mathfrak{C}(m,k,\ell)$ be the \emph{Cameron scheme}, obtained by fusing the colors of $\mathfrak{K}(m,k,\ell)$ into $S_\ell$-orbits. A \emph{Cameron sandwich} \cite{Eberhard-sandwich} with parameters $(m,k,\ell)$ is an association scheme $\mathfrak{X}$ satisfying $\mathfrak{K}(m,k,\ell)\preceq\mathfrak{X}\preceq\mathfrak{C}(m,k,\ell)$, where $\preceq$ denotes refinement of colorings.
\end{definition}

Every Cameron sandwich is a fusion of $\mathfrak{K}(m,k,\ell)$, so its automorphism group contains $S_m^\ell$ and its motion is $O(kn/m)$. 

\begin{conjecture}[Babai's order conjecture {\cite[\S7]{Babai-str-reg-2}}; revised by Eberhard \cite{Eberhard-sandwich}]\label{conj-order}
For every $\varepsilon>0$ there exists $n(\varepsilon)$ such that every PCC $\mathfrak{X}$ on $n\ge n(\varepsilon)$ vertices with $|\Aut(\mathfrak{X})|\ge\exp(n^\varepsilon)$ is a Cameron sandwich.
\end{conjecture}

\begin{conjecture}[Babai's thickness conjecture {\cite[\S7]{Babai-str-reg-2}}; revised by Eberhard \cite{Eberhard-sandwich}]\label{conj-thickness}
For every $\varepsilon>0$ there exists $n(\varepsilon)$ such that every PCC $\mathfrak{X}$ on $n\ge n(\varepsilon)$ vertices with $\theta(\Aut(\mathfrak{X}))\ge n^\varepsilon$ is a Cameron sandwich.
\end{conjecture}

\begin{conjecture}[Babai's motion conjecture {\cite{kivva-rank4}, \cite[Conj.~16.1]{Babai-Tucker}}; revised by Eberhard \cite{Eberhard-sandwich}]\label{conj-sandwich}
There exists an absolute constant $c>0$ such that every PCC $\mathfrak{X}$ on $n$ vertices either satisfies $\motion(\mathfrak{X})\ge cn$ or is a Cameron sandwich.
\end{conjecture}

Stronger forms of Conjectures~\ref{conj-order} and~\ref{conj-thickness}, stated in \cite[Conj.~12.1]{Babai-ICM} (and revised to Cameron sandwiches following \cite{Eberhard-sandwich}), ask for $\exp(\mathrm{polylog}(n))$ for the order and $\mathrm{polylog}(n)$ for the thickness.

Our first main theorem establishes the fixed-rank (and bounded-diameter) case of Conjecture~\ref{conj-sandwich} for every $r\ge3$. Note that every constituent of a PCC of rank $r$ has diameter at most $r-1$ (Lemma~\ref{lem-walk}).

\begin{theorem}\label{thm-main}
Let $d\ge2$, $\gamma(d)=10^{-16}d^{-9}$, and $n_0(d)=(10^{15}d^8+1)^2$. Let $\mathfrak{X}$ be a PCC of rank $r\ge3$ on $n\ge n_0(d)$ vertices such that every non-diagonal symmetrized constituent $X_{i,i^*}$ has undirected diameter at most $d$. Then either
\[\motion(\mathfrak{X})\ge\gamma(d)\,n,\]
or $\mathfrak{X}$ is a primitive Cameron sandwich with parameters $(m,k,\ell)$ satisfying $2\le k\ell\le d$.
\end{theorem}

Theorem~\ref{thm-main} already yields $\motion(\mathfrak{X})\ge\Omega(n/(\log n)^{9C})$ whenever every constituent has polylogarithmic diameter $d\le(\log n)^C$, and nontrivial bounds up to $d\lesssim n^{1/16}$. Our second main theorem removes the diameter assumption.

\begin{theorem}\label{thm-uniform}
Let $\mathfrak{X}$ be a PCC of rank $r\ge3$ on $n\ge3$ vertices. Then either
\[\motion(\mathfrak{X})\ge\exp\!\big(-13\sqrt{\ln n}\big)\,n,\]
or $\mathfrak{X}$ is a primitive Cameron sandwich with parameters $(m,k,\ell)$ satisfying $2\le k\ell\le\log_2 n$.
\end{theorem}

By Wielandt's theorem \cite{Wielandt} (see also \cite{Babai-annals}), any permutation group of degree $n$ with minimal degree at least $\gamma n$ has thickness $O(\gamma^{-1}\log n)$. Combining this with Theorems~\ref{thm-main} and~\ref{thm-uniform} immediately yields the following thickness bounds.

\begin{theorem}\label{thm-thickness}
Let $\mathfrak{X}$ be a PCC on $n\ge3$ vertices that is not a Cameron sandwich. Then
\begin{enumerate}
\item[(a)] $\theta(\Aut(\mathfrak{X}))\le\exp\!\big(O(\sqrt{\ln n})\big)$.
\item[(b)] If $\mathfrak{X}$ has rank $r$, then $\theta(\Aut(\mathfrak{X}))=O(r^9\log n)$.
\end{enumerate}
\end{theorem}

In particular, Theorem~\ref{thm-thickness}(a) resolves Conjecture~\ref{conj-thickness}, while Theorem~\ref{thm-thickness}(b) confirms the stronger polylogarithmic thickness conjecture \cite[Conj.~12.1(a)]{Babai-ICM} for every fixed rank. 

Specialized to orbital configurations of primitive permutation groups, Theorems~\ref{thm-main}, \ref{thm-uniform}, and~\ref{thm-thickness} yield the corresponding motion and thickness bounds without using CFSG.

\begin{remark}
While the Babai--Cameron--P\'alfy theorem \cite{BCP82} bounds the order of a \emph{primitive} permutation group in terms of its thickness ($|G|\le n^{f(\theta(G))}$, via CFSG), this does not deduce Conjecture~\ref{conj-order} from Theorem~\ref{thm-thickness} for general (non-Schurian) PCCs: the automorphism group $\Aut(\mathfrak{X})$ of a non-Schurian PCC need not be primitive (or even transitive), and non-primitive permutation groups of bounded thickness can have exponential order. For instance, a Sylow $2$-subgroup of $S_n$ is solvable yet has order $2^{n-1}$ when $n$ is a power of $2$. Thus Conjecture~\ref{conj-order} remains open for general PCCs.
\end{remark}

For the classical family of \emph{translation schemes}, coherent configurations on a finite abelian group $G$ whose color $c(x,y)$ depends only on $y-x$, replacing the general ball-covering inequality with Macaulay's theorem yields a polylogarithmic bound.

\begin{theorem}\label{thm-translation}
Let $\mathfrak{X}$ be a primitive translation scheme of rank $r\ge3$ on $n\ge e^{180}$ vertices. Then either
\[\motion(\mathfrak{X})\ge 10^{-22}\,\frac{n}{(\log_2 n)^9}\]
and hence $\theta(\Aut(\mathfrak{X}))=O((\log n)^{10})$, or $\mathfrak{X}$ is a primitive Cameron sandwich with parameters $(m,k,\ell)$ satisfying $2\le k\ell\le\log_2 n$.
\end{theorem}

In particular, Theorem~\ref{thm-translation} confirms Babai's stronger polylogarithmic thickness conjecture \cite[Conj.~12.1(a)]{Babai-ICM} unconditionally for all primitive translation schemes.

\subsection{Prior results}

Without CFSG, and for general (possibly non-Schurian) PCCs, earlier results on Babai's conjectures fall into four lines of work:
\begin{itemize}
\item \emph{Automorphism group order of PCCs.} Babai \cite{Babai-annals} proved that every non-trivial PCC on $n$ vertices satisfies $|\Aut(\mathfrak{X})|\le\exp(4\sqrt n\log^2 n)$, yielding an elementary proof of a nearly sharp bound on the order of uniprimitive groups. Sun and Wilmes \cite{Sun-Wilmes} proved that configurations with at least $\exp(n^\varepsilon)$ automorphisms ($\varepsilon>1/3$) are Cameron schemes (specifically, triangular or lattice graphs). Fusions of tensor powers of Johnson schemes (the exceptional schemes of Section~\ref{sec-fis}) were classified for large $m$ by Eberhard and Muzychuk~\cite{Eberhard-Muzychuk}.
\item \emph{Automorphism group order of strongly regular graphs.} In rank~$3$, Chen, Sun and Teng \cite{Chen-Sun-Teng} proved that non-trivial, non-graphic strongly regular graphs have fewer than $\exp(n^\varepsilon)$ automorphisms for $\varepsilon>9/37$, and Babai, Chen, Sun, Teng and Wilmes~\cite{BCSTW13} reached $\varepsilon>1/5$ (using Neumaier's claw bound~\cite{Neumaier79} for the geometric regime). Very recently, Dbouk, Germany, Mouawad and Najem~\cite{DGMN26} and independently Novotn\'y~\cite{Novotny26} resolved Conjecture~\ref{conj-order} (and its stronger quasipolynomial form) for strongly regular graphs with the sharp bound $|\Aut(G)|\le n^{O(\log n)}$ and Weisfeiler--Leman dimension $\Theta(\log n)$.
\item \emph{Motion of PCCs.} In rank~$3$, Babai \cite{Babai-str-reg,Babai-str-reg-2} proved that a strongly regular graph on $n\ge29$ vertices has motion at least $n/8$ unless it or its complement is a triangular graph $T(s)$ (i.e.\ $\mathfrak{J}(s,2)$), a lattice graph $L_2(s)$ (i.e.\ $\mathfrak{H}(2,s)$), or a disjoint union of equal cliques; doubly regular tournaments have motion at least $n/4$ \cite[Thm.~4.1]{Babai-annals}. In rank~$4$, the author \cite{kivva-rank4} proved that a PCC has linear motion unless it is $\mathfrak{J}(m,3)$ or $\mathfrak{H}(3,m)$.
\item \emph{Motion of distance-regular graphs.} For distance-regular graphs of bounded diameter $d$, the motion is linear outside Johnson, Hamming, and crown graphs \cite{kivva-drg,kivva-geometric}; Pyber and Skresanov \cite{Pyber-Skresanov} improved the diameter dependence to $\Omega(n/d^6)$ and obtained the diameter-uniform bound $\Omega(n/(\log n)^6)$, and Kramer~\cite{Kramer26} recently proved the linear uniform bound $n/20$.
\end{itemize}

\subsection{Proof strategy and organization}

Our overall strategy follows the same broad architecture as the rank-$3$ and rank-$4$ proofs~\cite{Babai-str-reg,kivva-rank4}: reducing via distinguishing numbers to a dominant color, approximating the spectral gap of its sparse complement, extracting a canonical clique geometry, and classifying the resulting geometric configurations. In general rank $r\ge5$, however, arbitrary color interactions preclude rank-specific case analysis, proper fissions of Cameron sandwiches appear for the first time, and removing the diameter bound requires a separate uniform reduction. Table~\ref{tab-rank4} outlines how each stage aligns with its counterpart in the rank-$4$ proof~\cite{kivva-rank4} and which additional ingredients are required.

\begin{table}[ht]
\centering
\scriptsize
\renewcommand{\arraystretch}{1.2}
\begin{tabular}{@{}>{\raggedright\arraybackslash}p{2.5cm}>{\raggedright\arraybackslash}p{5.1cm}>{\raggedright\arraybackslash}p{7.4cm}@{}}
\hline
\textbf{Stage} & \textbf{Rank~$4$ \cite{kivva-rank4}} & \textbf{General rank (this paper)} \\
\hline
1. Distinguishing-number reduction & $D(u,v)$ averaging + $\operatorname{diam}\le3$ $\Rightarrow$ dominant color~$3$, $p^3_{i,j}\le\varepsilon k_i$ \cite[Lem.~4.3]{kivva-rank4} & Bounded diameter~$d$: same averaging (Lem.~\ref{lem-cc-dominant}); Arbitrary diameter: distinguishing-from-multiplicity + isoperimetry + ball covering (\S\ref{sec-uniform-tools}) \\
2. Spectral gap approximation & Perturb cubic characteristic polynomial of $A_\Gamma$ \cite[Props.~3.2--3.3]{kivva-rank4} $\Rightarrow$ $\xi(\Gamma)\lesssim K/2$ & Local spectral approximation on regular rep.\ (Lem.~\ref{lem-cc-spectral}) + level-set quadratic-form bound (Lem.~\ref{lem-layer}) + clique-block expansion (Thm.~\ref{thm-outblocks}) \\
3. Clique geometry & Metsch's theorem \cite{Metsch} + rank-$4$ intersection-number casework & Equalization of $\lambda_i$ (\S\ref{sec-small}) and neighborhood decomposition into maximal cliques (\S\ref{sec-large}) $\Rightarrow$ $p$-subset encoding (Thm.~\ref{thm-extract}) \\
4. Geometric DRG / product system & Reduction to geometric distance-regular graphs of diameter~$3$ \cite{kivva-geometric,BCN} $\Rightarrow\mathfrak{J}(m,3),\mathfrak{H}(3,m)$ & Spectral rigidity $F_1\mathcal{A}F_1=\mathbb{R}F_1$ (Thm.~\ref{thm-corner}) $\Rightarrow$ full replacement (Thm.~\ref{thm-frozen}), constant replacement count~$\sigma$ (Thm.~\ref{thm-sigma}), link rigidity (Thm.~\ref{thm-nomix}) $\Rightarrow\binom{[m]}{k}^\ell$ \\
5. Fissions & Absent in ranks $\le4$ (every exception is a Cameron scheme) & Cameron sandwich characterization (Prop.~\ref{prop-E}) + low-degree harmonic vanishing \& centrality of $F_1$ (Thms.~\ref{thm-nc-F1}--\ref{thm-fis}) \\
\hline
\end{tabular}
\caption{Correspondence between the rank-$4$ proof \cite{kivva-rank4} and the general-rank methods of this paper.}\label{tab-rank4}
\end{table}

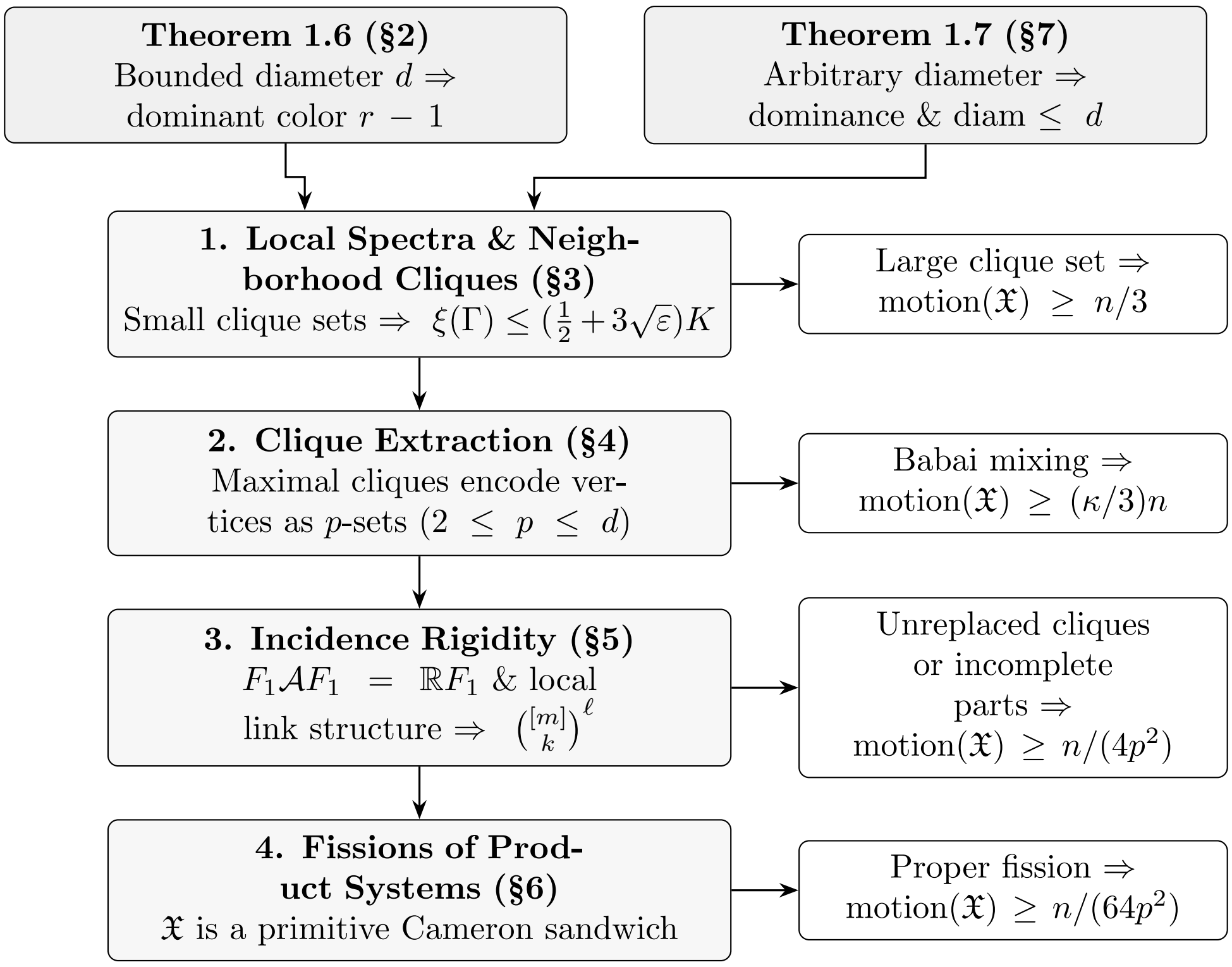
\begin{figure}[ht]
\centering
\begin{tikzpicture}[
  node distance=5.5mm and 7mm,
  stage/.style={draw, rounded corners=3pt, align=center, font=\footnotesize, inner sep=4.5pt, fill=gray!6, text width=6.2cm},
  entry/.style={draw, rounded corners=3pt, align=center, font=\footnotesize, inner sep=4pt, fill=gray!12, text width=5.6cm},
  exit/.style={draw, rounded corners=3pt, align=center, font=\footnotesize, inner sep=4pt, fill=white, text width=4.2cm},
  arr/.style={-{Stealth[length=2mm]}, semithick}
]
  \node[entry] (eA) {\textbf{Theorem~\ref{thm-main} (\S\ref{sec-prelim})}\\Bounded diameter $d$ $\Rightarrow$ dominant color $r-1$};
  \node[entry, right=8mm of eA] (eB) {\textbf{Theorem~\ref{thm-uniform} (\S\ref{sec-uniform-tools})}\\Arbitrary diameter $\Rightarrow$ dominance \& diam $\le d$};

  \node[stage, below=7mm of eA, xshift=1.4cm] (s1) {\textbf{1. Local Spectra \& Neighborhood Cliques (\S\ref{sec-dominant})}\\Small clique sets $\Rightarrow\ \xi(\Gamma)\le(\frac12+3\sqrt\varepsilon)K$};
  \node[exit, right=of s1] (x1) {Large clique set $\Rightarrow$\\$\motion(\mathfrak{X})\ge n/3$};

  \node[stage, below=of s1] (s2) {\textbf{2. Clique Extraction (\S\ref{sec-extract})}\\Maximal cliques encode vertices as $p$-sets ($2\le p\le d$)};
  \node[exit, right=of s2] (x2) {Babai mixing $\Rightarrow$\\$\motion(\mathfrak{X})\ge(\kappa/3)n$};

  \node[stage, below=of s2] (s3) {\textbf{3. Incidence Rigidity (\S\ref{sec-ps})}\\$F_1\mathcal{A}F_1=\mathbb{R}F_1$ \& local link structure $\Rightarrow\binom{[m]}{k}^\ell$};
  \node[exit, right=of s3] (x3) {Unreplaced cliques or incomplete\\parts $\Rightarrow\ \motion(\mathfrak{X})\ge n/(4p^2)$};

  \node[stage, below=of s3] (s4) {\textbf{4. Fissions of Product Systems (\S\ref{sec-fis})}\\$\mathfrak{X}$ is a primitive Cameron sandwich};
  \node[exit, right=of s4] (x4) {Proper fission $\Rightarrow$\\$\motion(\mathfrak{X})\ge n/(64p^2)$};

  \draw[arr] (eA.south) -- ++(0,-3.5mm) -| ([xshift=-1.2cm]s1.north);
  \draw[arr] (eB.south) -- ++(0,-3.5mm) -| ([xshift=1.2cm]s1.north);
  \draw[arr] (s1) -- (x1);
  \draw[arr] (s1) -- (s2);
  \draw[arr] (s2) -- (x2);
  \draw[arr] (s2) -- (s3);
  \draw[arr] (s3) -- (x3);
  \draw[arr] (s3) -- (s4);
  \draw[arr] (s4) -- (x4);
\end{tikzpicture}
\caption{Structure of the proofs of Theorems~\ref{thm-main} and~\ref{thm-uniform}. Non-dominant configurations yield motion $\ge\frac{\varepsilon}{2d}n$ (Lemma~\ref{lem-cc-dominant}) or the uniform bound of Theorem~\ref{thm-nondom-uniform}; each subsequent stage either yields an explicit linear motion bound (right) or passes a richer combinatorial structure to the next stage (down).}\label{fig-pipeline}
\end{figure}

Figure~\ref{fig-pipeline} summarizes the logical flow of the proof across the four main stages in the bounded-diameter regime (Sections~\ref{sec-dominant}--\ref{sec-fis}) and the uniform-diameter reduction (Section~\ref{sec-uniform-tools}).

\paragraph{Organization of the paper.} Section~\ref{sec-prelim} gathers the standing preliminaries on coherent configurations, distinguishing numbers, and spectral mixing. The proof then follows Figure~\ref{fig-pipeline} across five main sections:

\paragraph{1. Dominant colors, local spectra, and large neighborhood cliques (\S\ref{sec-dominant}).}
Under a diameter bound $d$, Babai's distinguishing-number averaging (Lemma~\ref{lem-cc-dominant}) yields linear motion unless the largest-degree color is undirected and \emph{dominant}, making its complement graph $\Gamma$ sparse (of degree $K\le\varepsilon(d)\,n$) with at most $\mu\le\varepsilon(d)\,K$ common neighbors for every non-edge. Acting on the regular representation of the adjacency algebra reduces the nontrivial spectrum of any symmetric algebra element to a local quotient matrix inside a single neighborhood $\Gamma(v)$ (Lemma~\ref{lem-cc-spectral}). Combined with a level-set quadratic-form inequality and Perron-vector degree averaging (Lemmas~\ref{lem-layer}--\ref{lem-perron}), this shows that the only obstruction to the spectral bound $\xi(\Gamma)\le(\frac12+O(\sqrt\varepsilon))K$ is a large clique of colors inside $\Gamma(v)$, which generates an expanding block design forcing motion at least $n/3$ (Theorem~\ref{thm-outblocks}). Ruling this out establishes $\xi(\Gamma)\le(\frac12+O(\sqrt\varepsilon))K$ (Corollary~\ref{cor-spec-ceiling}).

\paragraph{2. Extracting a canonical clique encoding from a sparse complement (\S\ref{sec-extract}).}
Whenever Babai's spectral mixing lemma fails to give linear motion on $\Gamma$, the spectral bound $\xi(\Gamma)\lesssim K/2$ forces the maximum number of common neighbors $q(\Gamma)$ to be at least roughly $K/2$, splitting the geometry into two regimes: when $q(\Gamma)\approx K/2$ (\S\ref{sec-small}), every neighborhood splits into two large cliques whose maximal cliques encode each vertex as a pair of cliques (Proposition~\ref{prop-small}); when $q(\Gamma)>K/2$ (\S\ref{sec-large}), partitioning the remaining colors according to whether they are universally adjacent to the maximizing color $t$, locating colors with many common neighbors via the local quotient, and extending their common neighborhoods produces a canonical family of maximal cliques encoding each vertex as a $p$-subset ($2\le p\le d$), possibly with some cliques never replaced along $t$-edges (Theorems~\ref{thm-caseII} and~\ref{prop-ps}). Both branches unite in Theorem~\ref{thm-extract}, yielding an abstract incidence structure of $p$-subsets (called a \emph{point structure} in Definition~\ref{def-ps}).

\paragraph{3. Spectral rigidity and product systems (\S\ref{sec-ps}).}
Working abstractly with such a $p$-subset encoding of $V$ into a point set $\mathcal{P}$, the block--point incidence matrix $B$ induces a canonical degree-$1$ orthogonal projection $F_1\in\mathcal{A}$ onto $\operatorname{im}B\ominus\mathbb{R}\mathbf{1}$. Sparse non-dominant incidences bound the $L^2$ mass of $B^TH\delta_T$ outside a block $T$ (Lemma~\ref{lem-tail}) and force the diagonal entries of any subprojection below $F_1$ to concentrate near $\{0,1\}$ on average (Lemma~\ref{lem-zero-one}), which via a coherent walk forces $F_1\mathcal{A}F_1=\mathbb{R}F_1$ (Theorem~\ref{thm-corner}). This spectral rigidity rules out cliques that are never replaced along $t$-edges with linear motion (Theorem~\ref{thm-frozen}), forces constant block-degree and constant point-replacement counts (Theorem~\ref{thm-sigma}), and---by showing that the local link graphs of $(p-2)$-subsets are complete or complete bipartite---yields a dichotomy between product systems $\binom{[m]}{k}^\ell$ and linear motion (Theorems~\ref{thm-nomix}--\ref{thm-dich}).

\paragraph{4. Fissions of product systems (\S\ref{sec-fis}).}
On a product system $\binom{[m]}{k}^\ell$, an elementary geodesic count and Schur-product induction characterize Cameron sandwiches as precisely the fusions of $\mathfrak{K}(m,k,\ell)$ for which $|T\cap U|$ is determined by color (Proposition~\ref{prop-E}). If $\mathfrak{X}$ is a proper fission of its finest common fusion $\mathfrak{M}$ with $\mathfrak{K}(m,k,\ell)$, finite differences along transpositions show that the centered adjacency matrices of split colors vanish on all low-degree harmonic subspaces (Lemma~\ref{lem-diff}, Proposition~\ref{prop-low}), while an auxiliary result on harmonic functions supported on a single point-star establishes centrality of $F_1$ in $\mathcal{A}$ even in the non-commutative case (Theorem~\ref{thm-nc-F1}). A second-moment trace bound converts this low-degree vanishing into linear motion (Theorem~\ref{thm-fis}).

\paragraph{5. Removing rank and diameter bounds (\S\ref{sec-uniform-tools}).}
To remove the diameter bound $d$ in Theorem~\ref{thm-uniform}, Section~\ref{sec-uniform-tools} introduces three rank- and diameter-free tools: a group-free \emph{distinguishing-from-multiplicity} bound controlling $D_{\min}(\mathfrak{X})$ from below in terms of the rank of any nontrivial projection in $\mathcal{A}_\mathbb{C}$ (Proposition~\ref{prop-mult-motion}), a \emph{ball-covering lemma} (Lemma~\ref{lem-ball-cover}), and a global \emph{color isoperimetric inequality} (Lemma~\ref{lem-color-isop}). Applied to the range of radii over which ball densities grow from small to constant in the non-dominant regime, ball covering gives a uniform motion bound (Theorem~\ref{thm-nondom-uniform}); applied to the single-step volume jump into the dominant neighborhood under dominance, it bounds every symmetrized constituent diameter (Theorem~\ref{thm-dom-diam}). Balancing the diameter and dominance thresholds at scale $\exp(\Theta(\sqrt{\ln n}))$ then feeds into the bounded-diameter proof.

Section~\ref{sec-main} combines these sections to prove Theorems~\ref{thm-main} and~\ref{thm-uniform} (from which Theorem~\ref{thm-thickness} follows immediately), Section~\ref{sec-translation} proves Theorem~\ref{thm-translation} for primitive translation schemes via Macaulay's theorem, and Appendix~\ref{sec-constants} summarizes the parameter dependencies and numerical verifications.

\paragraph{Results of independent interest.} Several intermediate results established along the way might be of their own interest:
\begin{enumerate}\setlength{\itemsep}{2pt}\setlength{\parskip}{0pt}
\item \emph{Local spectral approximation} (Lemma~\ref{lem-cc-spectral}): in any homogeneous coherent configuration of arbitrary rank, every nontrivial eigenvalue of a symmetric non-negative $H\in\mathcal{A}$ is bounded by the spectral radius of its local quotient inside a single neighborhood of the complement of an undirected color $t$, up to an explicit error that vanishes as $t$ becomes dominant.
\item \emph{Cameron sandwiches and $2$-WL stabilization} (Proposition~\ref{prop-E}, Corollary~\ref{cor-2wl}): a fusion of $\mathfrak{K}(m,k,\ell)$ is a Cameron sandwich if and only if the intersection size $|T\cap U|$ is determined by color, and the $2$-dimensional Weisfeiler--Leman stabilization of $J(m,k)^{\square\ell}$ is the Cameron scheme $\mathfrak{C}(m,k,\ell)$.
\item \emph{Linear motion of proper fissions} (Theorems~\ref{thm-nc-F1} and~\ref{thm-fis}): any PCC on $\binom{[m]}{k}^\ell$ ($p=k\ell\ge2$, $m\ge9p^2$) forming a point structure is either a primitive Cameron sandwich or has motion at least $n/(64p^2)$, with the degree-$1$ harmonic projection $F_1$ central in $\mathcal{A}$ even without commutativity.
\item \emph{Distinguishing from multiplicity} (Proposition~\ref{prop-mult-motion}): in any PCC on $n$ vertices, every nontrivial orthogonal projection $E$ in the adjacency algebra forces $\motion(\mathfrak{X})\ge D_{\min}(\mathfrak{X})\ge n/\operatorname{rank}E$, yielding a diameter-free second-singular-value bound for every union of colors.
\item \emph{Ball-covering inequality} (Lemma~\ref{lem-ball-cover}): in any connected graph whose $t$-balls have constant size $b_t$, ball growth satisfies $b_{T_0+s}/b_{T_0}\le b_{2u+s}/b_u$ for all $1\le u\le T_0$, so any large volume jump across $s$ steps bounds $T_0/s$ subpolynomially in $n$.
\end{enumerate}

\section{Preliminaries}\label{sec-prelim}

This section collects the elementary properties of coherent configurations, clique intersections, distinguishing numbers, and spectral mixing that serve as standing tools throughout the paper.

\subsection{Coherent configurations and clique dichotomy}

We follow the notation and conventions of \cite{Babai-GI,kivva-rank4}. In a homogeneous coherent configuration $\mathfrak{X}=(V,c)$ of rank $r$ on $n=|V|$ vertices, the colors are $\{0,1,\ldots,r-1\}$ with $0$ the diagonal color; unless stated otherwise we order the non-diagonal constituents by degree, $k_1\le k_2\le\cdots\le k_{r-1}$. We write $\mathcal{A}$ (resp.\ $\mathcal{A}_\mathbb{C}$) for the real (resp.\ complex) \emph{adjacency algebra}, spanned by the adjacency matrices $A_i$ ($0\le i<r$, with $A_0=I$ and $\sum_{i=0}^{r-1}A_i=J$). For a color $i$, $i^*$ denotes its reverse, $N_i(v)=\{x\in V:c(v,x)=i\}$, and for a color set $\mathcal{I}\subseteq\{0,\ldots,r-1\}$ we write $N_{\mathcal{I}}(v)=\bigcup_{i\in\mathcal{I}}N_i(v)$, $X_{\mathcal{I}}=(V,\bigcup_{i\in\mathcal{I}}R_i)$ (omitting braces for small sets, e.g.\ $X_{i,i^*}$), $A_{\mathcal{I}}=\sum_{i\in\mathcal{I}}A_i$, and $k_{\mathcal{I}}=\sum_{i\in\mathcal{I}}k_i$. The algebra $\mathcal{A}$ is closed under matrix multiplication, transposition, and entrywise (Schur) products, and every matrix in $\mathcal{A}$ is constant on colors (and hence has constant diagonal). Because $\tr(X^*X)>0$ for $X\ne0$, $\mathcal{A}_\mathbb{C}$ is semisimple, and the spectral projections of any Hermitian $H\in\mathcal{A}_\mathbb{C}$ lie in $\mathcal{A}_\mathbb{C}$.

Counting triangles $(u,w,v)$ with $c(u,v)=t$, $c(u,w)=i$, and $c(w,v)=j$ from two edges gives the standard identity
\begin{equation}\label{eq-cc-tri}
k_t\,p^t_{i,j}=k_j\,p^j_{i^*,t}\qquad\text{for all colors }i,j,t\in\{0,\ldots,r-1\}.
\end{equation}
Also, for a vertex $v$ and $x\in N_l(v)$, the number of $y\in N_j(v)$ with $c(x,y)=i$ is $p^{l^*}_{i,j^*}$. For any color subset $\mathcal{I}$, the length $\dist_{\mathcal{I}}(u,v)$ of a shortest directed $X_{\mathcal{I}}$-walk from $u$ to $v$ depends only on $j=c(u,v)$, and we write $\dist_{\mathcal{I}}(j):=\dist_{\mathcal{I}}(u,v)$ (in particular $\dist_{i,i^*}(j)$ for undirected $X_{i,i^*}$-distance).

The next lemma records the basic algebraic connectivity and diameter bound in a primitive configuration; it is the sole place where the rank $r$ enters the fixed-rank consequence of Theorem~\ref{thm-main}.

\begin{lemma}\label{lem-walk}
Let $\mathfrak{X}$ be primitive of rank $r$.
\begin{enumerate}
\item Let $\emptyset\ne\mathcal{I}\subseteq\{0,\ldots,r-1\}$. If $u$ is reached from $w$ by a directed $X_{\mathcal{I}}$-walk, then by one of length at most $r-1$.
\item For every color $i\ne0$, the digraph $X_i$ is strongly connected of directed diameter at most $r-1$, and in particular $\operatorname{diam}(X_{i,i^*})\le r-1$.
\end{enumerate}
\end{lemma}
\begin{proof}
(1) Let $A=A_{\mathcal{I}}$ and let $w=x_0,\ldots,x_l=u$ be a shortest directed walk. Then $A^j(w,x_j)>0$ and $A^a(w,x_j)=0$ for $a<j$, so $A^0,A,\ldots,A^l$ are linearly independent in $\mathcal{A}$ and $l+1\le\dim\mathcal{A}=r$.

(2) Being joined by an $X_{i,i^*}$-walk is the support of $(I+A_i+A_{i^*})^n\in\mathcal{A}$, a coherent equivalence relation containing $i$; by primitivity it is universal. Because every vertex has equal out- and in-degree $k_i=k_{i^*}$, every arc lies on a directed cycle, so $X_i$ is strongly connected. Part~(1) gives $\operatorname{diam}(X_{i,i^*})\le\operatorname{diam}(X_i)\le r-1$.
\end{proof}

Throughout the local analysis of \S\S\ref{sec-dominant}--\ref{sec-extract}, we rely repeatedly on the following elementary observation for graphs whose non-adjacent pairs have few common neighbors. Once a dominant color forces non-adjacent pairs in its complement $\Gamma$ to share at most $\mu\le\varepsilon(d)\,K$ common neighbors, large cliques become rigid: any outside vertex either attaches to the entire clique or sees at most $\mu$ of its vertices, so large cliques extend uniquely to maximal cliques with small pairwise overlap.

\begin{lemma}[cf.\ {\cite[Observation~7.4]{Sun-Wilmes}}]\label{lem-clique-dich}
Let $X$ be a graph in which any two distinct non-adjacent vertices have at most $\mu$ common neighbors. Then a vertex outside any clique of $X$ is adjacent to either all of it or at most $\mu$ of its vertices; in particular, if $C$ is a maximal clique of $X$ and $u\notin C$, then $|N(u)\cap C|\le\mu$.
\end{lemma}
\begin{proof}
If $u$ is not adjacent to some $z\in C$ (which is automatic when $C$ is maximal and $u\notin C$), then $N(u)\cap C\subseteq N(u)\cap N(z)$.
\end{proof}

\subsection{Distinguishing numbers and Babai's spectral tool}

A vertex $x\in V$ \emph{distinguishes} a pair $(u,v)$ if $c(x,u)\ne c(x,v)$. The number $D(u,v)$ of vertices distinguishing $(u,v)$ depends only on the color $i=c(u,v)$, and we write $D(i):=D(u,v)$ and $D_{\min}(\mathfrak{X}):=\min_{i\ne0}D(i)$. Clearly $D(i)=D(i^*)$, and
\[\motion(\mathfrak{X})\ge D_{\min}(\mathfrak{X}),\]
since any automorphism moving $u$ to $v\ne u$ must move every vertex distinguishing $u$ and $v$ \cite{Babai-annals}. Distinguishing numbers satisfy a triangle inequality along walks.

\begin{lemma}[Babai {\cite[Prop.~6.4]{Babai-annals}}]\label{lem-babai-dist}
In any homogeneous coherent configuration, for any non-diagonal colors $i,j$, $D(j)\le\dist_{i,i^*}(j)\,D(i)$. In particular, if every non-diagonal symmetrized constituent $X_{i,i^*}$ has undirected diameter at most $d$, then $D(j)\le d\cdot D(i)$.
\end{lemma}

When constituent diameters are bounded by $d$, averaging $D(u,v)$ over all non-diagonal pairs already produces linear motion unless the largest-degree color $r-1$ has degree close to $n$.

\begin{lemma}[Babai {\cite[Props.~6.3, 6.4]{Babai-annals}}]\label{lem-cc-dominant}
Let $\mathfrak{X}$ be primitive of rank $r\ge3$ with constituents ordered by degree ($k_1\le\cdots\le k_{r-1}$), such that every non-diagonal symmetrized constituent $X_{i,i^*}$ has undirected diameter at most $d$. Put $K=n-1-k_{r-1}$, and let $0<\varepsilon<1$. Then $D(i)>(K+1)/d$ for every color $i\ne0$. Hence either $K\le\varepsilon k_{r-1}$ (in which case color $r-1$ is undirected), or $\motion(\mathfrak{X})\ge\frac{\varepsilon}{2d}n$.
\end{lemma}
\begin{proof}
Averaging over all $n(n-1)$ non-diagonal pairs $(u,v)$, since $k_i\le k_{r-1}$ for every $i$ and $\sum_{i=0}^{r-1}k_i=n$,
\[\max_{j\ne0}D(j)\ge\frac1{n(n-1)}\sum_{u\ne v}D(u,v)=\frac{n^2-\sum_i k_i^2}{n-1}\ge\frac{n(n-k_{r-1})}{n-1}>K+1.\]
By Lemma~\ref{lem-babai-dist}, $D(i)>(K+1)/d$ for every $i\ne0$. If $K>\varepsilon k_{r-1}$, then $K+1>\frac{\varepsilon}{1+\varepsilon}n>\frac\varepsilon2n$, giving $\motion(\mathfrak{X})\ge D_{\min}(\mathfrak{X})>\frac{\varepsilon}{2d}n$. If $K\le\varepsilon k_{r-1}$, then $n-1-k_{r-1}=K<k_{r-1}$, so $2k_{r-1}>n-1$ and hence $(r-1)^*=r-1$.
\end{proof}

Once a single color $r-1$ accounts for almost all pairs ($K\le\varepsilon(d)\,n$), distinguishing-number averaging stops producing linear motion, since $D_{\min}(\mathfrak{X})$ can then be as small as $O(K/d)$. In this dominant regime we switch from distinguishing numbers to the spectrum of the sparse complement $\Gamma=X_S$---and, in Section~\ref{sec-outblocks}, of canonical clique-incidence matrices $B$---using Babai's mixing lemma to convert any spectral gap between degree, maximum pairwise overlap, and nontrivial singular value into linear motion. For a $k$-regular undirected graph $X$ on $V$ with eigenvalues $k=\xi_1\ge\xi_2\ge\cdots\ge\xi_n$, its \emph{zero-weight spectral radius} is $\xi(X)=\max_{i\ge2}|\xi_i|$, and $q(X)$ is the maximum number of common neighbors of two distinct vertices of $X$.

We state Babai's mixing lemma in a slightly generalized form which we would need in Theorem~\ref{thm-outblocks}.

\begin{lemma}[Babai's mixing lemma; cf.\ {\cite[Prop.~12]{Babai-str-reg}}]\label{lem-mixing}
Let $B$ be a $V\times V$ $0$-$1$ matrix that commutes with $\Aut(\mathfrak{X})$ and has constant row and column sums $s\ge1$, such that any two distinct rows of $B$ have inner product at most $q$ (and no two rows are identical). Letting $\beta:=\|B|_{\mathbf{1}^\perp}\|_{\mathrm{op}}$ be the largest singular value of $B$ on $\mathbf{1}^\perp$, we have
\[\motion(\mathfrak{X})\ge\Big(1-\frac qs-\frac\beta s\Big)n.\]
In particular, if $X$ is a $k$-regular undirected graph on $V$ with $\Aut(\mathfrak{X})\le\Aut(X)$, then
\[\motion(\mathfrak{X})\ge\frac{k-\xi(X)-q(X)}k\,n.\]
\end{lemma}
\begin{proof}
Let $1\ne g\in\Aut(\mathfrak{X})$ have support $W$, and for each $u\in V$ let $C_u$ be the support of row $u$ of $B$. For $u\in W$, $gC_u=C_{gu}\ne C_u$, so every vertex of $C_u\setminus C_{gu}$ is moved by $g$, giving $|C_u\cap W|\ge s-q$. Summing over $u\in W$ yields $\mathbf{1}_W^TB\mathbf{1}_W\ge|W|(s-q)$. Writing $\mathbf{1}_W=\frac{|W|}n\mathbf{1}+f$ with $f\perp\mathbf{1}$ and $\|f\|^2\le|W|$, we obtain
\[|W|(s-q)\le\frac{s|W|^2}n+f^TBf\le\frac{s|W|^2}n+\beta|W|,\]
and dividing by $s|W|$ gives $|W|\ge(1-q/s-\beta/s)n$. Taking $B=A_X$ (with $s=k$, $q=q(X)$, $\beta=\xi(X)$; if two vertices share the same neighborhood then $q(X)=k$ and the bound is trivial) gives the graph form.
\end{proof}

Lemma~\ref{lem-cc-dominant} degrades as $1/d$ when constituent diameters grow, whereas Lemma~\ref{lem-mixing} is diameter-free once a sparse graph $\Gamma$ is available. Section~\ref{sec-uniform-tools} develops diameter-free replacements for Lemma~\ref{lem-cc-dominant} that remove the $d$-hypothesis altogether.

\section{Dominant colors, local spectra, and large neighborhood cliques}\label{sec-dominant}

When constituent diameters are bounded by $d$, Lemma~\ref{lem-cc-dominant} yields linear motion unless the largest-degree color $r-1$ is dominant. In this section we show that dominance shrinks intersection numbers involving $r-1$ (\S\ref{sec-dom-param}), reduces the global spectrum of any symmetric matrix in $\mathcal{A}$ to a local quotient inside a single neighborhood $\Gamma(v)$ (\S\ref{sec-dom-spec}), and yields a universal spectral bound $\xi(\Gamma)\le(\frac12+O(\sqrt\varepsilon))K$ once large neighborhood cliques are ruled out by a block-expansion argument (\S\ref{sec-outblocks}).

Let $\mathfrak{X}$ be a homogeneous coherent configuration of rank $r\ge3$. For any undirected non-diagonal color $t\in\{1,\ldots,r-1\}$, we write
\begin{itemize}\setlength{\itemsep}{2pt}\setlength{\parskip}{0pt}
\item $S=\{1,\ldots,r-1\}\setminus\{t\}$ (so $S=S^*$) and $K=k_S$;
\item $\Gamma=X_S$, an undirected $K$-regular graph (whose non-edges are precisely the pairs of color $t$), and $\Gamma[v]=\Gamma(v)\cup\{v\}$;
\item $\lambda_i=|\Gamma(u)\cap\Gamma(w)|$ for $c(u,w)=i$ (so $\lambda_i=\lambda_{i^*}$), and $\mu=\lambda_{t}$.
\end{itemize}

\begin{assumption}[dominant color]\label{ass-dominant}
$\mathfrak{X}$ is a PCC of rank $r\ge3$ on $n\ge n_0(d)=(10^{15}d^8+1)^2$ vertices with constituents ordered by degree ($k_1\le\cdots\le k_{r-1}$) such that $\operatorname{diam}(X_{i,i^*})\le d$ for every $i\ne0$. We fix $\kappa=10^{-5}d^{-2}$ and $\varepsilon=10^{-15}d^{-8}=10^5\kappa^4$, and, taking $t=r-1$ in the notation above, assume that color $r-1$ is undirected and dominant: $K\le\varepsilon k_{r-1}$.
\end{assumption}

The elementary inequalities relating $\kappa$, $\varepsilon$, and $d$ are collected in Appendix~\ref{sec-constants}. The general lemmas of \S\S\ref{sec-dom-param}--\ref{sec-dom-spec} hold for an arbitrary undirected non-diagonal color $t$ (with no degree ordering or dominance); results requiring dominance cite Assumption~\ref{ass-dominant} explicitly.

\subsection{Parameters and neighborhood cliques}\label{sec-dom-param}

We begin with the basic numerical consequences of dominance: triangle counting shrinks all intersection numbers of the undirected color $t$ (in particular $\mu\le K^2/k_{t}\le\varepsilon K$), while primitivity forces $\operatorname{diam}(\Gamma)=2$ and hence $K\ge\sqrt n-1$.

\begin{lemma}\label{lem-cc-param}
Let $\mathfrak{X}$ be a homogeneous coherent configuration of rank $r\ge3$ and $t\ne0$ an undirected color.
\begin{enumerate}\setlength{\itemsep}{2pt}\setlength{\parskip}{0pt}
\item For all $i,j\in S$, $p^{t}_{i,j}\le k_ik_j/k_{t}$, and hence $\mu\le K^2/k_{t}$.
\item If $\mathfrak{X}$ is primitive, then $\mu\ge1$, $\operatorname{diam}(\Gamma)=2$, and $K\ge\sqrt n-1$.
\end{enumerate}
In particular, under Assumption~\ref{ass-dominant}, $p^{r-1}_{i,j}\le\varepsilon\min(k_i,k_j)$, $\mu\le\varepsilon K$, and $K\ge1/\varepsilon$.

\end{lemma}
\begin{proof}
By~\eqref{eq-cc-tri}, $k_{t}p^{t}_{i,j}=k_jp^j_{i^*,t}\le k_ik_j$. If $\mathfrak{X}$ is primitive of rank $r\ge3$, then $S\ne\emptyset$, so $\Gamma=X_S$ is connected; since $k_{t}\ge1$, $\Gamma\ne K_n$, so some two vertices lie at distance $2$ in $\Gamma$. They form a $t$-pair with a common neighbor, giving $\mu\ge1$. Hence every $t$-pair has distance $2$ in $\Gamma$, so $\operatorname{diam}(\Gamma)=2$ and $n\le1+K+K(K-1)<(K+1)^2$, whence $K\ge\sqrt n-1$. Under Assumption~\ref{ass-dominant}, $n\ge(1/\varepsilon+1)^2$ gives $K\ge1/\varepsilon$.
\end{proof}

The bound $\mu\le K^2/k_{t}$ is \cite[Lemma~5.15]{Sun-Wilmes}, and the bounds on $p^{r-1}_{i,j}$ are the general-rank form of \cite[Lemma~4.3]{kivva-rank4}.

\begin{definition}[clique color-set]\label{def-clique-set}
A non-empty color subset $J\subseteq S$ is a \emph{clique color-set} if $p^{t}_{i^*,j}=0$ for all $i,j\in J$, equivalently $N_J[v]=N_J(v)\cup\{v\}$ is a clique of $\Gamma$ for every $v\in V$.
\end{definition}

Inside a single neighborhood $\Gamma(v)$, if two vertices each see more than half of some color neighborhood $N_I(v)$ (plus $\mu/2$), pigeonhole forces them to share more than $\mu$ common neighbors, so they must be adjacent in $\Gamma$. Thus all colors exceeding this half threshold for $N_I(v)$ automatically form a clique color-set; this observation is the basis for the spectral bound $\xi(\Gamma)\le(\frac12+3\sqrt\varepsilon)K$ proved below.

\begin{lemma}\label{lem-half1}
Let $\mathfrak{X}$ be a homogeneous coherent configuration of rank $r\ge3$ and $t\ne0$ an undirected color. For any $I\subseteq S$, $i\in S$, and $y\in N_i(v)$, the number $a_I(i):=|N_I(v)\cap\Gamma(y)|$ depends only on $I$ and $i$; put $H(I):=\{i\in S:\ a_I(i)>\frac12(k_I+\mu)\}$.
\begin{enumerate}
\item Whenever $H(I)\ne\emptyset$, $H(I)$ is a clique color-set (i.e.\ $N_{H(I)}[v]$ is a clique of $\Gamma$).
\item In particular, if $i\in S$ satisfies $\lambda_i>\frac{K+\mu}2$, then $p^{t}_{i^*,i}=0$ (so $N_i[v]$ is a clique of $\Gamma$).
\end{enumerate}
\end{lemma}
\begin{proof}
(1) Let $i_1,i_2\in H(I)$, $u\in N_{i_1}(v)$, $w\in N_{i_2}(v)$. Then $|\Gamma(u)\cap N_I(v)|+|\Gamma(w)\cap N_I(v)|=a_I(i_1)+a_I(i_2)>k_I+\mu$, so $|\Gamma(u)\cap\Gamma(w)\cap N_I(v)|>\mu$, forcing $c(u,w)\ne t$. Hence $N_{H(I)}[v]$ is a clique of $\Gamma$.

(2) Taking $I=S$, we have $a_S(i)=\lambda_i$, so $i\in H(S)$, and the claim follows from~(1).
\end{proof}

For $I=\{i\}$ this is \cite[Lemma~7.15]{Sun-Wilmes}, with the same proof; compare also \cite[Cor.~4.8]{kivva-rank4}.

\subsection{Local spectral approximation and Perron weights}\label{sec-dom-spec}

To apply Babai's mixing lemma to $\Gamma$ (and, in \S\ref{sec-outblocks}, to the Gram matrix of neighborhood clique-blocks), we need an upper bound on the nontrivial eigenvalues of a symmetric matrix $H\in\mathcal{A}$ without knowing its global eigenspaces or assuming bounded rank. Acting on the regular representation of $\mathcal{A}$ reduces this global spectral problem to an $S\times S$ local quotient inside a single neighborhood $\Gamma(v)$, up to a small $O(\sqrt{K/k_{t}})$ perturbation.
\begin{definition} We write $\rho(M)$ for the spectral radius of a square matrix $M$.
\end{definition}

\begin{lemma}[Local spectral approximation]\label{lem-cc-spectral}
Let $\mathfrak{X}$ be a homogeneous coherent configuration of rank $r\ge3$, let $t\ne0$ be an undirected color, and let $H=\sum_{i=1}^{r-1}h_iA_i\in\mathcal{A}$ be symmetric, with $h_i\ge0$ and row sums $s_H$. Fix $v\in V$, and let $Q$ be the \emph{local quotient} of $H$: $Q_{i,j}=\sum_{z\in N_j(v)}H(y,z)$ for colors $i,j$ and $y\in N_{i}(v)$. Then the $S\times S$ matrix $\widehat Q_{S,S}$ with entries $(\widehat Q_{S,S})_{i,j}=\sqrt{k_{i}/k_j}\,Q_{i,j}$ is symmetric and non-negative, and every eigenvalue of $H$ on $\mathbf{1}^\perp$ has absolute value at most
\[\rho(\widehat Q_{S,S})+\sqrt2\Big(\sum_{j\in S}k_jh_j^2+\frac{K+1}{k_{t}}\,s_H^2\Big)^{1/2}.\]
\end{lemma}
\begin{remark}
The matrix $Q$ is the intersection matrix (left-regular representation) of $H$ on the adjacency algebra $\mathcal{A}$ \cite{Higman75,BCN}. For rank $4$, a bound of this kind was proved in \cite[Props.~3.2, 3.3]{kivva-rank4} by perturbing the cubic polynomial of non-trivial eigenvalues after discarding the intersection numbers of color $3$. The argument below works for every rank.
\end{remark}
\begin{proof}[Proof of Lemma~\ref{lem-cc-spectral}]
Here $H$ acts on the $r$-dimensional algebra $\mathcal{A}$ by left multiplication, and every eigenvalue of $H$ on $\mathbf{1}^\perp$ already appears in this action. In the color basis, the rows and columns of $0$ and $t$ contribute little in Frobenius norm when $k_{t}$ is large; deleting them leaves $\widehat Q_{S,S}$.

For $y\in N_{i}(v)$, $Q_{i,j}=(HA_{j^*})(y,v)$ is the coefficient of $A_{i^*}$ in $HA_{j^*}$. Thus the matrix of $Y\mapsto HY$ on $\mathcal{A}$ in the basis $(A_i)$ is $Q$ with rows and columns permuted by ${}^*$, so it has the same eigenvalues as $Q$ and as $\widehat Q=D_k^{1/2}QD_k^{-1/2}$, where $D_k=\mathrm{diag}(k_0,\ldots,k_{r-1})$. Since $H$ is symmetric, $k_{i}Q_{i,j}=\sum_{y\in N_{i}(v),\,z\in N_j(v)}H(y,z)=k_jQ_{j,i}$, so $\widehat Q$ is symmetric and non-negative, with Perron eigenvalue $s_H$ and positive eigenvector $(\sqrt{k_i})$. Because $\mathcal{A}_\mathbb{C}$ is semisimple and $\mathbb{C}^V$ is faithful, every irreducible module of $\mathbb{C}^V$ occurs in the regular module, and the trivial one ($A_i\mapsto k_i$) occurs once in each (cf.\ \cite{Higman75}). Hence the eigenvalues of $H$ on $\mathbf{1}^\perp$ are among the eigenvalues $\alpha_2,\ldots,\alpha_r$ of $\widehat Q$ other than $\alpha_1=s_H$.

Order the indices as $0$, $S$, $t$, and write $\widehat Q=\widehat Q_0+E$ with $\widehat Q_0=(0)\oplus\widehat Q_{S,S}\oplus(\widehat Q_{t,t})$ (note $\widehat Q_{0,0}=H(v,v)=0$). The entries of $E$ are $\widehat Q_{j,0}=\sqrt{k_j}\,h_j$ and $\widehat Q_{j,t}=\sqrt{k_j/k_{t}}\,Q_{j,t}$ for $j\in S$, $\widehat Q_{0,t}=\sqrt{k_{t}}\,h_{t}$, and their transposes (here $h_j=h_{j^*}$). As $Q_{j,t}\le s_H$ and $k_{t}h_{t}\le s_H$,
\[\|E\|_F^2=2\sum_{j\in S}k_jh_j^2+\frac2{k_{t}}\sum_{j\in S}k_jQ_{j,t}^2+2k_{t}h_{t}^2\le2\sum_{j\in S}k_jh_j^2+\frac{2(K+1)}{k_{t}}\,s_H^2.\]
By Weyl's inequality, $|\alpha_a-\beta_a|\le\|E\|\le\|E\|_F$ for the sorted eigenvalues $\alpha_1\ge\cdots\ge\alpha_r$ of $\widehat Q$ and $\beta_1\ge\cdots\ge\beta_r$ of $\widehat Q_0$. Since $\widehat Q_{t,t}\ge0$ and $\rho(\widehat Q_{S,S})\in\operatorname{spec}(\widehat Q_{S,S})$, every element of $\{\beta_2,\ldots,\beta_r\}$ has absolute value at most $\rho(\widehat Q_{S,S})$ (the single diagonal entry $\widehat Q_{t,t}\ge0$ can only exceed $\rho(\widehat Q_{S,S})$ as the largest eigenvalue $\beta_1$).
\end{proof}

\begin{definition}[Local quotient of $\Gamma$]\label{def-local-quot}
Fix $v\in V$, put $V_i=N_i(v)$ for $i\in S$, and let $e(V_{i},V_j)$ count ordered $\Gamma$-adjacent pairs in $V_{i}\times V_j$. For $H=A_S=A_\Gamma$, the symmetric non-negative $S\times S$ matrix $\widehat Q_S:=\widehat Q_{S,S}$ has entries
\[(\widehat Q_S)_{i,j}=\frac{e(V_{i},V_j)}{\sqrt{k_{i}k_j}}\qquad(i,j\in S).\]
\end{definition}

With $w=(\sqrt{k_i})_{i\in S}$ we have $(\widehat Q_S w)_{i}=\sqrt{k_{i}}\,\lambda_{i}$, and $(\widehat Q_S)_{i,j}\le\sqrt{k_{i}k_j}$. 

\begin{corollary}\label{cor-local-quotient}
Under Assumption~\ref{ass-dominant}, we have $\xi(\Gamma)\le\rho(\widehat Q_S)+2\sqrt{\varepsilon}\,K$.
\end{corollary}
\begin{proof}
Apply Lemma~\ref{lem-cc-spectral} to $H=A_S=A_\Gamma$, which has $h_{r-1}=0$, $h_j=1$ for $j\in S$, and $s_H=K$. Since $K\ge1/\varepsilon$ (Lemma~\ref{lem-cc-param}) and $K\le\varepsilon k_{r-1}$, the Frobenius bound in the proof of Lemma~\ref{lem-cc-spectral} (with $h_{r-1}=0$) gives $\|E\|_F^2\le2K+2K^3/k_{r-1}\le4\varepsilon K^2$.
\end{proof}

Corollary~\ref{cor-local-quotient} reduces bounding $\xi(\Gamma)$ to bounding the spectral radius $\rho(\widehat Q_S)$ of the local quotient. By Lemma~\ref{lem-half1}, no non-clique color can have degree exceeding roughly $K/2$ inside any subset $N_I(v)$. Decomposing a nonnegative unit vector $f\in\mathbb{R}^S_{\ge0}$ into its superlevel sets lets us apply this half bound to every level set simultaneously, bounding $f^T\widehat Q_S f$ by $s_f^2/2$ plus a single error term controlled solely by the largest clique color-set $k_{\mathrm{cl}}$.

\begin{lemma}[Local quadratic-form bound]\label{lem-layer}
Let $\mathfrak{X}$ be a homogeneous coherent configuration of rank $r\ge3$ and $t\ne0$ an undirected color. Let $k_{\mathrm{cl}}$ be the maximum of $k_J$ over all clique color-sets $J\subseteq S$ (with $k_{\mathrm{cl}}=0$ if none exists), and let $f\in\mathbb{R}^S_{\ge0}$ be a unit vector. Put $s_f=\sum_{i\in S}f_i\sqrt{k_i}$ and $h_{\max}=\max_{i\in S}f_i/\sqrt{k_i}$. Then
\[f^T\widehat Q_S f\le\frac{s_f^2}2+\Big(k_{\mathrm{cl}}+\frac\mu2\Big)s_fh_{\max}.\]
\end{lemma}
\begin{proof}
For every level set $I_a$ of $h_i=f_i/\sqrt{k_i}$, Lemma~\ref{lem-half1}(1) ensures that the colors violating the half bound for $I_a$ form a single clique color-set $H(I_a)$, of total degree at most $k_{\mathrm{cl}}$. Decomposing $f^T\widehat Q_S f$ by level sets therefore bounds the quadratic form on all of $S$, with no dependence on the rank.

Order $S=\{i_1,\ldots,i_s\}$ with $h_{i_1}\ge\cdots\ge h_{i_s}$, $h_{i_{s+1}}=0$, $I_a=\{i_1,\ldots,i_a\}$. Then
\[f^T\widehat Q_S f=\sum_{i\in S}h_ik_i\sum_{a=1}^s(h_{i_a}-h_{i_{a+1}})\,a_{I_a}(i)=\sum_{a=1}^s(h_{i_a}-h_{i_{a+1}})\sum_{i\in S}h_ik_i\,a_{I_a}(i).\]
For each $a$, split the inner sum over $i\notin H(I_a)$ (where $a_{I_a}(i)\le\frac{k_{I_a}+\mu}2$) and $i\in H(I_a)$ (where $a_{I_a}(i)\le k_{I_a}$ and $k_{H(I_a)}\le k_{\mathrm{cl}}$):
\[\sum_{i\in S}h_ik_i\,a_{I_a}(i)\le s_f\,\frac{k_{I_a}+\mu}2+h_{\max}k_{H(I_a)}\,k_{I_a}\le s_f\,\frac{k_{I_a}+\mu}2+k_{\mathrm{cl}}h_{\max}\,k_{I_a}.\]
Multiply by $h_{i_a}-h_{i_{a+1}}$ and sum over $a$, using $\sum_a(h_{i_a}-h_{i_{a+1}})k_{I_a}=\sum_ah_{i_a}k_{i_a}=s_f$ and $\sum_a(h_{i_a}-h_{i_{a+1}})=h_{\max}$:
\[f^T\widehat Q_S f\le\frac{s_f^2}2+\frac{\mu s_fh_{\max}}2+k_{\mathrm{cl}}s_fh_{\max}=\frac{s_f^2}2+\Big(k_{\mathrm{cl}}+\frac\mu2\Big)s_fh_{\max}.\qedhere\]
\end{proof}

\paragraph{Perron weights.} To extract consequences from $\rho(\widehat Q_S)$ without any lower bound on individual color degrees, we weight each color $i\in\mathcal{I}$ by $w_i=g_i\sqrt{k_i}$, where $g\ge0$ is a unit Perron vector of a diagonal block $N=(\widehat Q_S)_{\mathcal{I},\mathcal{I}}$. These Perron weights play two roles: immediately below, the $L^\infty$ bound on $g$ controls $h_{\max}$ in Lemma~\ref{lem-layer} to yield the spectral bound on $\Gamma$ (Corollary~\ref{cor-spec-ceiling}); later in Section~\ref{sec-extract}, they allow us to delete small blocks or sparse cuts from $\widehat Q_S$ and convert large spectral radius into large \emph{total} color degree $k_{\mathcal{Y}}$. For $\mathcal{I}\subseteq S$ , coherence gives
\begin{equation}\label{eq-avg}
\big((\widehat Q_S)_{\mathcal{I},\mathcal{I}}\cdot v_{\mathcal{I}}\big)_i=\sqrt{k_i}\,a_{\mathcal{I}}(i),\qquad \text{where} \  v_{\mathcal{I}}:=(\sqrt{k_j})_{j\in\mathcal{I}},
\end{equation}
and $a_{\mathcal{I}}(i)=|\Gamma(x_i)\cap V_{\mathcal{I}}|$ ($x_i\in V_i$) as in Lemma~\ref{lem-half1}.

\begin{lemma}\label{lem-perron}
Let $\mathfrak{X}$ be a homogeneous coherent configuration of rank $r\ge3$ and $t\ne0$ an undirected color. Let $\mathcal{I}\subseteq S$, $N=(\widehat Q_S)_{\mathcal{I},\mathcal{I}}$ with spectral radius $\rho_N>0$, $g\ge0$ a unit Perron vector of $N$, and $w_i=g_i\sqrt{k_i}$, $W_{\mathcal{Y}}=\sum_{i\in\mathcal{Y}}w_i$ for $\mathcal{Y}\subseteq\mathcal{I}$.
\begin{enumerate}
\item $g_i\le\sqrt{k_iK}/\rho_N$; so $w_i\le k_i\sqrt K/\rho_N$, and $W_{\mathcal{I}}\ge\rho_N/\sqrt K$.
\item $\rho_NW_{\mathcal{I}}=\sum_{i\in\mathcal{I}}w_i\,a_{\mathcal{I}}(i)$.
\item If $\mathcal{Y}\subseteq\mathcal{I}$ and $W_{\mathcal{Y}}\ge\theta W_{\mathcal{I}}$, then $k_{\mathcal{Y}}\ge\theta\rho_N^2/K$.
\item If $\mathcal{I}=\mathcal{I}_1\sqcup\mathcal{I}_2$, then $\rho((\widehat Q_S)_{\mathcal{I}_1,\mathcal{I}_1})\ge\rho_N-2Kk_{\mathcal{I}_2}/\rho_N$.
\item If $\mathcal{I}=\mathcal{I}_1\sqcup\mathcal{I}_2$, then
\[\max_{a\in\{1,2\}}\rho\big((\widehat Q_S)_{\mathcal{I}_a,\mathcal{I}_a}\big)\ge\rho_N-2K\,e(V_{\mathcal{I}_1},V_{\mathcal{I}_2})/\rho_N^2.\]
\end{enumerate}
\end{lemma}
\begin{proof}
(1) By Cauchy--Schwarz,
\[\rho_Ng_i=\sum_{j\in\mathcal{I}}N_{i,j}g_j\le\sqrt{k_i}\sum_{j\in\mathcal{I}}\sqrt{k_j}g_j\le\sqrt{k_iK},\]
and hence $1=\sum_{i\in\mathcal{I}}g_i^2\le\sum_{i\in\mathcal{I}}g_i\sqrt{k_iK}/\rho_N=W_{\mathcal{I}}\sqrt K/\rho_N$.

(2) Immediate from $\rho_N\langle g,v_{\mathcal{I}}\rangle=g^TNv_{\mathcal{I}}$ and~\eqref{eq-avg}.

(3) By (1), $k_{\mathcal{Y}}\ge\sum_{i\in\mathcal{Y}}w_i\rho_N/\sqrt K\ge\theta W_{\mathcal{I}}\rho_N/\sqrt K\ge\theta\rho_N^2/K$.

(4) Write $N_{a,b}:=(\widehat Q_S)_{\mathcal{I}_a,\mathcal{I}_b}$. By (1), $\|g_{\mathcal{I}_2}\|^2\le Kk_{\mathcal{I}_2}/\rho_N^2$. As $g_{\mathcal{I}_2}^TNg=\rho_N\|g_{\mathcal{I}_2}\|^2$ and $N\ge0$,
\[g_{\mathcal{I}_1}^TN_{1,1}g_{\mathcal{I}_1}=\rho_N-2g_{\mathcal{I}_2}^TNg+g_{\mathcal{I}_2}^TN_{2,2}g_{\mathcal{I}_2}\ge\rho_N\big(1-2\|g_{\mathcal{I}_2}\|^2\big),\]
and $\rho(N_{1,1})\ge g_{\mathcal{I}_1}^TN_{1,1}g_{\mathcal{I}_1}$ since $\|g_{\mathcal{I}_1}\|\le1$ and the quadratic form is non-negative.

(5) With $N_{a,b}:=(\widehat Q_S)_{\mathcal{I}_a,\mathcal{I}_b}$, we have $\rho_N=\sum_{a=1}^2g_{\mathcal{I}_a}^TN_{a,a}g_{\mathcal{I}_a}+2g_{\mathcal{I}_1}^TN_{1,2}g_{\mathcal{I}_2}$. The first sum is at most $\max_a\rho(N_{a,a})$ since $\|g_{\mathcal{I}_1}\|^2+\|g_{\mathcal{I}_2}\|^2=1$. By (1), the cross term is at most
\[2\sum_{i\in\mathcal{I}_1,\,j\in\mathcal{I}_2}\frac{e(V_{i},V_j)}{\sqrt{k_{i}k_j}}\cdot\frac{\sqrt{k_{i}K}\sqrt{k_jK}}{\rho_N^2}=\frac{2K\,e(V_{\mathcal{I}_1},V_{\mathcal{I}_2})}{\rho_N^2}.\qedhere\]
\end{proof}

\begin{remark}
Working with the \emph{total} degree $k_{\mathcal{Y}}$ of a set of colors, rather than with individual degrees, is also the philosophy of Sun and Wilmes \cite[Lemmas~3.3 and~5.6]{Sun-Wilmes}. Here total degrees are controlled directly by the Perron vector of the local quotient.
\end{remark}

\subsection{Ruling out large neighborhood cliques}\label{sec-outblocks}

Lemma~\ref{lem-layer} bounds $\rho(\widehat Q_S)$ tightly by $\frac12 s_f^2$ as soon as $k_{\mathrm{cl}}=O(\mu)$. We now dispose of the opposite case: any clique color-set of degree $>100\mu$ generates a canonical family of cliques whose incidence matrix is an expander, forcing $\motion(\mathfrak{X})\ge n/3$.

Fix a clique color-set $J\subseteq S$ with $k_J\ge\mu+2$. Enlarging the clique $N_J[v]$ by every color completely joined to it gives a canonical family of cliques:
\begin{gather*}
\widetilde J=\{i\in S:\ p^i_{j,t}=0\text{ for all }j\in J\},\\
C_v=\{v\}\cup N_{\widetilde J}(v),\qquad C^*_x=\{w\in V:x\in C_w\}=\{x\}\cup N_{(\widetilde J)^*}(x).
\end{gather*}
Thus $i\in\widetilde J$ iff $N_i(v)\subseteq\Gamma[z]$ for every $z\in N_J[v]$; in particular $J\subseteq\widetilde J$.

\begin{lemma}\label{lem-outblocks}
Let $\mathfrak{X}$ be a PCC of rank $r\ge3$, let $t\ne0$ be an undirected color, and let $J\subseteq S$ be any clique color-set with $k_J\ge\mu+2$. Then:
\begin{enumerate}
\item $C_v$ is a clique of $\Gamma$, and $|\Gamma(x)\cap C_v|\le\mu$ for $x\notin C_v$. Hence also $C_v\subseteq\Gamma[x]$ for every $x\in C_v$.
\item $C_u\ne C_w$ for $u\ne w$, and then $|C_u\cap C_w|\le\mu$.
\item Every $x\in V$ lies in exactly $|C^*_x|=1+k_{\widetilde J}$ blocks $C_w$.
\end{enumerate}
\end{lemma}
\begin{proof}
(1) Two vertices of $N_{\widetilde J}(v)$ have at least $k_J-1>\mu$ common neighbors in $N_J[v]$, so their color is not $t$; and every vertex of $N_{\widetilde J}(v)$ is adjacent to all of $N_J[v]$. If $x\notin C_v$, some $z\in N_J[v]$ has $c(z,x)=t$, and $\Gamma(x)\cap C_v\subseteq\Gamma(x)\cap\Gamma(z)$.
(2) ``$C_u=C_w$'' is a coherent equivalence relation that is not universal; by primitivity it is equality. If $x\in C_w\setminus C_u$, then $C_u\cap C_w\subseteq\Gamma(x)\cap C_u$.
(3) $x\in C_w$ iff $c(w,x)\in\widetilde J\cup\{0\}$.
\end{proof}

Lemma~\ref{lem-outblocks} turns a large clique color-set $J$ into a regular $0$-$1$ incidence matrix $B_0$ with pairwise distinct rows and pairwise inner products at most $\mu$. By Babai's mixing lemma (Lemma~\ref{lem-mixing}), obtaining linear motion reduces to showing that $B_0B_0^T$ has small nontrivial spectral radius, which we establish by feeding $G = B_0B_0^T-s_0I\in\mathcal{A}$ into Lemma~\ref{lem-cc-spectral}.

\begin{theorem}\label{thm-outblocks}
Let $\mathfrak{X}$ be a PCC of rank $r\ge3$ and $t\ne0$ an undirected color with $K\le10^{-6}k_{t}$. If some clique color-set $J\subseteq S$ has $k_J>100\mu$, then $\motion(\mathfrak{X})\ge n/3$.
\end{theorem}
\begin{proof}
An automorphism moving $v$ moves almost all of the clique $C_v$ (Step~1), so it suffices to show that the Gram matrix $G$ of block intersections has a small nontrivial spectral radius. Because $G\in\mathcal{A}$, its spectrum is controlled by its local quotient via Lemma~\ref{lem-cc-spectral} (Step~2), which we bound by Collatz--Wielandt with two weights (Step~3).

Let $B_0=I+A_{\widetilde J}$, so row $v$ of $B_0$ is $\mathbf{1}_{C_v}$, and $B_0\mathbf{1}=B_0^T\mathbf{1}=s_0\mathbf{1}$ with $s_0=1+k_{\widetilde J}$. Then $B_0B_0^T=s_0I+G$, where $G(u,w)=|C_u\cap C_w|$ for $u\ne w$ and $G(u,u)=0$. Thus $G\in\mathcal{A}$ is symmetric with row sums $s_G=s_0k_{\widetilde J}$.  Since $\mathfrak{X}$ is primitive of rank $r\ge3$, Lemma~\ref{lem-cc-param} gives $\mu\ge1$. As $k_J>100\mu$, we have $s_0\ge k_J+1\ge100\mu+2\ge102$, so $\mu/s_0<\frac1{100}$.

\emph{Step 1: mixing.} By Lemma~\ref{lem-outblocks}(2), the rows of $B_0$ are pairwise distinct and have pairwise inner products at most $\mu$. Applying Lemma~\ref{lem-mixing} to $B_0$ (with $s=s_0$, $q=\mu$, and $\beta^2$ the largest eigenvalue of $B_0B_0^T$ on $\mathbf{1}^\perp$) gives $\motion(\mathfrak{X})\ge n(1-\frac\mu{s_0}-\frac\beta{s_0})$.

\emph{Step 2: local quotient.} For $j\in S$, the entry $h_j$ of $G$ on color $j$ is $|C_v\cap C_y|\le\mu$ ($y\in N_j(v)$, Lemma~\ref{lem-outblocks}(2)), so $\sum_{j\in S}k_jh_j^2\le\mu s_0k_{\widetilde J}\le\mu s_0^2$; also $(K+1)/k_{t}\le2\cdot10^{-6}$ (as $K\ge1$). Let $Q$ be the local quotient of $G$ at $v$. By Lemma~\ref{lem-cc-spectral}, the zero-weight spectral radius $\xi(G)$ of $G$ satisfies
\[\xi(G)\le\rho(Q_{S,S})+\sqrt2\big(\sqrt\mu\,s_0+\sqrt2\cdot10^{-3}\,s_0^2\big).\]

\emph{Step 3: Collatz--Wielandt.} Define a positive weight vector $w\in\mathbb{R}^S_{>0}$ by $w_i=\tau$ if $i\in(\widetilde J)^*$ (i.e.\ $N_i(v)\subseteq C^*_v$) and $w_i=1$ otherwise; by the Collatz--Wielandt inequality, $\rho(Q_{S,S})\le\max_{i\in S}(Q_{S,S}w)_i/w_i$.

 For $y\in N_i(v)$ and $\mathcal{C}\subseteq\Gamma(v)$, put $\Sigma_{\mathcal{C}}(y):=\sum_{z\in\mathcal{C}\setminus\{y\}}|C_y\cap C_z|$. Since $(Q_{S,S})_{i,j}=\sum_{z\in N_j(v)}G(y,z)$ with $G(y,z)=|C_y\cap C_z|$ ($z\ne y$), we bound $(Q_{S,S}w)_i/w_i$ in two cases:
\begin{itemize}\setlength{\itemsep}{2pt}\setlength{\parskip}{0pt}
\item \emph{$i\notin(\widetilde J)^*$ (so $y\notin C^*_v$ and $v\notin C_y$).} Here $(Q_{S,S}w)_i/w_i=\tau\Sigma_{C^*_v\setminus\{v\}}(y)+\Sigma_{\Gamma(v)\setminus C^*_v}(y)$. By Lemma~\ref{lem-outblocks}(1), $|C_y\cap\Gamma(v)|\le\mu$. Each vertex lies in $s_0$ blocks, and every $C_z$ with $z\in C^*_v$ lies in $\Gamma[v]$, so $\Sigma_{C^*_v\setminus\{v\}}(y)\le\mu s_0$. For $\Sigma_{\Gamma(v)\setminus C^*_v}(y)$, vertices in $C_y\cap\Gamma(v)$ contribute at most $\mu s_0$, while every $x\in C_y\setminus\Gamma[v]$ has $c(x,v)=t$ and thus lies in at most $\mu$ blocks $C_z$ with $z\in\Gamma(v)$ (as $z\in\Gamma[x]$), contributing at most $\mu s_0$ more. Hence $\Sigma_{\Gamma(v)\setminus C^*_v}(y)\le2\mu s_0$, giving $(Q_{S,S}w)_i/w_i\le(\tau+2)\mu s_0$.
\item \emph{$i\in(\widetilde J)^*$ (so $y\in C^*_v\setminus\{v\}$).} Here $(Q_{S,S}w)_i/w_i=\Sigma_{C^*_v\setminus\{v\}}(y)+\tau^{-1}\Sigma_{\Gamma(v)\setminus C^*_v}(y)$. Since $C_y\subseteq\Gamma[v]$ and $|C^*_v\setminus\{v\}|=k_{\widetilde J}$, Lemma~\ref{lem-outblocks}(2) gives $\Sigma_{C^*_v\setminus\{v\}}(y)\le k_{\widetilde J}\mu$, while $\Sigma_{\Gamma(v)\setminus C^*_v}(y)\le s_0k_{\widetilde J}<s_0^2$. Hence $(Q_{S,S}w)_i/w_i\le k_{\widetilde J}\mu+s_0^2/\tau$.
\end{itemize}
Choosing $\tau=\sqrt{s_0/\mu}$ gives $\rho(Q_{S,S})\le s_0^2\big(\sqrt{\mu/s_0}+2\mu/s_0\big)<0.12\,s_0^2$.

\emph{Step 4: conclusion.} Since $\mu\ge1$ and $s_0\ge100\mu+2$, we have $\frac{\sqrt\mu}{s_0}<\frac1{100}$, $\frac1{s_0}<\frac1{100}$, and $\sqrt2(\frac{\sqrt\mu}{s_0}+\sqrt2\cdot10^{-3})<0.02$. Thus $\beta^2\le s_0+\xi(G)<(0.01+0.12+0.02)s_0^2<0.25s_0^2$, so $\beta/s_0<\frac12$ and $\motion(\mathfrak{X})\ge n(1-\frac1{100}-\frac12)>n/3$.
\end{proof}

\begin{assumption}[small neighborhood cliques]\label{ass-cliquesmall}
In view of Theorem~\ref{thm-outblocks}, from now on we assume $k_J\le100\mu\le100\varepsilon K$ for every clique color-set $J\subseteq S$. In particular, $k_{H(I)}\le100\mu$ for every $I\subseteq S$ (Lemma~\ref{lem-half1}(1)).
\end{assumption}

Once large neighborhood cliques are excluded, combining Lemma~\ref{lem-layer} with the Perron $L^\infty$ bound (Lemma~\ref{lem-perron}(1)) and the local quotient reduction (Corollary~\ref{cor-local-quotient}) directly yields the spectral bound $\xi(\Gamma)\le(\frac12+3\sqrt\varepsilon)K$.

\begin{corollary}[spectral bound on $\Gamma$]\label{cor-spec-ceiling}
Under Assumptions~\ref{ass-dominant} and~\ref{ass-cliquesmall},
\[\xi(\Gamma)\le\Big(\frac12+3\sqrt\varepsilon\Big)K.\]
\end{corollary}
\begin{proof}
Let $g\in\mathbb{R}^S_{\ge0}$ be a unit Perron vector of $\widehat Q_S$. If $\rho(\widehat Q_S)\le\frac12K$, Corollary~\ref{cor-local-quotient} gives the claim directly. Otherwise $\rho(\widehat Q_S)>\frac12K$, so Lemma~\ref{lem-perron}(1) gives $h_{\max}=\max_i g_i/\sqrt{k_i}\le\sqrt K/\rho(\widehat Q_S)<2.1/\sqrt K$. By Cauchy--Schwarz, $s_g=\sum_i g_i\sqrt{k_i}\le\sqrt K$. Applying Lemma~\ref{lem-layer} with $k_{\mathrm{cl}}\le100\mu$ yields $\rho(\widehat Q_S)=g^T\widehat Q_S g\le\frac12K+213\mu<(\frac12+213\varepsilon)K$, and Corollary~\ref{cor-local-quotient} (with $213\varepsilon<\sqrt\varepsilon$) concludes.
\end{proof}

\section{Extracting a point structure from a sparse complement}\label{sec-extract}

We now work under Assumptions~\ref{ass-dominant} and~\ref{ass-cliquesmall}, with $n\ge n_0(d)$. If $q(\Gamma)+\xi(\Gamma)<(1-\frac\kappa3)K$, Babai's spectral mixing lemma (Lemma~\ref{lem-mixing}) immediately yields $\motion(\mathfrak{X})\ge\frac\kappa3n$. Otherwise, $q(\Gamma)+\xi(\Gamma)\ge(1-\frac\kappa3)K$. Combined with $\xi(\Gamma)\le(\frac12+3\sqrt\varepsilon)K$ (Corollary~\ref{cor-spec-ceiling}), this forces $q(\Gamma)\ge(\frac12-\frac\kappa3-3\sqrt\varepsilon)K$. Our analysis then divides into two cases: when $q(\Gamma)\le(\frac12+\frac\kappa3)K$, each neighborhood splits into two cliques (\S\ref{sec-small}); when $q(\Gamma)>(\frac12+\frac\kappa3)K$, a color $t$ attaining $\lambda_t=q(\Gamma)$ yields a family of maximal cliques covering almost every neighborhood by $2\le p\le d$ cliques (\S\ref{sec-large}). Both branches produce a \emph{point structure}, defined next, which serves as the modular interface to Section~\ref{sec-ps}, generalizing the clique geometry step of \cite{Babai-str-reg,kivva-rank4} to arbitrary rank $r\ge5$ where the number of common neighbors of adjacent pairs is no longer uniform.

Since $\mu\le\varepsilon K$, $K\ge1/\varepsilon$ (Lemma~\ref{lem-cc-param}), and $\varepsilon=10^{-15}d^{-8}=10^{-10}\kappa d^{-6}$, we have the single slack bound
\begin{equation}\label{eq-mu-absorb}
\mu+1\le2\varepsilon K=2\cdot10^{-10}\kappa d^{-6}K,
\end{equation}
 which allows us to absorb the $(\mu+1)$-error terms into a small multiple of $\kappa K$.

\subsection{Target geometry: point structures}\label{sec-ps-def}

Given an injective map $\phi:V\to\binom{\mathcal{P}}{p}$ with image $\mathcal{T}=\phi(V)$ of $p$-element \emph{blocks} covering $\mathcal{P}$ (i.e., $\bigcup_{T\in\mathcal{T}}T=\mathcal{P}$), write $b_x:=|\{T\in\mathcal{T}:x\in T\}|$ for the \emph{block-degree} of $x\in\mathcal{P}$ ($b_{\min}:=\min_x b_x$, $b_{\max}:=\max_x b_x$) and $C(x,y):=|\{T\in\mathcal{T}:x,y\in T\}|$ for $x\ne y$.

\begin{definition}[Point structure]\label{def-ps}
Let $\mathfrak{X}=(V,c)$ be a PCC of rank $r\geq 3$ with an undirected color $r-1$, and let $p,d\ge2$ be integers and $\zeta>0$. A \emph{point structure} $(\phi,I)$ with parameters $(p,d,\zeta)$ (where $p$ is called its \emph{width}) consists of a block map $\phi:V\to\binom{\mathcal{P}}{p}$ as above and a non-empty self-paired color subset $I=I^*$ satisfying:
\begin{enumerate}\setlength{\itemsep}{2pt}\setlength{\parskip}{0pt}
\item[(P1)] $|T\cap U|$ depends only on $c(T,U)$, and $\Aut(\mathfrak{X})$ admits a compatible action on $\mathcal{P}$ ($\phi(gv)=g(\phi(v))$).
\item[(P2)] $|T\cap U|=p-1$ whenever $c(T,U)\in I$, and $C(x,y)\le\zeta b_{\min}$ for all distinct $x,y\in\mathcal{P}$.
\item[(P3)] $|T\cap U|=0$ whenever $c(T,U)=r-1$, and for every $T\in\mathcal{T}$ and $x\notin T$, at most $\zeta b_{\min}$ blocks $U\ni x$ have $c(T,U)\ne r-1$.
\item[(P4)] $p\le d$, and $\operatorname{diam}(X_{i,i^*})\le d$ for every $i\in I$.
\end{enumerate}
\end{definition}

We write $S_j$ for the set of colors $i$ such that $|T\cap U|=j$ whenever $c(T,U)=i$ (so $I\subseteq S_{p-1}$), and $B$ for the $V\times\mathcal{P}$ block--point incidence matrix $B(T,x)=\mathbf{1}[x\in T]$.

\begin{definition}[pencils, parts, full replacement]\label{def-ps-full}
Given a point structure $(\phi,I)$ as in Definition~\ref{def-ps}, the \emph{pencil} of a $(p-1)$-subset $A$ of a block is 
\[\mathrm{Pen}(A):=\{z\in\mathcal{P}:A\cup\{z\}\in\mathcal{T}\},\] of size $|\mathrm{Pen}(A)|$; points in a common pencil are called \emph{pencil-mates}, and the connected components of the pencil-mate graph are called \emph{parts}.

We say that $(\phi,I)$ has \emph{full replacement} if every point $y$ of every block $T$ can be replaced along an $I$-edge (i.e.\ there is a block $U$ with $c(T,U)\in I$ and $T\cap U=T\setminus\{y\}$), and all pencil sizes lie in a window $[\bar s,\bar s+p-1]$ for some integer $\bar s$.
\end{definition}

\begin{remark}\label{rem-ps-auto}
The replacement clause together with (P3) automatically implies $C(x,y)\le \zeta b_{\min}$: replacing $x$ in a block $T_0\supseteq\{x,y\}$ yields a block $T\ni y$ avoiding $x$, so every block $U\supseteq\{x,y\}$ meets $T$ and hence has $c(T,U)\ne r-1$.
\end{remark}

Throughout Sections~\ref{sec-extract}--\ref{sec-fis}, our point structures $(\phi,I)$ with parameters $(p,d,\zeta)$ satisfy the standing regularity condition
\begin{equation}\label{eq-const}
b_{\max}\le2b_{\min},\qquad\frac{K+1}n\le\frac{\zeta}{16},\qquad \zeta\le10^{-6}d^{-6},
\end{equation}
where $K=n-1-k_{r-1}$. (Since $p\le d$ and $d\ge2$,~\eqref{eq-const} implies $10^5p^4(p+d)^2\zeta<1$ and all derived bounds collected in Appendix~\ref{sec-constants}.)

\subsection{Case 1 (\texorpdfstring{$q(\Gamma)\approx K/2$}{q(Gamma) ~ K/2}): width-\texorpdfstring{$2$}{2} point structures}\label{sec-small}

\begin{assumption}[Case~1 setup]\label{ass-case1}
Assumptions~\ref{ass-dominant} and~\ref{ass-cliquesmall} hold (with $n\ge n_0(d)$), $q(\Gamma)+\xi(\Gamma)\ge(1-\frac\kappa3)K$, and $q(\Gamma)\le(\frac12+\frac\kappa3)K$.
\end{assumption}

The model cases are $\mathfrak{J}(m,2)$ and $\mathfrak{H}(2,m)$, where each neighborhood $\Gamma(v)$ is a disjoint union of two cliques of size $\approx K/2$ and every neighbor of $v$ has $\lambda_i\approx K/2$. We first use the local quadratic-form bound (Lemma~\ref{lem-layer}) to force $\lambda_i\ge\frac5{12}K$ for almost all neighbors of $v$, then cover almost all of each neighborhood by two disjoint cliques and extend them uniquely to maximal cliques of $\Gamma$, which serve as the points of a width-$2$ point structure.

\begin{lemma}\label{prop-equalize}
Under Assumption~\ref{ass-case1}, let $B'=\{i\in S:\lambda_i\ge\frac5{12}K\}$. Then $k_{S\setminus B'}\le K/24$.
\end{lemma}
\begin{proof}
Since $\rho(\widehat Q_S)$ is close to $K/2$ while Lemma~\ref{lem-layer} bounds it by roughly $\frac12\langle g,v_S\rangle^2$, the Perron vector $g$ of $\widehat Q_S$ must align with $v_S/\sqrt K$, forcing almost all of $S$ (weighted by degree) to satisfy $\lambda_i\approx K/2$.

Put $\eta_0=\frac{2\kappa}3+2\sqrt{\varepsilon}<1.7\cdot10^{-6}$ (Appendix~\ref{sec-constants}) and $v_S=(\sqrt{k_i})_{i\in S}$. By Corollary~\ref{cor-local-quotient},
\[\rho(\widehat Q_S)\ge\xi(\Gamma)-2\sqrt{\varepsilon}\,K\ge(\tfrac12-\eta_0)K.\]
Let $g\in\mathbb{R}^S_{\ge0}$ be the unit Perron vector of $\widehat Q_S$, and write $s_g=\langle g,v_S\rangle=\gamma\sqrt K$ with $0<\gamma\le1$.

\emph{Quadratic-form bound.} By Lemma~\ref{lem-perron}(1), $h_{\max}=\max_{i\in S}g_i/\sqrt{k_i}\le\sqrt K/\rho(\widehat Q_S)\le2.1/\sqrt K$. Applying Lemma~\ref{lem-layer} on $S$ (with $k_{\mathrm{cl}}\le100\mu$ by Assumption~\ref{ass-cliquesmall}) and using $s_g\le\sqrt K$, we obtain
\[\rho(\widehat Q_S)=g^T\widehat Q_S g\le\frac{s_g^2}2+101\mu s_gh_{\max}\le\frac{\gamma^2}2K+213\mu.\]
Hence $\gamma^2\ge1-\eta_1$ with $\eta_1=2\eta_0+426\varepsilon<3.5\cdot10^{-6}$, and
\[\|g-v_S/\sqrt K\|^2=2-2\gamma\le2(1-\gamma^2)\le2\eta_1.\]

\emph{Weighted conclusion.} By~\eqref{eq-avg}, $(\widehat Q_S v_S)_i=\sqrt{k_i}\,\lambda_i$, so $\rho(\widehat Q_S)s_g=g^T\widehat Q_S v_S=\sum_{i\in S}g_i\sqrt{k_i}\,\lambda_i$. Put $\lambda''=(\frac12+\frac\kappa3)K$, so $0\le\lambda''-\lambda_i<K$ for every $i\in S$. Since $s_g\le\sqrt K$ and $\frac\kappa3<\eta_0$,
\[\sum_{i\in S}g_i\sqrt{k_i}(\lambda''-\lambda_i)=\big(\lambda''-\rho(\widehat Q_S)\big)s_g\le\Big(\frac\kappa3+\eta_0\Big)K\sqrt K\le2\eta_0K\sqrt K.\]
By Cauchy--Schwarz, using $0\le\lambda''-\lambda_i\le K$ and $\|v_S\|^2=K$,
\[\sum_{i\in S}k_i(\lambda''-\lambda_i)=\sqrt K\Big(\sum_{i\in S}g_i\sqrt{k_i}(\lambda''-\lambda_i)+\sum_{i\in S}\big(\tfrac{\sqrt{k_i}}{\sqrt K}-g_i\big)\sqrt{k_i}(\lambda''-\lambda_i)\Big)\le\big(2\eta_0+\sqrt{2\eta_1}\big)K^2.\]
Every $i\in S\setminus B'$ has $\lambda''-\lambda_i>\frac K{12}$, so $k_{S\setminus B'}\le12(2\eta_0+\sqrt{2\eta_1})K<0.033K\le K/24$.
\end{proof}

Once almost every neighbor of $v$ shares $\lambda_i\ge\frac5{12}K$ common neighbors with $v$, three pairwise non-adjacent such neighbors cannot fit inside $\Gamma(v)$ (their neighborhoods would overlap by too much). Thus the $(r-1)$-graph on $N_{B'}(v)$ is triangle-free, which splits $\Gamma(v)$ into two large cliques and yields a canonical family $\mathcal{M}_2$ of maximal cliques.

\begin{lemma}\label{lem-small-cliques}
Under Assumption~\ref{ass-case1}, let $\mathcal{M}_2$ be the set of all maximal cliques of $\Gamma$ of size at least $K/3$. Then every vertex $v\in V$ lies in exactly two cliques $M_1(v),M_2(v)\in\mathcal{M}_2$, with remainder $W_v:=\Gamma(v)\setminus(M_1(v)\cup M_2(v))$ of size $|W_v|\le\frac14K+2\mu$; every $M\in\mathcal{M}_2$ satisfies $\frac38K-\mu<|M|\le(\frac12+\frac\kappa3)K+2$; and any two distinct $M,M'\in\mathcal{M}_2$ meet in at most one vertex.
\end{lemma}
\begin{proof}
\emph{Step 1: two cliques at every vertex.} By Lemma~\ref{prop-equalize}, $B'=\{i\in S:\lambda_i\ge\frac5{12}K\}$ satisfies $k_{S\setminus B'}\le K/24$. Fix $v\in V$ and put $V':=N_{B'}(v)$, so $|V'|=k_{B'}\ge\frac{23}{24}K$ and $|\Gamma(v)\setminus V'|\le\frac1{24}K$. Let $H_v$ be the graph on $V'$ of $(r-1)$-pairs. First, $H_v$ is triangle-free: three pairwise $(r-1)$-related $y_1,y_2,y_3\in V'$ would give three subsets $\Gamma(v)\cap\Gamma(y_a)$ of $\Gamma(v)$, each of size at least $\frac5{12}K$, with pairwise intersections at most $\mu$, impossible as $\frac54K-3\mu>K$. Second, $H_v$ has at least one edge $xy$: otherwise $V'$ is a clique of $\Gamma$, so any $x\in V'$ satisfies $q(\Gamma)\ge\lambda_{c(v,x)}\ge|V'|-1\ge\frac{23}{24}K-1>(\frac12+\frac\kappa3)K\ge q(\Gamma)$, a contradiction.

Put $P_x:=\Gamma(x)\cap V'$ and $P_y:=\Gamma(y)\cap V'$. Then $|P_x|,|P_y|\ge(\frac5{12}-\frac1{24})K=\frac38K$ and $|P_x\cap P_y|\le|\Gamma(x)\cap\Gamma(y)|=\mu$, while $x,y\notin P_x\cup P_y$. Every $z\in P_x\setminus P_y$ lies in $V'\setminus\Gamma[y]$, so $c(y,z)=r-1$; hence two non-adjacent $z,z'\in P_x\setminus P_y$ would form a triangle $\{y,z,z'\}$ in $H_v$, impossible. Thus $\tilde P_x:=(P_x\setminus P_y)\cup\{x\}$ and $\tilde P_y:=(P_y\setminus P_x)\cup\{y\}$ are disjoint cliques of $\Gamma$ in $V'$, each of size at least $\frac38K-\mu+1>\frac13K$, and $\Gamma(v)\setminus(\tilde P_x\cup\tilde P_y)$ has size at most $K-2(\frac38K-\mu+1)<\frac14K+2\mu$.

\emph{Step 2: maximal cliques.} Clearly $\mathcal{M}_2$ is canonically defined from $\Gamma$, hence $\Aut(\mathfrak{X})$-invariant. Fix $v\in V$. Since $\tilde P_x\cup\{v\}$ and $\tilde P_y\cup\{v\}$ are cliques of size $>\frac38K-\mu>\frac13K>\mu$, Lemma~\ref{lem-clique-dich} embeds each in a unique maximal clique $M_1(v),M_2(v)\in\mathcal{M}_2$, and $W_v\subseteq\Gamma(v)\setminus(\tilde P_x\cup\tilde P_y)$ has size $|W_v|\le\frac14K+2\mu$. Because $x\in M_1(v)$, $y\in M_2(v)$, and $c(x,y)=r-1$, we have $M_1(v)\ne M_2(v)$. No third $M_3\in\mathcal{M}_2$ can contain $v$: otherwise $M_3\setminus\{v\}\subseteq M_1(v)\cup M_2(v)\cup W_v$, so Lemma~\ref{lem-clique-dich} gives $|M_3|\le1+2\mu+|W_v|\le\frac14K+4\mu+1<K/3$, a contradiction.

Every $M\in\mathcal{M}_2$ contains $\tilde P_x\cup\{v\}$ or $\tilde P_y\cup\{v\}$ for any $v\in M$, so $|M|>\frac38K-\mu$, while picking distinct $u,w\in M$ gives $|M|\le q(\Gamma)+2\le(\frac12+\frac\kappa3)K+2$.

 Two distinct $M,M'\in\mathcal{M}_2$ meet in at most one vertex: if $u\ne z$ lay in $M\cap M'$, then
\[q(\Gamma)\ge\lambda_{c(u,z)}\ge|M|+|M'|-|M\cap M'|-2>\tfrac23K-\mu-2>(\tfrac12+\tfrac\kappa3)K\ge q(\Gamma). \qedhere\]
\end{proof}

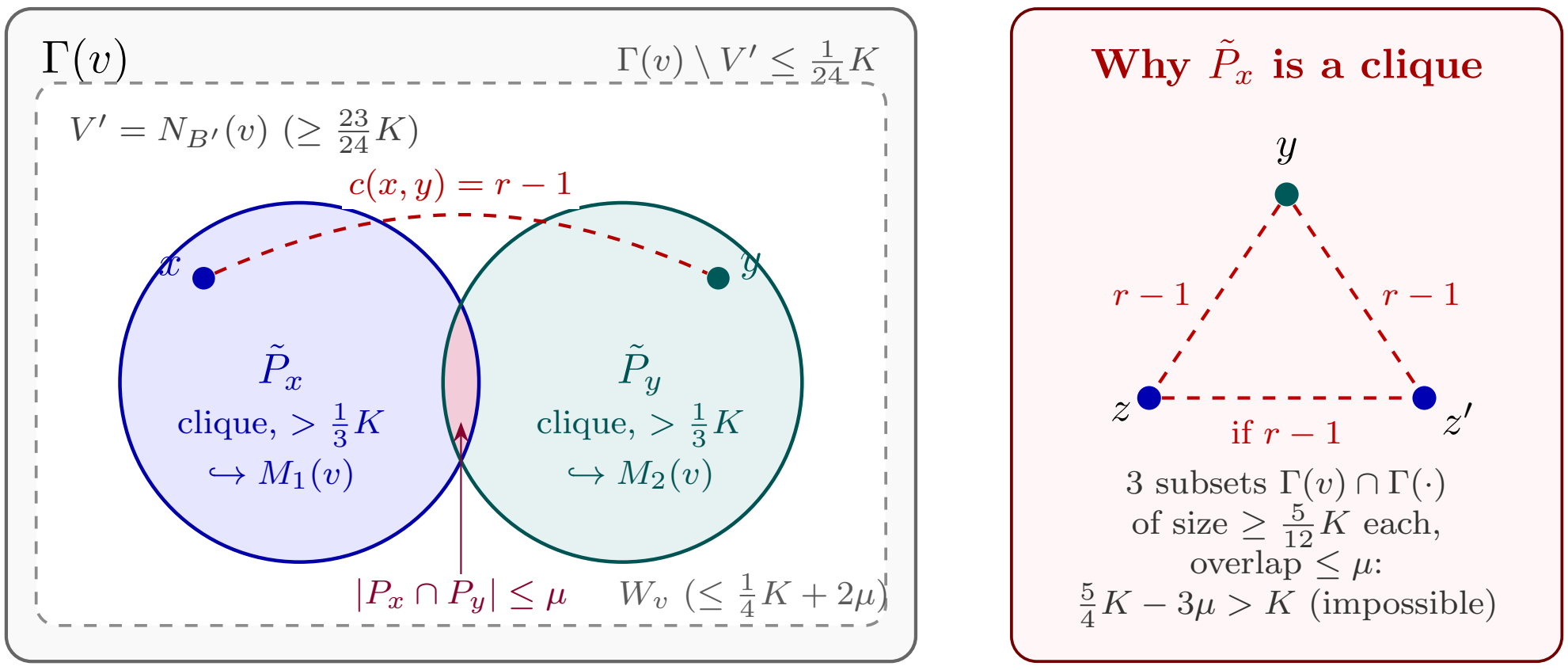
\begin{figure}[ht]
\centering
\begin{tikzpicture}[
  >=Stealth,
  font=\footnotesize,
  lbl/.style={align=center}
]
  \begin{scope}
    \draw[rounded corners=6pt, fill=gray!5, draw=black!60, line width=0.8pt] (-3.8,-2.55) rectangle (3.8,2.9);
    \node[anchor=north west, font=\small\bfseries] at (-3.65,2.8) {$\Gamma(v)$};
    \node[anchor=north east, font=\scriptsize, text=black!70] at (3.65,2.78) {$\Gamma(v)\setminus V'\le\frac1{24}K$};

    \draw[rounded corners=5pt, fill=white, draw=black!45, dashed, line width=0.7pt] (-3.55,-2.25) rectangle (3.55,2.28);
    \node[anchor=north west, font=\scriptsize, text=black!75] at (-3.42,2.2) {$V'=N_{B'}(v)$ ($\ge\frac{23}{24}K$)};

    \fill[blue!10] (-1.35,-0.22) circle (1.5);
    \fill[teal!10] ( 1.35,-0.22) circle (1.5);
    \begin{scope}
      \clip (-1.35,-0.22) circle (1.5);
      \fill[purple!20] (1.35,-0.22) circle (1.5);
    \end{scope}
    \draw[blue!65!black, line width=0.85pt] (-1.35,-0.22) circle (1.5);
    \draw[teal!65!black, line width=0.85pt] ( 1.35,-0.22) circle (1.5);

    \node[circle, fill=blue!70!black, inner sep=1.9pt, label={[left=1pt, font=\footnotesize, text=blue!70!black]$x$}] (x) at (-2.15,0.65) {};
    \node[circle, fill=teal!70!black, inner sep=1.9pt, label={[right=1pt, font=\footnotesize, text=teal!70!black]$y$}] (y) at ( 2.15,0.65) {};

    \draw[dashed, thick, red!70!black] (x) to[out=24, in=156] node[above=1pt, font=\scriptsize, fill=white, inner sep=1.5pt] {$c(x,y)=r-1$} (y);

    \node[lbl, text=blue!65!black] at (-1.5,-0.52) {\textbf{$\tilde P_x$}\\{\scriptsize clique, $>\frac13K$}\\{\scriptsize $\hookrightarrow M_1(v)$}};
    \node[lbl, text=teal!65!black] at ( 1.5,-0.52) {\textbf{$\tilde P_y$}\\{\scriptsize clique, $>\frac13K$}\\{\scriptsize $\hookrightarrow M_2(v)$}};

    \draw[->, thin, purple!70!black] (0,-1.88) -- (0,-0.55);
    \node[font=\scriptsize, text=purple!70!black, fill=white, inner sep=1pt] at (0,-2.0) {$|P_x\cap P_y|\le\mu$};

    \node[font=\scriptsize, text=black!65] at (2.45,-2.0) {$W_v$ ($\le\frac14K+2\mu$)};
  \end{scope}

  \begin{scope}[xshift=6.9cm]
    \draw[rounded corners=6pt, fill=red!3, draw=red!45!black, line width=0.7pt] (-2.3,-2.55) rectangle (2.3,2.9);
    \node[lbl, font=\footnotesize\bfseries, text=red!65!black] at (0,2.45) {Why $\tilde P_x$ is a clique};

    \node[circle, fill=teal!70!black, inner sep=2pt, label={[above, font=\footnotesize]$y$}] (ty) at (0, 1.35) {};
    \node[circle, fill=blue!70!black, inner sep=2pt, label={[below left, font=\footnotesize]$z$}] (tz1) at (-1.15, -0.35) {};
    \node[circle, fill=blue!70!black, inner sep=2pt, label={[below right, font=\footnotesize]$z'$}] (tz2) at ( 1.15, -0.35) {};

    \draw[dashed, thick, red!75!black] (ty) -- (tz1) node[midway, left=2pt, font=\scriptsize] {$r-1$};
    \draw[dashed, thick, red!75!black] (ty) -- (tz2) node[midway, right=2pt, font=\scriptsize] {$r-1$};
    \draw[dashed, thick, red!75!black] (tz1) -- (tz2) node[midway, below=1pt, font=\scriptsize] {if $r-1$};

    \node[lbl, font=\scriptsize, text=black!80] at (0, -1.6)
      {3 subsets $\Gamma(v)\cap\Gamma(\cdot)$\\
       of size $\ge\frac5{12}K$ each,\\
       overlap $\le\mu$:\\
       $\frac54K-3\mu > K$ (impossible)};
  \end{scope}
\end{tikzpicture}
\caption{Neighborhood split in Case~1 (Lemma~\ref{lem-small-cliques}): inside $V'=N_{B'}(v)$, the $(r-1)$-graph $H_v$ is triangle-free (right), so picking a non-edge $xy$ forces $\tilde P_x=(P_x\setminus P_y)\cup\{x\}$ and $\tilde P_y=(P_y\setminus P_x)\cup\{y\}$ to be disjoint cliques of size $>\frac13 K$ extending uniquely to $M_1(v), M_2(v)\in\mathcal{M}_2$ (left).}\label{fig-case1-split}
\end{figure}

Assigning each vertex $v$ the pair $\{M_1(v),M_2(v)\}\in\binom{\mathcal{M}_2}{2}$ (Figure~\ref{fig-case1-split}) now produces the desired width-$2$ point structure; constant clique size $b_M$ follows once a semiregular bipartite graph on $\mathcal{M}_2$ is ruled out using connectivity of $X_i$.

\begin{proposition}\label{prop-small}
Under Assumption~\ref{ass-case1}, $\mathfrak{X}$ admits a point structure $(\phi,I)$ with parameters $(2,d,32\varepsilon)$ and full replacement satisfying~\eqref{eq-const}.
\end{proposition}
\begin{proof}
Let $\mathcal{M}_2$ and $M_1(v),M_2(v),W_v$ be as in Lemma~\ref{lem-small-cliques}. Then $\phi(v):=\{M_1(v),M_2(v)\}$ defines an injective map $\phi:V\to\binom{\mathcal{M}_2}{2}$. Put $\mathcal{P}=\mathcal{M}_2$, $\zeta=32\varepsilon$, and $S_1=\{i\in S:\lambda_i\ge K/3\}=S_1^*$.

\emph{(P1).} For $u\ne z$: if $|\phi(u)\cap\phi(z)|=1$, say $\{M\}$, then $\lambda_{c(u,z)}\ge|M|-2>\frac38K-\mu-2>K/3$; if $|\phi(u)\cap\phi(z)|=0$, then $\Gamma(u)\subseteq M_1(u)\cup M_2(u)\cup W_u$ and Lemma~\ref{lem-clique-dich} give $\lambda_{c(u,z)}\le2\mu+|W_u|\le\frac14K+4\mu<K/3$. Thus $|\phi(u)\cap\phi(z)|=\mathbf{1}[\lambda_{c(u,z)}\ge K/3]$ depends only on $c(u,z)$, $S_1$ is the exact set of colors of intersection size $1$, and color $r-1$ has intersection size $0$. Every $M\in\mathcal{M}_2$ has $|M|>0$, and $\Aut(\mathfrak{X})$ acts compatibly on $\mathcal{M}_2$.

 \emph{(P2) and full replacement.} Take $I=S_1$. As $|M_1(v)|,|M_2(v)|\ge2$, $I\ne\emptyset$ and each $M_a(v)\in\phi(v)$ is replaced by picking $z\in M_{3-a}(v)\setminus\{v\}$. Let $Y$ be the graph on $\mathcal{M}_2$ with edge set $\mathcal{T}=\phi(V)$. Since $X_{S_1}$ contains $X_i$ ($i\in S_1$), $X_{S_1}$ and $Y$ are connected (Lemma~\ref{lem-walk}(2)). For every edge $T=\{M_1,M_2\}$, its $X_{S_1}$-neighbors are $(M_1\setminus\{v\})\sqcup(M_2\setminus\{v\})$, so $b_{M_1}+b_{M_2}=k_{S_1}+2$. Hence $Y$ is either regular of degree $(k_{S_1}+2)/2$, or semiregular bipartite with side degrees $d_1\ne d_2$.

\emph{Excluding the bipartite case.} If $Y$ is semiregular bipartite with sides $\mathcal{M}_2=L_1\sqcup L_2$ of degrees $d_1\ne d_2$, then $Y$ is triangle-free. Hence for any pair $(T,T')$ of color $i\in S_1$ sharing a point $M_1$, their common $X_{S_1}$-neighbors are precisely the other edges incident to $M_1$, giving $p^i_{S_1,S_1}=b_{M_1}-2\in\{d_1-2,d_2-2\}$. Because $d_1\ne d_2$, the side $L_a$ containing the shared point $M_1$ is determined by the color $i$: every $X_i$-step keeps the point in $L_a$ fixed. As $|L_a|\ge d_{3-a}\ge2$, this contradicts connectivity of $X_i$.

Therefore $Y$ is regular of degree $b_M=(k_{S_1}+2)/2$, and every pencil $|\mathrm{Pen}(\{M\})|=b_M$ has the exact same size $\bar s=(k_{S_1}+2)/2$.

 \emph{(P3), (P4), and~\eqref{eq-const}.} For $T=\phi(v)$ and $M\notin T$, we have $v\notin M$, so Lemma~\ref{lem-clique-dich} gives at most $|\Gamma(v)\cap M|\le\mu\le3\varepsilon b_{\min}\le \zeta b_{\min}$ blocks through $M$ of color $\ne r-1$ from $T$ (as $b_{\min}>K/3$). Also $b_{\max}=b_{\min}$, $(K+1)/n\le2\varepsilon=\zeta/16$, $p=2\le d$, every $i\in S_1$ has $\operatorname{diam}(X_{i,i^*})\le d$, and $\zeta=32\varepsilon=3.2\cdot10^{-14}d^{-8}\le10^{-6}d^{-6}$.

Thus $(\phi,I)$ is a point structure with parameters $(2,d,32\varepsilon)$ and full replacement satisfying~\eqref{eq-const}.
\end{proof}

\subsection{Case 2 (\texorpdfstring{$q(\Gamma)>K/2$}{q(Gamma) > K/2}): maximal cliques and points}\label{sec-large}

\begin{assumption}[Case~2 setup]\label{ass-case2}
Assumptions~\ref{ass-dominant} and~\ref{ass-cliquesmall} hold, $q(\Gamma)+\xi(\Gamma)\ge(1-\frac\kappa3)K$, and $q(\Gamma)>(\frac12+\frac\kappa3)K$. We fix a color $t\in S$ attaining $\lambda_t=q(\Gamma)$ (so $p^{r-1}_{t^*,t}=0$ and $N_t[v]$ is a clique of $\Gamma$ by Lemma~\ref{lem-half1}(2)).
\end{assumption}

\paragraph{Plan and model case.} The $t$-neighbors $y$ of $v$ share almost the entire $\Gamma$-neighborhood of $v$, missing only the set $U^t_v(y)=\Gamma(v)\setminus\Gamma[y]$ of size $\tau K$ ($\frac{0.99}d\le\tau<\frac12$). In the model case $\mathfrak{J}(m,d)$ ($d\ge3$, $m$ large), $r-1$ is ``disjoint'', $\Gamma$ is ``meet'', and $t$ is ``share $d-1$ points'', so $\lambda_t\approx(1-\frac1d)K$ and $\tau\approx\frac1d$; for a $d$-subset $v$ and $y=(v\setminus\{x\})\cup\{x'\}$, $U^t_v(y)$ consists of the $d$-subsets meeting $v$ only in $x$ (and avoiding $x'$), and its unique maximal clique $M^t_v(y)$ is the set of all $d$-subsets containing $x$. We proceed in three stages: (i) split $S\setminus\{t,t^*\}$ into inner and outer colors and show that the top eigenvalue of $\widehat Q_S$ sits on the outer colors, yielding a large set of outer colors having $\lambda_i$ near $\tau K$ (the \emph{heavy} set) (Theorem~\ref{thm-caseII}); (ii) extract a local clique $F^t_v(y)\subseteq U^t_v(y)$ of size $\approx\tau K$ around the heavy vertices $H_v(y)\subseteq U^t_v(y)$ (Lemmas~\ref{lem-heavy}--\ref{lem-att}); and (iii) extend each $F^t_v(y)$ to a unique maximal clique $M^t_v(y)$, obtaining a point structure of width $2\le p\le d$ (Theorem~\ref{prop-ps}).

\subsubsection{Inner--outer decomposition and the heavy set}\label{sec-setup}

\begin{lemma}\label{lem-largeZ}
Under Assumption~\ref{ass-case2}, $p^{r-1}_{x,y}=0$ for all $x,y\in\{t,t^*\}$; in particular $k_t\le100\mu$. Put $\delta:=\dist_{t,t^*}(r-1)$. Then $3\le\delta\le d$ and, with $\tau K:=K-1-\lambda_t$, we have $\frac{0.99}d\le\tau\le\frac12-\frac\kappa3$.
\end{lemma}
\begin{proof}
If $c(y_0,y_1),c(y_1,y_2)\in\{t,t^*\}$ and $c(y_0,y_2)=r-1$, then $\Gamma(y_1)\cap\Gamma(y_0)$ and $\Gamma(y_1)\cap\Gamma(y_2)$ each have size $\lambda_t$ (as $\lambda_{t^*}=\lambda_t$) inside $\Gamma(y_1)$, and their intersection lies in $\Gamma(y_0)\cap\Gamma(y_2)$; hence $\mu\ge2\lambda_t-K\ge\frac{2\kappa}3K>\varepsilon K$, a contradiction. Thus $p^{r-1}_{x,y}=0$ for $x,y\in\{t,t^*\}$, so $\{t\}$ is a clique color-set (giving $k_t\le100\mu$ by Assumption~\ref{ass-cliquesmall}) and $\delta\ge3$; also $\delta\le\operatorname{diam}(X_{t,t^*})\le d$. Along a shortest $X_{t,t^*}$-walk $y_0,\ldots,y_\delta$ with $c(y_0,y_\delta)=r-1$, put $G_{j}=\Gamma(y_0)\cap\Gamma(y_{j})$. Inside $\Gamma(y_{j})$, $G_{j}$ and $\Gamma(y_{j})\cap\Gamma(y_{j+1})$ meet in at least $|G_{j}|+\lambda_t-K$ vertices, all in $G_{j+1}$. Hence $\mu\ge|G_\delta|\ge\delta\lambda_t-(\delta-1)K$, that is,
\begin{equation}\label{eq-rho}
\tau\ge\frac1\delta-\frac{\mu+\delta}{\delta K}.
\end{equation}
As $\delta\le d$, $\mu\le\varepsilon K$, and $K\ge1/\varepsilon$, this gives $\tau\ge\frac1d-2\varepsilon\ge\frac{0.99}d$. The upper bound $\tau\le\frac12-\frac\kappa3$ is $\lambda_t\ge(\frac12+\frac\kappa3)K$.
\end{proof}

Note that $t$ and $t^*$ play completely symmetric roles in Lemma~\ref{lem-largeZ}, since $\lambda_{t^*}=\lambda_t$ and $k_{t^*}=k_t$. Every color in $\Gamma(v)$ splits according to whether it ever falls into $U^s_v(y)$ for some $y\in N_s(v)$ ($s$-outer) or remains adjacent to all of $N_s(v)$ ($s$-inner).

\begin{definition}[inner and outer colors]\label{def-inner}
Fix $v\in V$ and an orientation $s\in\{t,t^*\}$. For $y\in N_s(v)$ put $U^s_v(y)=\Gamma(v)\setminus\Gamma[y]$; it has $K-1-\lambda_t=\tau K$ elements, and $x\in U^s_v(y)$ iff $x\in\Gamma(v)$ and $c(y,x)=r-1$. A color $i\in S\setminus\{s\}$ is \emph{$s$-outer} if $p^i_{s,r-1}>0$, i.e.\ every $x\in N_i(v)$ has some $y\in N_s(v)$ with $c(y,x)=r-1$; otherwise it is \emph{$s$-inner}, and then $N_i(v)\subseteq\Gamma(y)$ for all $y\in N_s(v)$. Write $\mathrm{Out}^s,\mathrm{In}^s$ for these sets, and put $V_{\mathcal{I}}(u):=N_{\mathcal{I}}(u)$ (abbreviated $V_{\mathcal{I}}=N_{\mathcal{I}}(v)$ when $v$ is fixed). Set also
\[\mathrm{Out}:=\mathrm{Out}^t\cup\mathrm{Out}^{t^*},\qquad \mathrm{In}:=\mathrm{In}^t\cap\mathrm{In}^{t^*}.\]
\end{definition}

Since $p^{r-1}_{x,y}=0\text{ for all }x,y\in\{t,t^*\}$ (Lemma~\ref{lem-largeZ}), if $t$ is oriented then $s^*$ is $s$-inner; hence $\mathrm{Out}^t,\mathrm{Out}^{t^*}\subseteq S\setminus\{t,t^*\}$ and $S\setminus\{t,t^*\}=\mathrm{Out}\sqcup\mathrm{In}$ is a disjoint partition whether $t=t^*$ or $t\ne t^*$. Every vertex of $V_{\mathrm{In}}$ is adjacent to all of $N_{t,t^*}(v)$.

\begin{lemma}\label{lem-sigma1}
Under Assumption~\ref{ass-case2}, for $s\in\{t,t^*\}$:
\begin{enumerate}
\item Every $i\in\mathrm{Out}$ has $\lambda_i\le K+\mu-\lambda_t$.
\item For every $y\in N_s(v)$, we have $U^s_v(y)\subseteq V_{\mathrm{Out}^s}$, and every $x\in U^s_v(y)$ has at most $\mu$ neighbors in $\Gamma(v)\setminus U^s_v(y)$.
\item An $s$-outer vertex of $\Gamma(v)$ has at most $\mu$ $s$-inner neighbors. Consequently, every $x\in V_{\mathrm{Out}}$ has at most $\mu$ neighbors in $V_{\mathrm{In}}$, and $e(V_{\mathrm{In}},V_{\mathrm{Out}})\le\mu K$.
\end{enumerate}
\end{lemma}
\begin{proof}
(1) Take $y\in N_s(v)$, $x\in N_i(v)$ with $c(y,x)=r-1$; $\Gamma(v)\cap\Gamma(y)$ and $\Gamma(v)\cap\Gamma(x)$ lie in $\Gamma(v)$ and meet inside $\Gamma(x)\cap\Gamma(y)$.
(2) $N_s[v]$ is a clique, so $U^s_v(y)\cap N_s(v)=\emptyset$, and $x\in U^s_v(y)$ has $c(y,x)=r-1$. Also $\Gamma(v)=\{y\}\sqcup(\Gamma(v)\cap\Gamma(y))\sqcup U^s_v(y)$, and neighbors of $x$ in $\Gamma(v)\cap\Gamma(y)$ are common neighbors of an $(r-1)$-pair.
(3) Every $s$-inner vertex of $\Gamma(v)$ lies in $\Gamma(y)$ for the $y$ of~(2), so it is among the at most $\mu$ neighbors of $x$ outside $U^s_v(y)$. In particular, any $x\in V_{\mathrm{Out}}$ lies in $V_{\mathrm{Out}^s}$ for some $s\in\{t,t^*\}$, and since $\mathrm{In}\subseteq\mathrm{In}^s$, $x$ has at most $\mu$ neighbors in $V_{\mathrm{In}}$. Summing over the at most $K$ vertices of $V_{\mathrm{Out}}$ gives $e(V_{\mathrm{In}},V_{\mathrm{Out}})\le\mu K$.
\end{proof}

Lemma~\ref{lem-sigma1}(3) shows that $V_{\mathrm{Out}}$ and $V_{\mathrm{In}}$ are nearly disconnected inside $\Gamma(v)$ (with at most $\mu K$ cross-edges). Consequently, the local quotient matrix $\widehat Q_S$ almost block-diagonalizes along $S'=S\setminus\{t,t^*\}=\mathrm{Out}\sqcup\mathrm{In}$, so its large spectral radius $\rho(\widehat Q_S)\gtrsim\tau K$ must come from either the outer block or the inner block. In the outer case, Perron-weight averaging immediately yields a large set of \emph{heavy} outer colors with $\lambda_i$ approaching the upper bound $\tau K$ of Lemma~\ref{lem-sigma1}(1); in the inner case, it forces many inner colors to have high inner degree.

\begin{definition}[Heavy set]
The \emph{heavy set} for $s\in\{t,t^*\}$ is
\[\mathcal{H}^s=\{i\in\mathrm{Out}^s:\ \lambda_i\ge(\tau-\kappa)K\},\]
so $\mathcal{H}^t\cup\mathcal{H}^{t^*}=\{i\in\mathrm{Out}:\ \lambda_i\ge(\tau-\kappa)K\}$. Put $S'=S\setminus\{t,t^*\}=\mathrm{Out}\sqcup\mathrm{In}$.
\end{definition}

\begin{proposition}\label{prop-split}
Under Assumption~\ref{ass-case2}, either 
\[\rho((\widehat Q_S)_{\mathrm{Out},\mathrm{Out}})\ge(\tau-\kappa/2)K\quad \text{or}\quad \rho((\widehat Q_S)_{\mathrm{In},\mathrm{In}})\ge(\tau-\kappa/2)K.\]
In the first case $k_{\mathcal{H}^t\cup\mathcal{H}^{t^*}}\ge\frac K{12d^2}$. In the second case, the set $\mathcal{Y}_0=\{i\in\mathrm{In}:a_{\mathrm{In}}(i)>(\tau-\frac34\kappa)K\}$ has $k_{\mathcal{Y}_0}\ge\frac{\kappa K}{16d^2}$.
\end{proposition}
\begin{proof}
Since $q(\Gamma)+\xi(\Gamma)\ge(1-\frac\kappa3)K$ and $q(\Gamma)=\lambda_t$, we have $\xi(\Gamma)\ge(\tau-\frac\kappa3)K$, so by Corollary~\ref{cor-local-quotient},
\[\rho(\widehat Q_S)\ge\big(\tau-\tfrac\kappa3-2\sqrt{\varepsilon}\big)K\ge\frac K{2d}.\]
Lemma~\ref{lem-perron}(4) with $\mathcal{I}_2=\{t,t^*\}$, $k_{\mathcal{I}_2}\le2k_t\le200\mu\le200\varepsilon K$, gives $\rho((\widehat Q_S)_{S',S'})\ge\rho(\widehat Q_S)-800d\varepsilon K\ge\frac K{2d}$, and Lemma~\ref{lem-perron}(5) for $S'=\mathrm{Out}\sqcup\mathrm{In}$, with $e(V_{\mathrm{Out}},V_{\mathrm{In}})\le\mu K\le\varepsilon K^2$ by Lemma~\ref{lem-sigma1}(3), gives
\[\max\big(\rho((\widehat Q_S)_{\mathrm{Out},\mathrm{Out}}),\rho((\widehat Q_S)_{\mathrm{In},\mathrm{In}})\big)\ge\big(\tau-\tfrac\kappa3-2\sqrt{\varepsilon}-408d^2\varepsilon\big)K\ge\big(\tau-\tfrac\kappa2\big)K,\]
as $d\ge2$ (so $800d\le400d^2$) and $\frac\kappa3+2\sqrt{\varepsilon}+408d^2\varepsilon\le\frac\kappa2$ (Appendix~\ref{sec-constants}). In both cases below, $N$ is the diagonal block, $w_i,W$ are its Perron weights (Lemma~\ref{lem-perron}), and $\rho(N)\ge(\tau-\frac\kappa2)K\ge\frac K{2d}$.

 Let $N=(\widehat Q_S)_{\mathrm{Out},\mathrm{Out}}$. By Lemma~\ref{lem-perron}(2), $\rho(N)$ is the $w$-weighted average of $a_{\mathrm{Out}}(i)\le\lambda_i$, and $\lambda_i\le(\tau+\frac{\mu+1}K)K\le(\tau+\frac\kappa{10})K$ for $i\in\mathrm{Out}$ by Lemma~\ref{lem-sigma1}(1). Let $\mathcal{Y}=\mathcal{H}^t\cup\mathcal{H}^{t^*}$; for $i\in\mathrm{Out}\setminus\mathcal{Y}$, $a_{\mathrm{Out}}(i)<(\tau-\kappa)K$. Hence
\[\big(\tau-\tfrac\kappa2\big)W_{\mathrm{Out}}\le W_{\mathcal{Y}}\big(\tau+\tfrac\kappa{10}\big)+W_{\mathrm{Out}\setminus\mathcal{Y}}(\tau-\kappa),\]
so $W_{\mathrm{Out}\setminus\mathcal{Y}}\frac\kappa2\le W_{\mathcal{Y}}\frac{3\kappa}5$, giving $W_{\mathcal{Y}}\ge\frac13W_{\mathrm{Out}}$, and Lemma~\ref{lem-perron}(3) yields
\[k_{\mathcal{H}^t\cup\mathcal{H}^{t^*}}\ge\rho(N)^2/(3K)\ge\frac K{12d^2}.\]

 Let $N=(\widehat Q_S)_{\mathrm{In},\mathrm{In}}$ and $\omega_0=(\tau-\frac34\kappa)K$. Now $a_{\mathrm{In}}(i)\le K$, and $a_{\mathrm{In}}(i)\le\omega_0$ for $i\in\mathrm{In}\setminus\mathcal{Y}_0$, so $(\tau-\frac\kappa2)K\,W_{\mathrm{In}}\le W_{\mathcal{Y}_0}K+W_{\mathrm{In}\setminus\mathcal{Y}_0}\omega_0$, giving $W_{\mathcal{Y}_0}\ge\frac{\kappa K/4}{K-\omega_0}W_{\mathrm{In}}\ge\frac\kappa4W_{\mathrm{In}}$. Lemma~\ref{lem-perron}(3) yields
\[k_{\mathcal{Y}_0}\ge\frac\kappa4\rho(N)^2/K\ge\frac{\kappa K}{16d^2}.\qedhere\]
\end{proof}

To exclude the second case of Proposition~\ref{prop-split}, we isolate a simple transport lemma: a sequence of neighborhoods that loses few vertices across each step of an undirected walk cannot start large if the walk reaches an $(r-1)$-pair.

\begin{lemma}\label{lem-pairclose}
Let $\mathfrak{X}$ be a homogeneous coherent configuration of rank $r\ge3$, let $c_0\ne0$ be an undirected color with complement graph $\Gamma=X_S$ ($S=\{1,\ldots,r-1\}\setminus\{c_0\}$) and $\mu=\lambda_{c_0}$, and let $e\ne0$ be a color with $\ell:=\dist_{e,e^*}(c_0)<\infty$. Let $C_0,C_1,\ldots,C_\ell\subseteq S$ be color subsets such that
\[|N_{C_{j-1}}(u)\setminus N_{C_j}(y)|\le\Delta\qquad\text{for all }1\le j\le\ell\text{ and all }(u,y)\in R_e\cup R_{e^*}.\]
Then $k_{C_0}\le\mu+\ell\Delta$.
\end{lemma}
\begin{proof}
Let $(u,w)$ be a $c_0$-pair joined by an $X_{e,e^*}$-walk $u=u_0,\ldots,u_\ell=w$, and set $A_j:=N_{C_j}(u_j)\subseteq\Gamma(u_j)$. Then $|A_{j-1}\setminus A_j|\le\Delta$ for $1\le j\le\ell$, so $|A_0\setminus A_\ell|\le\ell\Delta$, and hence
\[k_{C_0}-\ell\Delta=|A_0|-\ell\Delta\le|A_0\cap A_\ell|\le|\Gamma(u)\cap\Gamma(w)|=\mu.\qedhere\]
\end{proof}

\begin{theorem}\label{thm-caseII}
Under Assumption~\ref{ass-case2}, we have $k_{\mathcal{H}^t\cup\mathcal{H}^{t^*}}\ge\frac{\kappa K}{64d^3}$.
\end{theorem}
\begin{proof}
High level idea: if the symmetrized heavy set were small, Proposition~\ref{prop-split} would give a large set of inner colors with many inner neighbors; transporting this set along an $X_{t,t^*}$-walk to an $(r-1)$-pair contradicts Lemma~\ref{lem-pairclose}.

Put $\eta=\kappa/(64d^3)$ and suppose $k_{\mathcal{H}^t\cup\mathcal{H}^{t^*}}<\eta K$. As $\eta<\frac1{12d^2}$, the second case of Proposition~\ref{prop-split} holds. Set $L:=2k_t+\mu/\eta$, and for $0\le m\le\delta$ define
\[\omega_m:=\big(\tau-\tfrac34\kappa\big)K-mL,\qquad C_m:=\{i\in\mathrm{In}:a_{\mathrm{In}}(i)>\omega_m\}.\]
Then $C_0=\mathcal{Y}_0$ has $k_{C_0}\ge\frac{\kappa K}{16d^2}$, while by~\eqref{eq-eps} and $k_t\le100\mu\le100\varepsilon K$ we have $\delta L\le d(200+\frac1\eta)\varepsilon K\le\frac\kappa8K$, so $\omega_m>(\tau-\kappa)K$ for all $0\le m\le\delta$.

By Lemma~\ref{lem-sigma1}(3), $\sum_{i\in\mathrm{In}}k_i\,a_{\mathrm{Out}}(i)=e(V_{\mathrm{In}},V_{\mathrm{Out}})\le\mu K$, so $\mathcal{B}:=\{i\in\mathrm{In}:a_{\mathrm{Out}}(i)>\mu/\eta\}$ has $k_{\mathcal{B}}\le\eta K$.

Fix $1\le m\le\delta$, $(v,y)\in R_t\cup R_{t^*}$, and $z\in N_{C_{m-1}}(v)$. Since every vertex of $V_{\mathrm{In}}(v)$ is adjacent to all of $N_{t,t^*}(v)$, we have $z\in\Gamma(y)$, and the more than $\omega_{m-1}$ neighbors of $z$ in $V_{\mathrm{In}}(v)$ lie in $\Gamma(y)\cap\Gamma(z)$. Thus $\lambda_{c(y,z)}>\omega_{m-1}>(\tau-\kappa)K$, so $j:=c(y,z)$ lies in $\{t,t^*\}\cup(\mathcal{H}^t\cup\mathcal{H}^{t^*})\cup\mathrm{In}$. If $j\in\mathrm{In}\setminus\mathcal{B}$, then in $\Gamma(y)=N_{t,t^*}(y)\sqcup V_{\mathrm{In}}(y)\sqcup V_{\mathrm{Out}}(y)$, at most $2k_t$ of these neighbors lie in $N_{t,t^*}(y)$ and at most $a_{\mathrm{Out}}(j)\le\mu/\eta$ lie in $V_{\mathrm{Out}}(y)$, so $a_{\mathrm{In}}(j)>\omega_{m-1}-L=\omega_m$, i.e.\ $z\in N_{C_m}(y)$. Therefore
\[|N_{C_{m-1}}(v)\setminus N_{C_m}(y)|\le 2k_t+k_{\mathcal{H}^t\cup\mathcal{H}^{t^*}}+k_{\mathcal{B}}\le\Delta:=200\mu+2\eta K.\]

Applying Lemma~\ref{lem-pairclose} to $C_0,\ldots,C_\delta$ with $c_0=r-1$ and $e=t$ ($\ell=\delta\le d$) gives
\[\frac{\kappa K}{16d^2}\le k_{C_0}\le\mu+\delta(200\mu+2\eta K)\le201d\varepsilon K+\frac{\kappa K}{32d^2},\]
as $2\delta\eta\le\frac\kappa{32d^2}$, contradicting $201d\varepsilon<\frac\kappa{32d^2}$ from~\eqref{eq-eps}.
\end{proof}

\begin{remark} \label{rem:heavy-large}
Consequently, swapping $t$ and $t^*$ if necessary, we may assume from now on that $k_{\mathcal{H}^t}\ge\frac{\kappa K}{128d^3}$.
\end{remark}

\subsubsection{Heavy vertices and local cliques}\label{sec-heavy}

Theorem~\ref{thm-caseII} guarantees that heavy $t$-outer colors account for a non-negligible fraction of $\Gamma(v)$. Since every heavy vertex $x\in U^t_v(y)$ has at least $(\tau-\kappa)K$ neighbors in $\Gamma(v)$, all but at most $\mu$ of which lie in $U^t_v(y)$ (of size $\tau K$), it must be adjacent to almost all of $U^t_v(y)$. We first show that the heavy vertices inside $U^t_v(y)$ form a large clique $H_v(y)$ (Lemma~\ref{lem-heavy}), and then enlarge $H_v(y)$ to a local clique $F^t_v(y)$ filling almost all of $U^t_v(y)$ (Lemma~\ref{lem-att}).

Working with the fixed orientation $t$ from Remark~\ref{rem:heavy-large} (so $k_{\mathcal{H}^t}\ge\frac{\kappa K}{128d^3}$), put $\mathcal{H}=\mathcal{H}^t$. For $(v,y)\in R_t$ put $H_v(y)=V_{\mathcal{H}}(v)\cap U^t_v(y)$ and $h=|H_v(y)|$, which by coherence does not depend on $(v,y)$.

\begin{lemma}\label{lem-heavy}
Under Assumption~\ref{ass-case2} with $k_{\mathcal{H}^t}\ge\frac{\kappa K}{128d^3}$:
\begin{enumerate}
\item For every $(v,y)\in R_t$, every $x\in H_v(y)$ is adjacent to all but at most $\kappa K+\mu$ vertices of $U^t_v(y)$ (counting $x\in U^t_v(y)$ itself as a non-neighbor).
\item $H_v(y)$ is a clique, and $h\ge\frac{\kappa K}{1024d^4}>3\mu+3$.
\end{enumerate}
\end{lemma}
\begin{proof}
(1) $x$ has at least $(\tau-\kappa)K$ neighbors in $\Gamma(v)$, all but at most $\mu$ in $U^t_v(y)$ by Lemma~\ref{lem-sigma1}(2), and $|U^t_v(y)|=\tau K$.
(2) Two vertices of $H_v(y)$ have at least $\tau K-2(\kappa K+\mu)-2>\mu$ common neighbors, so they are adjacent. For the size, count $e(V_{\mathcal{H}},V_{\mathrm{Out}^t\setminus\mathcal{H}})$. Each $x\in V_{\mathcal{H}}$ lies in some $U^t_v(y_x)$ and has at least $\tau K-h-\kappa K-\mu$ neighbors in $U^t_v(y_x)\setminus H_v(y_x)$, which consists of $t$-outer non-heavy vertices. Each $t$-outer non-heavy vertex $z$ lies in some $U^t_v(y)$, and all but at most $\mu$ of its neighbors in $\Gamma(v)$ lie there (Lemma~\ref{lem-sigma1}(2)), so it has at most $h+\mu$ neighbors in $V_{\mathcal{H}}$. Hence $k_{\mathcal{H}}(\tau K-h-\kappa K-\mu)\le K(h+\mu)$, and as $k_{\mathcal{H}}\le K$,
\[h\ge\frac{k_{\mathcal{H}}}{2K}(\tau-\kappa)K-\mu\ge\frac{\kappa K}{512d^4}-\mu\ge\frac{\kappa K}{1024d^4}>3\mu+3,\]
by $\tau-\kappa>1/(2d)$ (Lemma~\ref{lem-largeZ}) and Appendix~\ref{sec-constants}.
\end{proof}

Put $F^t_v(y):=\{z\in U^t_v(y):H_v(y)\subseteq\Gamma[z]\}$ for $(v,y)\in R_t$. Since $H_v(y)$ is a clique, we have $H_v(y)\subseteq F^t_v(y)$; because $|H_v(y)|>3\mu$, this common neighborhood is automatically a clique and captures all but $O(\kappa K)$ vertices of $U^t_v(y)$.

\begin{lemma}\label{lem-att}
Under Assumption~\ref{ass-case2} with $k_{\mathcal{H}^t}\ge\frac{\kappa K}{128d^3}$, for every $(v,y)\in R_t$:
\begin{enumerate}
\item $F^t_v(y)$ is a clique, and every $z\in U^t_v(y)\setminus F^t_v(y)$ has at most $\mu$ neighbors in $F^t_v(y)$.
\item $|U^t_v(y)\setminus F^t_v(y)|\le\frac32(\kappa K+\mu)\le2\kappa K$, and hence $|F^t_v(y)|\ge(\tau-2\kappa)K$.
\end{enumerate}
\end{lemma}
\begin{proof}
(1) Any two distinct vertices of $F^t_v(y)$ have at least $h-2>\mu$ common neighbors in $H_v(y)$ (Lemma~\ref{lem-heavy}(2)), so they are adjacent. If $z\in U^t_v(y)$ has more than $\mu$ neighbors in $F^t_v(y)$, then Lemma~\ref{lem-clique-dich} forces $F^t_v(y)\subseteq\Gamma[z]$, hence $H_v(y)\subseteq\Gamma[z]$ and $z\in F^t_v(y)$.

(2) By Lemma~\ref{lem-heavy}(1), each $x\in H_v(y)$ has at most $\kappa K+\mu$ non-neighbors in $U^t_v(y)$, while by~(1) each $z\in U^t_v(y)\setminus F^t_v(y)$ has at least $h-\mu$ non-neighbors in $H_v(y)$. Double-counting non-edges between $H_v(y)$ and $U^t_v(y)\setminus F^t_v(y)$ gives
\[|U^t_v(y)\setminus F^t_v(y)|\le\frac{(\kappa K+\mu)h}{h-\mu}\le\frac32(\kappa K+\mu)\le2\kappa K,\]
as $h>3\mu$ (Lemma~\ref{lem-heavy}(2)) and $\frac32\mu\le\frac12\kappa K$ by~\eqref{eq-mu-absorb}. 

Then $|F^t_v(y)|=\tau K-|U^t_v(y)\setminus F^t_v(y)|\ge(\tau-2\kappa)K$.
\end{proof}

\subsubsection{Maximal cliques and points}\label{sec-maxcliques}

We now pass from the local cliques $F^t_u(w)$ to a global point set $\mathcal{M}$ of maximal cliques of $\Gamma$, assigning each vertex $v$ the set $\phi(v)$ of cliques in $\mathcal{M}$ containing $v$. The key steps are to show that every $F^t_u(w)$ extends uniquely to a maximal clique of size $\approx\tau K$ (Lemma~\ref{lem-maxcliques}), that stepping along a $t$-edge replaces exactly one clique of $\phi(v)$---just as in a Johnson graph (Lemma~\ref{lem-step})---and that the uncovered remainder $W(v)$ is negligible (Lemma~\ref{lem-residual}).

Let $\mathcal{M}$ be the set of all maximal cliques $M$ of $\Gamma$ that contain $F^t_u(w)$ for some $(u,w)\in R_t$ (using only the fixed orientation $t$). For each $v\in V$ put
\[\phi(v)=\{M\in\mathcal{M}:v\in M\},\qquad W(v)=\Gamma(v)\setminus\bigcup_{M\in\phi(v)}M.\]

\begin{lemma}\label{lem-maxcliques}
Under Assumption~\ref{ass-case2} with $k_{\mathcal{H}^t}\ge\frac{\kappa K}{128d^3}$ and $(u,w)\in R_t$:
\begin{enumerate}
\item Every clique $F^t_u(w)$ lies in a unique maximal clique $M^t_u(w)\in\mathcal{M}$, and $u\in M^t_u(w)$, $w\notin M^t_u(w)$.
\item Whenever $M=M^t_u(w)$, $|M\setminus F^t_u(w)|\le\mu+1$. In particular, every $M\in\mathcal{M}$ satisfies
\[(\tau-2\kappa)K\le|M|\le(\tau+\kappa)K.\]
\item Any two distinct $M,M'\in\mathcal{M}$ satisfy $|M\cap M'|\le\mu$.
\end{enumerate}
\end{lemma}
\begin{proof}
(1) By Lemma~\ref{lem-att}(2) and $\tau\ge\frac{0.99}d$, $|F^t_u(w)|\ge(\tau-2\kappa)K>\mu$. If $M,M'$ are maximal cliques containing $F^t_u(w)$ and $z\in M'\setminus M$, then $z$ has at least $|F^t_u(w)|>\mu$ neighbors in $M$, contradicting Lemma~\ref{lem-clique-dich}; so $M^t_u(w)$ is unique. As $F^t_u(w)\subseteq\Gamma(u)$, Lemma~\ref{lem-clique-dich} gives $u\in M^t_u(w)$; as $F^t_u(w)\subseteq U^t_u(w)$, $w$ is non-adjacent to $F^t_u(w)$, so $w\notin M^t_u(w)$.

(2) Fix $q\in F^t_u(w)$. Every $z\in M\setminus\{u,q\}$ lies in $\Gamma(q)\cap\Gamma(u)$, and by Lemma~\ref{lem-sigma1}(2) at most $\mu$ vertices of $\Gamma(q)\cap\Gamma(u)$ lie outside $U^t_u(w)$. By Lemma~\ref{lem-att}(1), every vertex of $U^t_u(w)\setminus F^t_u(w)$ has at most $\mu<|F^t_u(w)|$ neighbors in $F^t_u(w)$, so $M\cap(U^t_u(w)\setminus F^t_u(w))=\emptyset$. Hence $M\setminus F^t_u(w)\subseteq\{u\}\cup\big((\Gamma(q)\cap\Gamma(u))\setminus U^t_u(w)\big)$, giving $|M\setminus F^t_u(w)|\le\mu+1\le\kappa K$ (by~\eqref{eq-mu-absorb}). Since $|F^t_u(w)|\le\tau K$, the bounds on $|M|$ follow from Lemma~\ref{lem-att}(2).

(3) Pick $x\in M'\setminus M$; then $M\cap M'\subseteq\Gamma(x)\cap M$, which has size at most $\mu$ by Lemma~\ref{lem-clique-dich}.
\end{proof}

\begin{lemma}\label{lem-step}
Under Assumption~\ref{ass-case2} with $k_{\mathcal{H}^t}\ge\frac{\kappa K}{128d^3}$, for every $t$-edge $(v,y)$, there is a unique $M'_0\in\phi(y)\setminus\phi(v)$ such that
\[\phi(y)=\big(\phi(v)\setminus\{M^t_v(y)\}\big)\cup\{M'_0\},\]
and $|M'_0\cap U^{t^*}_y(v)|\ge(\tau-3\kappa)K$. In particular, $p:=|\phi(v)|$ is independent of $v$, and $p\le\dist_{t,t^*}(r-1)\le d$.
\end{lemma}
\begin{proof}
Put $\delta=\dist_{t,t^*}(r-1)$. We are going to show that every clique $M\in\phi(v)\setminus\{M^t_v(y)\}$ must contain $y$, since otherwise it would fall inside $U^t_v(y)$ and overlap $F^t_v(y)$ in more than $\mu$ vertices; symmetrically, at most one new clique enters $\phi(y)\setminus\phi(v)$ inside $U^{t^*}_y(v)$, and strong connectivity of $X_t$ forces $|\phi(v)|$ to be constant.

\emph{Old cliques persist.} Put $M_0=M^t_v(y)\in\phi(v)$, so $y\notin M_0$. Let $M\in\phi(v)\setminus\{M_0\}$, and suppose $y\notin M$. By Lemma~\ref{lem-clique-dich}, $|\Gamma(y)\cap M|\le\mu$; as $M\setminus\{v\}\subseteq\Gamma(v)=\{y\}\sqcup(\Gamma(v)\cap\Gamma(y))\sqcup U^t_v(y)$, at least $|M|-1-\mu$ vertices of $M$ lie in $U^t_v(y)$. Also $F^t_v(y)\subseteq M_0\cap U^t_v(y)$ and $|U^t_v(y)|=\tau K$, so by Lemma~\ref{lem-maxcliques}(2), Lemma~\ref{lem-att}(2), and~\eqref{eq-mu-absorb},
\[|M\cap M_0|\ge(|M|-1-\mu)+|F^t_v(y)|-\tau K\ge(\tau-5\kappa)K>\mu,\]
contradicting Lemma~\ref{lem-maxcliques}(3). Thus $y\in M$, so $\phi(v)\setminus\{M_0\}\subseteq\phi(y)$.

\emph{At most one new clique.} Conversely, let $M\in\phi(y)\setminus\phi(v)$, so $v\notin M$. By Lemma~\ref{lem-clique-dich}, $|\Gamma(v)\cap M|\le\mu$; since $M\setminus\{y\}\subseteq\Gamma(y)=\{v\}\sqcup(\Gamma(y)\cap\Gamma(v))\sqcup U^{t^*}_y(v)$ (where $|U^{t^*}_y(v)|=K-1-\lambda_{t^*}=\tau K$), Lemma~\ref{lem-maxcliques}(2) and~\eqref{eq-mu-absorb} give
\[|M\cap U^{t^*}_y(v)|\ge|M|-1-\mu\ge(\tau-3\kappa)K.\]
Two distinct $M,M'\in\phi(y)\setminus\phi(v)$ would meet inside $U^{t^*}_y(v)$ in at least $2(\tau-3\kappa)K-\tau K=(\tau-6\kappa)K>\mu$ vertices, contradicting Lemma~\ref{lem-maxcliques}(3). Thus $|\phi(y)\setminus\phi(v)|\le1$, whence $|\phi(y)|\le|\phi(v)|$ on every $t$-edge $(v,y)$.

\emph{Constancy and upper bound.} Since $X_t$ is strongly connected (Lemma~\ref{lem-walk}(2)), every vertex lies on a directed cycle of $X_t$, so $p:=|\phi(v)|$ is constant and $|\phi(y)\setminus\phi(v)|=1$ on every $t$-edge, yielding a unique $M'_0\in\phi(y)\setminus\phi(v)$ with $|M'_0\cap U^{t^*}_y(v)|\ge(\tau-3\kappa)K$. If $p\ge\delta+1$, taking any $\delta+1$ cliques of $\phi(v)$ would give a subset of $\Gamma(v)$ of size at least
\[(\delta+1)\big((\tau-2\kappa)K-1\big)-\binom{\delta+1}2\mu>K\]
by~\eqref{eq-rho} and~\eqref{eq-mu-absorb}, a contradiction. Hence $p\le\delta\le d$.
\end{proof}

\begin{figure}[ht]
\centering
\begin{tikzpicture}[
  >=Stealth,
  font=\footnotesize,
  lbl/.style={align=center}
]
  \def\R{2.8}
  \coordinate (Cv) at (-1.75, 0);
  \coordinate (Cy) at ( 1.75, 0);

  \fill[blue!5] (Cv) circle (\R);
  \fill[teal!5] (Cy) circle (\R);

  \begin{scope}
    \clip (Cv) circle (\R);
    \fill[gray!10] (Cy) circle (\R);
  \end{scope}

  \fill[red!12] (-2.65, 0) ellipse (1.65 and 1.75);
  \draw[red!70!black, line width=0.9pt] (-2.65, 0) ellipse (1.65 and 1.75);
  \node[lbl, text=red!70!black] at (-2.85, 0.15) {\textbf{$F^t_v(y)\subseteq M_0$}\\{\scriptsize leaving clique}\\{\scriptsize size $\approx\tau K$}};

  \fill[teal!14] (2.65, 0) ellipse (1.65 and 1.75);
  \draw[teal!70!black, line width=0.9pt] (2.65, 0) ellipse (1.65 and 1.75);
  \node[lbl, text=teal!70!black] at (2.85, 0.15) {\textbf{$M'_0$}\\{\scriptsize entering clique}\\{\scriptsize size $\approx\tau K$}};

  \draw[blue!60!black, fill=blue!10, rounded corners=7pt, line width=0.7pt] (-0.48, 0.65) rectangle (0.48, 1.35);
  \node[font=\scriptsize, text=blue!60!black] at (0, 1.0) {$M_2$};
  \node[font=\footnotesize, text=blue!60!black] at (0, 0.05) {$\vdots$};
  \draw[blue!60!black, fill=blue!10, rounded corners=7pt, line width=0.7pt] (-0.48, -1.35) rectangle (0.48, -0.65);
  \node[font=\scriptsize, text=blue!60!black] at (0, -1.0) {$M_p$};

  \draw[blue!70!black, line width=1pt] (Cv) circle (\R);
  \draw[teal!70!black, line width=1pt] (Cy) circle (\R);

  \node[font=\small\bfseries, text=blue!70!black] at (-3.85, 2.55) {$\Gamma(v)$};
  \node[font=\small\bfseries, text=teal!70!black] at ( 3.85, 2.55) {$\Gamma(y)$};

  \node[font=\scriptsize, text=black!80] at (-2.35, 2.22) {$U^t_v(y)$ ($\tau K$)};
  \node[font=\scriptsize, text=black!80] at ( 2.35, 2.22) {$U^{t^*}_y(v)$ ($\tau K$)};

  \node[font=\scriptsize, text=black!85] (lenslbl) at (0, 3.3) {$\Gamma(v)\cap\Gamma(y)$ (persisting $\phi(v)\cap\phi(y)$)};
  \draw[->, thin, black!60] (lenslbl.south) -- (0, 1.85);

  \draw[->, thin, black!70] (-4.45, -2.55) -- (-4.05, -1.35);
  \node[lbl, font=\scriptsize, anchor=north] at (-4.55, -2.58) {$U^t_v(y)\setminus F^t_v(y)$\\($\le 2\kappa K$)};

  \draw[->, thin, red!70!black] (-1.3, -3.05) -- (-1.05, -0.65);
  \node[lbl, font=\scriptsize, anchor=north, text=red!70!black] at (-1.35, -3.08) {$M_0\cap\Gamma(y)$\\($\le\mu$)};

  \draw[->, thin, teal!70!black] (1.3, -3.05) -- (1.05, -0.65);
  \node[lbl, font=\scriptsize, anchor=north, text=teal!70!black] at (1.35, -3.08) {$M'_0\cap\Gamma(v)$\\($\le\mu$)};

  \node[draw=black!35, fill=gray!4, rounded corners=4pt, inner sep=5pt, font=\scriptsize, align=center] at (0, -4.45)
    {$\phi(y) = \big(\phi(v)\setminus\{M_0\}\big)\cup\{M'_0\}$ \qquad and \qquad
     $W(v)\setminus W(y)\subseteq \{y\}\cup\big(U^t_v(y)\setminus F^t_v(y)\big)\cup\big(M'_0\cap\Gamma(v)\big)$ (size $\le\frac72\kappa K$)};
\end{tikzpicture}
\caption{Effect of a $t$-step $(v,y)$: every clique of $\phi(v)\setminus\{M_0\}$ must contain $y$ (otherwise it falls into $U^t_v(y)$ and overlaps $F^t_v(y)$ in $>\mu$ vertices), and symmetrically at most one new clique $M'_0$ enters inside $U^{t^*}_y(v)$ (Lemma~\ref{lem-step}). Consequently, the uncovered remainder $W(v)$ changes by at most $\frac72\kappa K$ vertices across any $X_{t,t^*}$-edge (Lemma~\ref{lem-residual}).}\label{fig-t-step}
\end{figure}
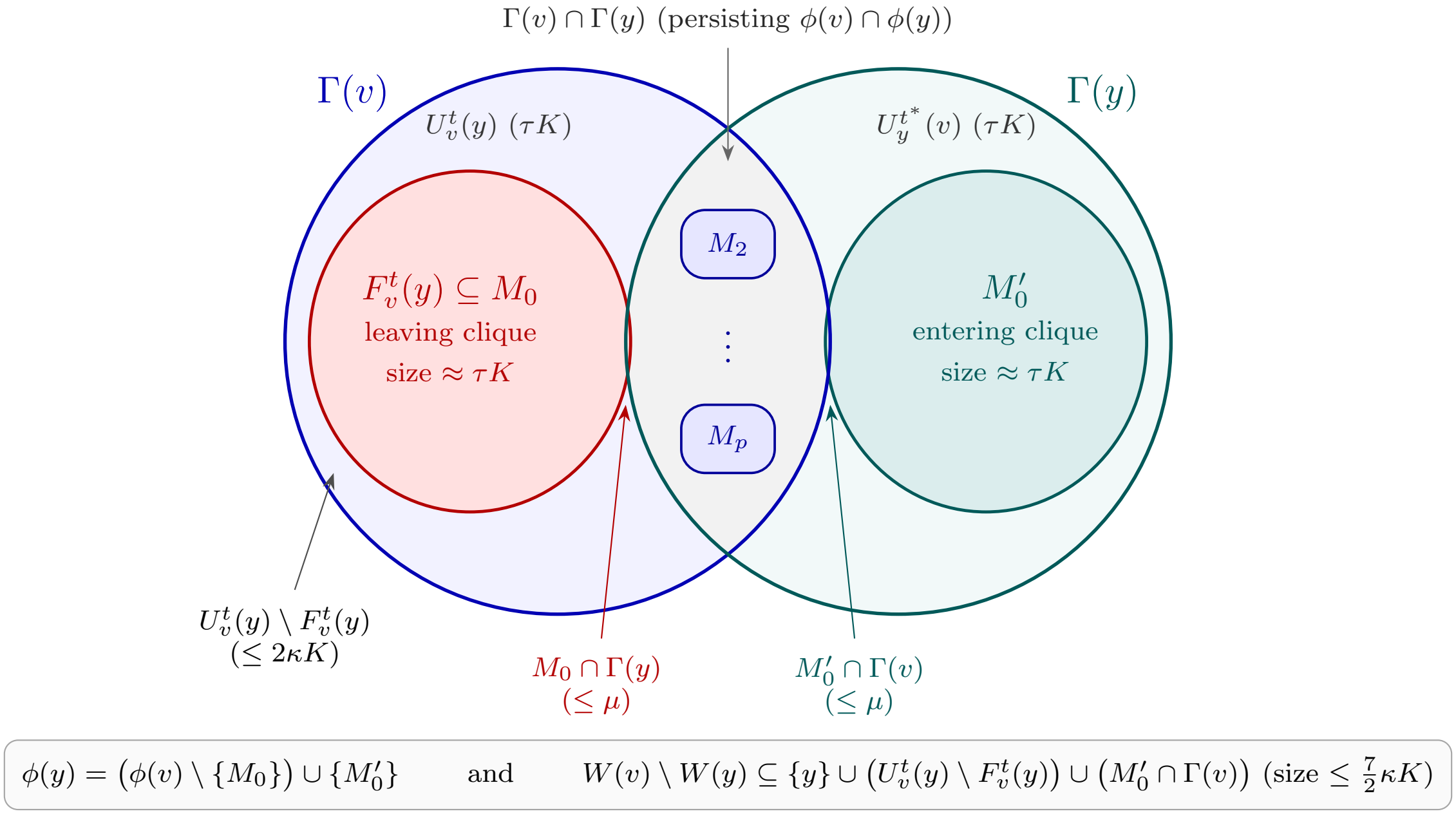

Because a $t$-step replaces $M^t_v(y)$ by $M'_0$ while changing $\Gamma(v)$ by essentially $U^t_v(y)$ and $U^{t^*}_y(v)$ (Figure~\ref{fig-t-step}), the uncovered remainder $W(v)$ loses at most $O(\kappa K)$ vertices across each $X_{t,t^*}$-edge. Transporting $W(v)$ along a walk of length $\delta\le d$ to an $(r-1)$-pair therefore forces $|W(v)|$ to be small, which in turn forces $p\ge2$.

\begin{lemma}\label{lem-residual}
Under Assumption~\ref{ass-case2} with $k_{\mathcal{H}^t}\ge\frac{\kappa K}{128d^3}$, we have $|W(v)|\le4d\kappa K$ for every $v\in V$, and $p\ge2$.
\end{lemma}
\begin{proof}
Let $(v,y)$ be a $t$-edge, with $M_0=M^t_v(y)$ and $M'_0$ as in Lemma~\ref{lem-step} (so $\phi(v)\setminus\phi(y)=\{M_0\}$ and $\phi(y)\setminus\phi(v)=\{M'_0\}$). Any $x\in W(v)\setminus W(y)$ lies in $\Gamma(v)$ and avoids every clique of $\phi(v)$ (in particular $F^t_v(y)\subseteq M_0$): if $x\notin\Gamma(y)$ then $x\in\{y\}\cup(U^t_v(y)\setminus F^t_v(y))$, while if $x\in\Gamma(y)$ then $x\notin W(y)$ forces $x\in M'_0\cap\Gamma(v)$. Applying the same argument to $W(y)\setminus W(v)$ gives
\begin{align*}
W(v)\setminus W(y)&\subseteq\{y\}\cup\big(U^t_v(y)\setminus F^t_v(y)\big)\cup\big(M'_0\cap\Gamma(v)\big),\\
W(y)\setminus W(v)&\subseteq\{v\}\cup\big(U^{t^*}_y(v)\setminus M'_0\big)\cup\big(M_0\cap\Gamma(y)\big).
\end{align*}
By Lemma~\ref{lem-att}(2), Lemma~\ref{lem-step}, Lemma~\ref{lem-clique-dich}, and~\eqref{eq-mu-absorb}, both right-hand sides have size at most $1+3\kappa K+\mu\le\frac72\kappa K$.

Thus $|W(u')\setminus W(u'')|\le\frac72\kappa K$ on every $X_{t,t^*}$-edge $(u',u'')$. For any $v\in V$, following a shortest $X_{t,t^*}$-walk $v=u_0,\ldots,u_\delta=w$ to an $(r-1)$-pair $(v,w)$ gives
\[|W(v)|-\tfrac72\delta\kappa K\le|W(v)\cap W(w)|\le|\Gamma(v)\cap\Gamma(w)|=\mu,\]
so $|W(v)|\le\mu+\frac72\delta\kappa K\le4d\kappa K$ by~\eqref{eq-mu-absorb}. Finally, if $p=1$ with $\phi(v)=\{M\}$, then $K=|\Gamma(v)|\le|M|+|W(v)|\le(\tau+\kappa+4d\kappa)K\le(\frac12+5d\kappa)K<K$, impossible.
\end{proof}

Because every clique $M\in\mathcal{M}$ has size $\approx\tau K$ and distinct cliques overlap in at most $\mu$ vertices, the intersection size of two clique families can be recovered by rounding the intersection of any two vertex sets approximating their unions.

\begin{lemma}\label{lem-round}
Under Assumption~\ref{ass-case2} with $k_{\mathcal{H}^t}\ge\frac{\kappa K}{128d^3}$, let $X,X'\subseteq V$ and $\mathcal{F},\mathcal{F}'\subseteq\mathcal{M}$ with $|\mathcal{F}|,|\mathcal{F}'|\le p$, and suppose $|X\triangle\bigcup_{M\in\mathcal{F}}M|\le\Delta_1$ and $|X'\triangle\bigcup_{M\in\mathcal{F}'}M|\le\Delta_2$. Then
\[\big||X\cap X'|-|\mathcal{F}\cap\mathcal{F}'|\tau K\big|\le\Delta_1+\Delta_2+(2p+1)\kappa K.\]
In particular, if the right-hand side is strictly less than $\frac{\tau K}2$, then $|\mathcal{F}\cap\mathcal{F}'|$ is the unique integer nearest to $|X\cap X'|/(\tau K)$.
\end{lemma}
\begin{proof}
Put $U=\bigcup_{M\in\mathcal{F}}M$, $U'=\bigcup_{M\in\mathcal{F}'}M$, and $s=|\mathcal{F}\cap\mathcal{F}'|$. Since $(X\cap X')\triangle(U\cap U')\subseteq(X\triangle U)\cup(X'\triangle U')$, we have $\big||X\cap X'|-|U\cap U'|\big|\le\Delta_1+\Delta_2$. By Lemma~\ref{lem-maxcliques}(2)--(3), every $M\in\mathcal{M}$ satisfies $(\tau-2\kappa)K\le|M|\le\tau K+\mu+1$, and distinct cliques meet in at most $\mu$ vertices. Bonferroni's inequality and~\eqref{eq-mu-absorb} give
\[|U\cap U'|\ge s(\tau-2\kappa)K-\binom s2\mu\ge s\tau K-(2p+1)\kappa K,\]
while $U\cap U'=\big(\bigcup_{M\in\mathcal{F}\cap\mathcal{F}'}M\big)\cup\bigcup_{M\in\mathcal{F},\,M'\in\mathcal{F}',\,M\ne M'}(M\cap M')$ gives
\[|U\cap U'|\le s(\tau K+\mu+1)+(|\mathcal{F}||\mathcal{F}'|-s)\mu\le s\tau K+(p^2+p)(\mu+1)\le s\tau K+\kappa K.\]
Combining these bounds with $\big||X\cap X'|-|U\cap U'|\big|\le\Delta_1+\Delta_2$ yields the claim.
\end{proof}

On a $t$-edge $(u,y)$, the clique $M^t_u(y)$ is replaced while all other cliques in $\phi(u)$ contain $y$ (Lemmas~\ref{lem-maxcliques}(1) and~\ref{lem-step}). Thus the cliques of $\phi(u)$ that are never replaced along any $t$-edge out of $u$---which we call \emph{frozen}---are precisely those containing $N_t(u)$.

\begin{lemma}\label{lem-frozen}
Under Assumption~\ref{ass-case2} with $k_{\mathcal{H}^t}\ge\frac{\kappa K}{128d^3}$, for each $u\in V$ let
\[A(u):=\{M\in\phi(u):N_t(u)\subseteq M\}\]
be its set of frozen cliques, and let $B(u,M):=\mathbf{1}[M\in\phi(u)]$ and $B_A(u,M):=\mathbf{1}[M\in A(u)]$ be the $V\times\mathcal{M}$ incidence matrices. Then:
\begin{enumerate}\setlength{\itemsep}{2pt}\setlength{\parskip}{0pt}
\item $a:=|A(u)|$ is independent of $u$, with $0\le a\le p-1$, and $A(gu)=g(A(u))$ for every $g\in\Aut(\mathfrak{X})$ .
\item If $a\ge1$, then $u\mapsto A(u)$ is injective and $H:=B_AB^T\in\mathcal{A}$.
\end{enumerate}
\end{lemma}
\begin{proof}
Put $U_A(u):=\bigcup_{M\in A(u)}M$. Every $M\in A(u)$ is a clique containing $N_t(u)$, so every $x\in M\setminus(N_t(u)\cup\{u\})$ lies in $V_{\mathrm{In}^t}(u)$. Conversely, each $M\in\phi(u)\setminus A(u)$ has the form $M=M^t_u(y_M)$ for some $y_M\in N_t(u)$, and $F^t_u(y_M)\subseteq U^t_u(y_M)$ contains only $t$-outer vertices. Hence
\[U_A(u)\setminus V_{\mathrm{In}^t}(u)\subseteq N_t(u)\cup\{u\},\qquad V_{\mathrm{In}^t}(u)\setminus U_A(u)\subseteq W(u)\cup\bigcup_{M\in\phi(u)\setminus A(u)}\big(M\setminus F^t_u(y_M)\big).\]
By Lemmas~\ref{lem-largeZ}, \ref{lem-maxcliques}(2), and~\ref{lem-residual} and~\eqref{eq-mu-absorb}, 
\[|V_{\mathrm{In}^t}(u)\triangle U_A(u)|\le(k_t+1)+|W(u)|+p(\mu+1)\le5d\kappa K.\]
 Also $|\Gamma(w)\triangle\bigcup_{M\in\phi(w)}M|=|W(w)|+1\le5d\kappa K$ by Lemma~\ref{lem-residual}.

Since $10d\kappa K+(2p+1)\kappa K\le13d\kappa K<\frac{\tau K}2$ (as $\tau\ge\frac{0.99}d$ and $26d^2\kappa<0.99$), Lemma~\ref{lem-round} with $\Delta_1=\Delta_2=5d\kappa K$ recovers both $|A(u)\cap A(w)|$ (from $|V_{\mathrm{In}^t}(u)\cap V_{\mathrm{In}^t}(w)|$) and $H(u,w)=|A(u)\cap\phi(w)|$ (from $|V_{\mathrm{In}^t}(u)\cap\Gamma(w)|$) as functions of $c(u,w)$.

Taking $u=w$ shows $a=|A(u)|$ is constant; $a\le p-1$ since $M^t_u(y)\in\phi(u)\setminus A(u)$ for $y\in N_t(u)$; and $\Aut(\mathfrak{X})$ acts compatibly on $A$ because $A(u)$ is canonically defined from $\phi(u)$ and $N_t(u)$. Finally, if $a\ge1$, then ``$A(u)=A(w)$'' (i.e.\ $|A(u)\cap A(w)|=a$) is a non-universal coherent equivalence relation (as $|M|\le(\tau+\kappa)K<n$ for $M\in A(u)$), so primitivity forces $u\mapsto A(u)$ to be injective, and $H=B_AB^T\in\mathcal{A}$ since $H(u,w)$ depends only on $c(u,w)$.
\end{proof}

Putting Lemmas~\ref{lem-maxcliques}--\ref{lem-frozen} together gives the point structure for Case~2, with $\zeta=32d\varepsilon$.

\begin{theorem}\label{prop-ps}
Under Assumption~\ref{ass-case2} with $k_{\mathcal{H}^t}\ge\frac{\kappa K}{128d^3}$, with $\mathcal{P}=\mathcal{M}$ and $I=\{t,t^*\}$, the pair $(\phi,I)$ is a point structure (Definition~\ref{def-ps}) with parameters $(p,d,32d\varepsilon)$ ($2\le p\le d$) satisfying~\eqref{eq-const}. Moreover, if $a=0$ in Lemma~\ref{lem-frozen} (no frozen cliques), then $(\phi,I)$ has full replacement.
\end{theorem}
\begin{proof}
\emph{(P1).} For any $u,z\in V$, $\Gamma(u)\triangle\bigcup_{M\in\phi(u)}M=W(u)\sqcup\{u\}$ has size $|W(u)|+1\le4d\kappa K+1$ (Lemma~\ref{lem-residual}). Lemma~\ref{lem-round} applied to $X=\Gamma(u)$, $\mathcal{F}=\phi(u)$ and $X'=\Gamma(z)$, $\mathcal{F}'=\phi(z)$ gives
\[\big|\lambda_{c(u,z)}-|\phi(u)\cap\phi(z)|\tau K\big|\le8d\kappa K+2+(2p+1)\kappa K\le11d\kappa K<\frac{\tau K}2,\]
as $\tau\ge\frac{0.99}d$ and $22d^2\kappa=2.2\cdot10^{-4}<0.99$. Thus $|\phi(u)\cap\phi(z)|$ depends only on $c(u,z)$. For $u\ne z$, $\lambda_{c(u,z)}\le\lambda_t=K-1-\tau K$, while $K\le p(\tau+\kappa)K+4d\kappa K$ gives $p\tau K-\lambda_t\ge(\tau-5d\kappa)K>\frac{\tau K}2$, so $|\phi(u)\cap\phi(z)|\le p-1$ and $\phi$ is injective. By Lemma~\ref{lem-step} the intersection size on $I$ is $p-1$, and as $\mu+11d\kappa K<\frac{\tau K}2$ the intersection size on color $r-1$ is $0$. Every $M\in\mathcal{P}$ lies in $|M|$ blocks, so Lemma~\ref{lem-maxcliques}(2) gives $b_{\max}\le2b_{\min}$. Automorphisms preserve $r-1$, $t$, $\Gamma$, and the cliques $F^t_u(w)$, so they act compatibly on $\mathcal{P}$.

\emph{(P2) and full replacement.} By Lemma~\ref{lem-step}, $I=\{t,t^*\}\subseteq S_{p-1}$ is non-empty and self-paired. For distinct $M,M'\in\mathcal{M}$, Lemma~\ref{lem-maxcliques}(3) gives $C(M,M')=|M\cap M'|\le\mu\le2d\varepsilon b_{\min}\le \zeta b_{\min}$ (using $b_{\min}\ge(\tau-2\kappa)K\ge K/(2d)$ and $\mu\le\varepsilon K$), verifying (P2). If $a=0$, then every $M\in\phi(v)$ is $M^t_v(y)$ for some $y\in N_t(v)$, so Lemma~\ref{lem-step} gives all replacements by $t\in I$; as $I=\{t,t^*\}$, the pencil window follows from Lemma~\ref{lem-pencil}(1) and Remark~\ref{rem-pencil-window} in Section~\ref{sec-ps-basics} (which depend only on (P1)--(P2)).

\emph{(P3), (P4), and~\eqref{eq-const}.} Let $T=\phi(v)$ and $M\notin T$, so $v\notin M$. Any block $U=\phi(x)\ni M$ has $x\in M$, and $c(v,x)\ne r-1$ iff $x\in\Gamma(v)\cap M$. By Lemma~\ref{lem-clique-dich}, $|\Gamma(v)\cap M|\le\mu\le2d\varepsilon b_{\min}\le \zeta b_{\min}$. Also $(K+1)/n\le2\varepsilon\le \zeta/16$, $\operatorname{diam}(X_{t,t^*})\le d$, $p\le\delta\le d$, and $\zeta=32d\varepsilon=3.2\cdot10^{-14}d^{-7}\le10^{-6}d^{-6}$.
\end{proof}

\subsection{Summary: extracting geometry}

\begin{theorem}\label{thm-extract}
Under Assumption~\ref{ass-dominant}, at least one of the following holds:
\begin{enumerate}
\item $\motion(\mathfrak{X})\ge\frac\kappa3n$ (with $\kappa=10^{-5}d^{-2}$);
\item $\mathfrak{X}$ admits a point structure $(\phi,I)$ with parameters $(p,d,\zeta)$ ($2\le p\le d$) and full replacement satisfying~\eqref{eq-const};
\item $\mathfrak{X}$ admits a point structure $(\phi,I)$ with parameters $(p,d,\zeta)$ ($2\le p\le d$) satisfying~\eqref{eq-const}, together with an $\Aut(\mathfrak{X})$-equivariant injective map $u\mapsto A(u)\subseteq\phi(u)$ of constant size $1\le a\le p-1$ such that $H=B_AB^T\in\mathcal{A}$ (where $B(u,M):=\mathbf{1}[M\in\phi(u)]$ and $B_A(u,M):=\mathbf{1}[M\in A(u)]$).
\end{enumerate}
\end{theorem}
\begin{proof}
If some clique color-set has degree $>100\mu$, Theorem~\ref{thm-outblocks} gives $\motion(\mathfrak{X})\ge n/3>\frac\kappa3n$. Otherwise Assumption~\ref{ass-cliquesmall} holds. If $q(\Gamma)+\xi(\Gamma)<(1-\frac\kappa3)K$, Lemma~\ref{lem-mixing} gives $\motion(\mathfrak{X})\ge\frac\kappa3n$. Otherwise $q(\Gamma)+\xi(\Gamma)\ge(1-\frac\kappa3)K$: if $q(\Gamma)\le(\frac12+\frac\kappa3)K$, Proposition~\ref{prop-small} gives~(2) with $p=2$; if $q(\Gamma)>(\frac12+\frac\kappa3)K$, Theorem~\ref{thm-caseII} gives $k_{\mathcal{H}^t}\ge\frac{\kappa K}{128d^3}$ (swapping $t,t^*$ if needed), and Theorem~\ref{prop-ps} together with Lemma~\ref{lem-frozen} gives~(2) when $a=0$ and~(3) when $a\ge1$.
\end{proof}

\section{Point structures: spectral rigidity and product systems}\label{sec-ps}

From here on we forget how the cliques arose in Section~\ref{sec-extract} and work abstractly with any PCC $\mathfrak{X}=(V,c)$ equipped with a point structure $(\phi,I)$ with parameters $(p,d,\zeta)$ satisfying~\eqref{eq-const} (see Definition~\ref{def-ps}). We identify $V$ with the family $\mathcal{T}=\phi(V)$ of blocks. For integers $k,\ell\ge1$ and $m\ge2k$ with $p=k\ell$, we identify $\binom{[m]}{k}^\ell$ with the \emph{product system} $\mathcal{T}(m,k,\ell)$ of all $p$-subsets $T\subseteq\mathcal{P}_1\sqcup\cdots\sqcup\mathcal{P}_\ell$ ($|\mathcal{P}_s|=m$) satisfying $|T\cap\mathcal{P}_s|=k$ for every $s\in\{1,\ldots,\ell\}$.

Using the $V\times\mathcal{P}$ block--point incidence matrix $B$, set $G:=BB^T\in\mathcal{A}$ (so $G(T,U)=|T\cap U|$) and $C:=B^TB$ (so $C(x,x)=b_x$, and $C(x,y)=|\{T\in\mathcal{T}:x,y\in T\}|$ for $x\ne y$). Let $W_1=\operatorname{im}B\ni\mathbf{1}$, and let 
\[F_1 \text{ be the orthogonal projection onto }(\operatorname{im}B\ominus\mathbb{C}\mathbf{1}).\]
 Since (P3) gives disjoint blocks (of color $r-1$), $B$ has a non-constant column and $F_1\ne0$. Also $F_1\in\mathcal{A}$ (as a polynomial in $G$ minus $J/n$), though it need not be central. Throughout this section, we equip $\mathbb{C}^V$ and $\mathbb{C}^{\mathcal{P}}$ with the standard Hermitian inner product $\langle u,v\rangle=\sum_x\overline{u(x)}v(x)$ (conjugate-linear in the first argument), write $\delta_T\in\mathbb{C}^V$ and $\delta_x\in\mathbb{C}^{\mathcal{P}}$ for the standard basis vectors, and write $\mathbf{1}_S$ for the indicator vector of a subset $S$.

In this section we first establish the basic properties of pencils, parts, and the $L^2$ tail estimate (\S\ref{sec-ps-basics}), then prove spectral rigidity $F_1\mathcal{A}_\mathbb{C}F_1=\mathbb{C}F_1$ and eliminate frozen cliques (\S\ref{sec-ps-rigid}), derive constant block-degree $b$ and constant exchange number $\sigma$ under full replacement (\S\ref{sec-ps-sigma}), and finally obtain the dichotomy between product systems $\mathcal{T}(m,k,\ell)$ and linear motion (\S\ref{sec-ps-dich}).

\subsection{Pencils, parts, and the tail estimate}\label{sec-ps-basics}

We begin with two elementary combinatorial consequences of coherence: expressing pencil sizes and edge counts between disjoint edges in links $Y_L$ in terms of intersection numbers (Lemma~\ref{lem-pencil}), and showing that each part $Y$ of $\mathcal{P}$ (a connected component of pencil-mates) meets every block in a constant number $k_Y$ of points, has bounded diameter, and has constant block-degree (Lemma~\ref{lem-parts}).

 Recall from \S\ref{sec-ps-def} that $S_j$ is the set of colors $i$ with $|T\cap U|=j$ whenever $c(T,U)=i$, and write $p^i_{S_{p-1},S_{p-1}}:=\sum_{a,j\in S_{p-1}}p^i_{a,j}$ for the number of blocks sharing $p-1$ points with both $T$ and $T'$ when $c(T,T')=i$.

\begin{lemma}\label{lem-pencil}
Assume a point structure $(\phi,I)$ (Definition~\ref{def-ps}).
\begin{enumerate}
\item For distinct blocks $T=A\cup\{x\}$, $T'=A\cup\{x'\}$ of color $i$:
\[p^i_{S_{p-1},S_{p-1}}=|\mathrm{Pen}(A)|-2+\chi(T,T'),\qquad \chi(T,T'):=|\{y\in A:A-y+x+x'\in\mathcal{T}\}|.\]
\item Let $L$ be a $(p-2)$-subset of a block, and let $Y_{L}$ be the graph on $\{x\in\mathcal{P}\setminus L:\exists y\text{ with }L\cup\{x,y\}\in\mathcal{T}\}$ with edges $e$ such that $L\cup e\in\mathcal{T}$ (we call it the \emph{link}). For disjoint edges $e,e'$ of $Y_{L}$ with color $i=c(L\cup e,L\cup e')$, the number of edges of $Y_{L}$ between $e$ and $e'$ is $p^i_{S_{p-1},S_{p-1}}$.
\end{enumerate}
\end{lemma}
\begin{proof}
(1) A block sharing $p-1$ points with both $T$ and $T'$ either contains $A$, or contains $\{x,x'\}$ together with $p-2$ points of $A$.
(2) Any block $W$ sharing $p-1$ points with both $L\cup e$ and $L\cup e'$ must contain $L$ (otherwise $|W|\ge p+1$), so $W=L\cup\{x,x'\}$ with $x\in e$ and $x'\in e'$.
\end{proof}

\begin{remark}\label{rem-pencil-window}
When $I=\{t,t^*\}$ and the replacement clause of Definition~\ref{def-ps-full} holds (so every pencil $A$ contains a pair of color in $I$), the pencil window in Definition~\ref{def-ps-full} is automatic: $p^{t^*}_{S_{p-1},S_{p-1}}=p^t_{S_{p-1},S_{p-1}}$, so Lemma~\ref{lem-pencil}(1) gives $|\mathrm{Pen}(A)|\in[p^t_{S_{p-1},S_{p-1}}+3-p,\,p^t_{S_{p-1},S_{p-1}}+2]$ for every pencil $A$.
\end{remark}

\begin{definition}\label{def-HI}
For a point structure $(\phi,I)$ (Definition~\ref{def-ps}), let $H_I$ be the undirected graph on $\mathcal{P}$ in which distinct points $x,x'\in\mathcal{P}$ are adjacent if and only if there exists a $(p-1)$-subset $A\subseteq\mathcal{P}$ such that $A\cup\{x\},A\cup\{x'\}\in\mathcal{T}$ and $c(A\cup\{x\},A\cup\{x'\})\in I$.
\end{definition}

\begin{lemma}\label{lem-parts}
Assume a point structure $(\phi,I)$ (Definition~\ref{def-ps}).
\begin{enumerate}\setlength{\itemsep}{2pt}\setlength{\parskip}{0pt}
\item For every part $Y$, $k_{Y}:=|T\cap Y|$ does not depend on $T\in\mathcal{T}$, and $1\le k_{Y}<|Y|$. Moreover, the parts of $\mathcal{P}$ are precisely the connected components of $H_I$, and each has diameter at most $p(2d+1)$ in $H_I$.
\item The block-degree $b_x$ is constant on each part $Y$ (call it $b_{Y}$), and $|Y|b_{Y}=k_{Y}n$.
\item Every function in $\ker B$ is constant on parts.
\end{enumerate}
\end{lemma}
\begin{proof}
(1) Let $Y$ be a connected component of $H_I$. If $(T,T')$ is an edge of $X_I$, then by~(P2) we have $T=A\cup\{x\}$ and $T'=A\cup\{x'\}$ for some $(p-1)$-subset $A$ and distinct $x,x'$; by Definition~\ref{def-HI}, $x$ and $x'$ are adjacent in $H_I$, so $x\in Y\iff x'\in Y$ and hence $|T'\cap Y|=|T\cap Y|$. Since $X_I$ is connected, $k_Y:=|T\cap Y|$ is constant on $\mathcal{T}$. In particular, for any pencil-mates $x,x'$ (with $A\cup\{x\},A\cup\{x'\}\in\mathcal{T}$), equality $|(A\cup\{x\})\cap Y|=|(A\cup\{x'\})\cap Y|$ forces $x\in Y\iff x'\in Y$; since every edge of $H_I$ joins pencil-mates, the connected components of $H_I$ are precisely the parts of $\mathcal{P}$. Since every point lies in a block, $k_Y\ge1$; since color $r-1$ has intersection size $0$, no point lies in every block, so $k_Y<|Y|$. A path of length at most $d$ in $X_I$ from $T$ to $U$ links every point of $U$ to a point of $T$ in at most $d$ steps of $H_I$, so $Y$ is covered by at most $p$ balls of radius $d$; being connected, it has diameter at most $p(2d+1)$.

(2) Since $G=BB^T\in\mathcal{A}$ has constant row sums, $\sum_{x\in T}b_x=\sum_{U}|T\cap U|=(G\mathbf{1})(T)$ is independent of $T$. Comparing this sum on two blocks $A\cup\{x\},A\cup\{x'\}\in\mathcal{T}$ shows that pencil-mates have equal block-degree, so $b_x$ is constant on each part $Y$. Counting incidences $(T,x)$ with $x\in T\cap Y$ then gives $|Y|b_{Y}=k_{Y}n$.

(3) If $B\varphi=0$, then $\sum_{x\in T}\varphi(x)=0$ for every block $T$, so pencil-mates have equal values.
\end{proof}

\begin{figure}[ht]
\centering
\begin{tikzpicture}[
  >=Stealth,
  font=\footnotesize,
  lbl/.style={align=center}
]
  \begin{scope}
    \draw[rounded corners=6pt, fill=gray!4, draw=black!55, line width=0.7pt] (-0.3,-0.5) rectangle (7.2,4.35);
    \node[anchor=north west, font=\small\bfseries] at (-0.15,4.25) {Parts of $\mathcal{P}$ (components of $H_I$)};

    \draw[rounded corners=5pt, fill=blue!6, draw=blue!55!black, line width=0.7pt] (0.15,0.2) rectangle (2.35,3.45);
    \node[font=\footnotesize\bfseries, text=blue!60!black] at (1.25,3.2) {$Y_1$};
    \node[font=\scriptsize, text=black!75] at (1.25,0.45) {$|T\cap Y_1|=k_{Y_1}$};

    \draw[rounded corners=5pt, fill=teal!6, draw=teal!55!black, line width=0.7pt] (2.65,0.2) rectangle (4.65,3.45);
    \node[font=\footnotesize\bfseries, text=teal!60!black] at (3.65,3.2) {$Y_2$};
    \node[font=\scriptsize, text=black!75] at (3.65,0.45) {$|T\cap Y_2|=k_{Y_2}$};

    \draw[rounded corners=5pt, fill=orange!6, draw=orange!60!black, line width=0.7pt] (4.95,0.2) rectangle (6.85,3.45);
    \node[font=\footnotesize\bfseries, text=orange!65!black] at (5.9,3.2) {$Y_3$};
    \node[font=\scriptsize, text=black!75] at (5.9,0.45) {$|T\cap Y_3|=k_{Y_3}$};

    \node[circle, fill=blue!75!black, inner sep=2pt] (a1) at (0.8, 1.35) {};
    \node[circle, fill=blue!75!black, inner sep=2pt] (a2) at (3.2, 2.15) {};
    \node[circle, fill=blue!75!black, inner sep=2pt] (a3) at (4.1, 1.35) {};
    \node[circle, fill=blue!75!black, inner sep=2pt] (a4) at (5.9, 1.9) {};

    \node[circle, fill=red!75!black, inner sep=2.1pt, label={[left=1pt, font=\scriptsize, text=red!75!black]$x$}] (px) at (0.85, 2.35) {};
    \node[circle, fill=red!75!black, inner sep=2.1pt, label={[right=1pt, font=\scriptsize, text=red!75!black]$x'$}] (pxp) at (1.85, 2.35) {};

    \draw[<->, thick, red!75!black] (px) -- (pxp) node[midway, above=1pt, font=\scriptsize] {$H_I$};

    \draw[rounded corners=6pt, dashed, blue!60!black, line width=0.7pt] (0.45,0.95) rectangle (6.45,1.7);
    \node[font=\scriptsize, text=blue!65!black, fill=gray!4, inner sep=1pt] at (3.65,-0.15) {$T=A\cup\{x\}\xrightarrow{X_I}T'=A\cup\{x'\}$ preserves $|T\cap Y_s|$};
  \end{scope}

  \begin{scope}[xshift=8.1cm]
    \draw[rounded corners=6pt, fill=gray!4, draw=black!55, line width=0.7pt] (-0.3,-0.5) rectangle (5.2,4.35);
    \node[anchor=north west, font=\small\bfseries] at (-0.15,4.25) {Link $Y_L$ ($|L|=p-2$)};

    \node[circle, fill=blue!75!black, inner sep=2pt, label={[left=2pt, font=\footnotesize]$x$}] (lx) at (1.0, 2.95) {};
    \node[circle, fill=blue!75!black, inner sep=2pt, label={[left=2pt, font=\footnotesize]$x'$}] (lxp) at (1.0, 1.05) {};
    \node[circle, fill=teal!75!black, inner sep=2pt, label={[right=2pt, font=\footnotesize]$y$}] (ly) at (3.9, 2.95) {};
    \node[circle, fill=teal!75!black, inner sep=2pt, label={[right=2pt, font=\footnotesize]$y'$}] (lyp) at (3.9, 1.05) {};

    \draw[very thick, blue!70!black] (lx) -- (lxp) node[midway, left=3pt, font=\footnotesize] {$e$};
    \draw[very thick, teal!70!black] (ly) -- (lyp) node[midway, right=3pt, font=\footnotesize] {$e'$};

    \draw[dashed, thick, orange!80!black] (lx) -- (ly);
    \draw[dashed, thick, orange!80!black] (lx) -- (lyp);
    \draw[dashed, thick, orange!80!black] (lxp) -- (ly);
    \draw[dashed, thick, orange!80!black] (lxp) -- (lyp);

    \node[lbl, font=\scriptsize, text=orange!75!black, fill=gray!4, inner sep=2pt] at (2.45, 2.0) {$p^i_{S_{p-1},S_{p-1}}$\\cross-edges};
    \node[font=\scriptsize, text=black!75] at (2.45, -0.15) {$i=c(L\cup e,\,L\cup e')$};
  \end{scope}
\end{tikzpicture}
\caption{Left: every $X_I$-step swaps two $H_I$-adjacent points inside a single part $Y_1$, so $|T\cap Y_s|=k_{Y_s}$ is constant on $\mathcal{T}$ (Lemma~\ref{lem-parts}(1)). Right: in the link $Y_L$ of a $(p-2)$-subset $L$, the number of edges between disjoint edges $e$ and $e'$ equals $p^i_{S_{p-1},S_{p-1}}$ (Lemma~\ref{lem-pencil}(2)).}\label{fig-parts-link}
\end{figure}
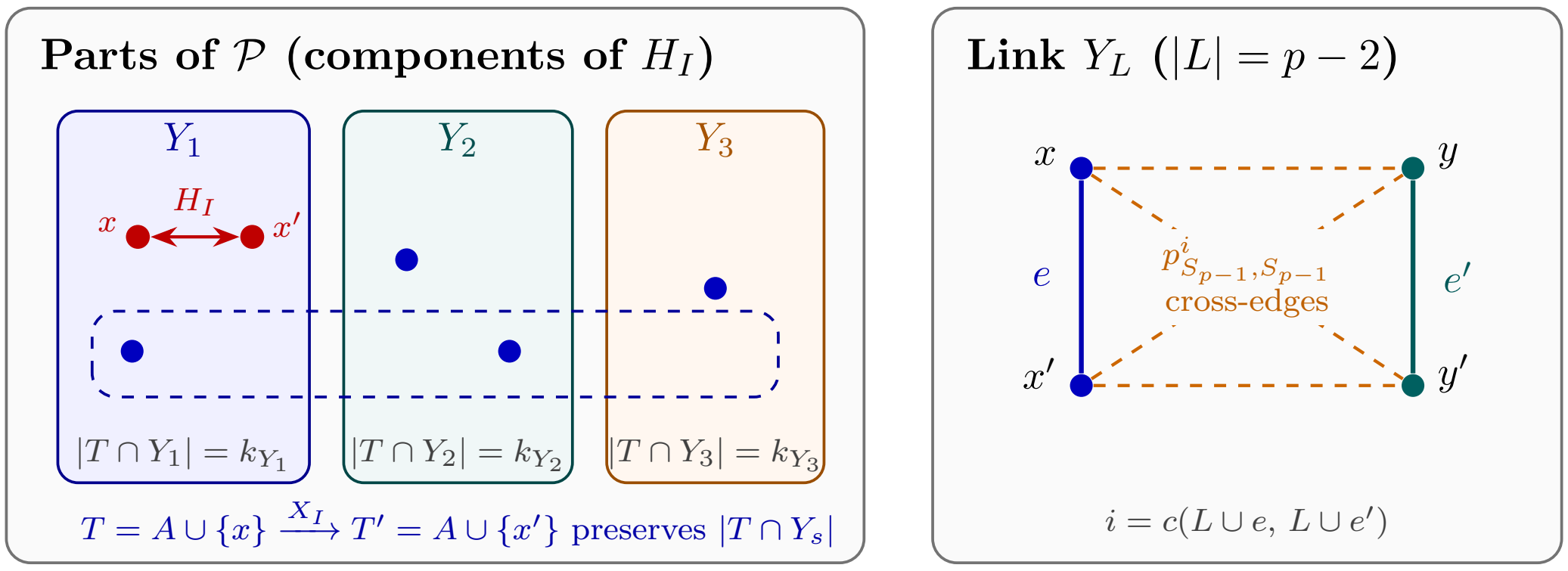

For $H\in\mathcal{A}_\mathbb{C}$, the vector $a_T=B^TH\delta_T$ sums the $T$-column of $H$ over the blocks containing each point. Condition~(P3) concentrates $a_T$ on the points of $T$; the next lemma bounds its $L^2$ tail outside $T$.

\begin{lemma}\label{lem-tail}
Assume a point structure $(\phi,I)$ with parameters $(p,d,\zeta)$ satisfying~\eqref{eq-const}. Let $H\in\mathcal{A}_\mathbb{C}$ satisfy $\mathbf{1}^TH=0$, and put $a_T=B^TH\delta_T$. Then
\[\sum_{x\notin T}|a_T(x)|^2\le10\zeta p\,b_{\min}\cdot(H^*H)(T,T).\]
\end{lemma}
\begin{proof}
Subtracting the constant value $h_0$ of $H$ on $(r-1)$-pairs splits $a_T(x)$ into a small global offset $b_xh_0$ and a sparse sum over $\Gamma[T]$, which condition~(P3) and Cauchy--Schwarz control.

Fix $T$, put $e=(H^*H)(T,T)=\sum_U|H(U,T)|^2$, let $h_0$ be the value of $H$ on $(r-1)$-pairs, let $\Gamma[T]=V\setminus N_{r-1}(T)$ (so $|\Gamma[T]|=K+1$), and put $h'_U=H(U,T)-h_0$ for $U\in\Gamma[T]$. Since $(n-K-1)|h_0|^2\le e$ and $K+1\le n/2$, we have $|h_0|^2\le2e/n$ and $\sum_{U\in\Gamma[T]}|h'_U|^2\le4e$. From $\sum_UH(U,T)=0$ we get $nh_0+\sum_{U\in\Gamma[T]}h'_U=0$, so $|h_0|^2\le4(K+1)e/n^2$.

For $x\notin T$, $a_T(x)=b_xh_0+\hat a(x)$ where $\hat a(x)=\sum_{U\ni x,\,U\in\Gamma[T]}h'_U$. By~(P3) and Cauchy--Schwarz, $|\hat a(x)|^2\le \zeta b_{\min}\sum_{U\ni x,\,U\in\Gamma[T]}|h'_U|^2$. Since every $U$ has $p$ points, $\sum_{x\notin T}|\hat a(x)|^2\le4\zeta pb_{\min}e$. Also, by~\eqref{eq-const},
\[\sum_{x\in\mathcal{P}}b_x^2|h_0|^2\le b_{\max}\cdot pn\cdot\frac{4(K+1)e}{n^2}\le\frac12\zeta pb_{\min}e.\]
Applying $|u+v|^2\le2|u|^2+2|v|^2$ completes the proof.
\end{proof}

\subsection{Spectral rigidity of \texorpdfstring{$F_1$}{F1} and frozen cliques}\label{sec-ps-rigid}

Throughout this subsection we assume only a point structure satisfying~\eqref{eq-const} (without full replacement). Our goal is Theorem~\ref{thm-corner}: the algebra $F_1\mathcal{A}_\mathbb{C}F_1$ is one-dimensional, i.e.\ $F_1\mathcal{A}_\mathbb{C}F_1=\mathbb{C}F_1$ (and hence $F_1\mathcal{A}F_1=\mathbb{R}F_1$). To prove this, we take any non-zero Hermitian idempotent $E\le F_1$ in $\mathcal{A}_\mathbb{C}$ (meaning $F_1-E\ge0$ is positive semidefinite) with $GE=\nu_E E$ and study the orthogonal projection $\Pi_E=\nu_E^{-1}B^TEB$ on $\mathbb{C}^{\mathcal{P}}$: we first show that its diagonal entries $q_x=\Pi_E(x,x)$ concentrate near $\{0,1\}$ on average (Lemma~\ref{lem-zero-one}), and then use a coherent $I$-walk to force $q_x\approx 1$ on almost every point (Lemma~\ref{lem-corner-round}), leaving no room for two orthogonal idempotents below $F_1$.

For any non-zero Hermitian idempotent $E\in\mathcal{A}_\mathbb{C}$ with $E\le F_1$ and $GE=\nu_EE$ ($\nu_E>0$), we set
\[L_I:=p(2d+1),\qquad \Pi_E:=\nu_E^{-1}B^TEB,\qquad q_x:=\Pi_E(x,x),\qquad a_T:=B^TE\delta_T=\Pi_E\mathbf{1}_T,\]
together with $e_y(T):=a_T(y)-q_y$ ($y\in T$), $e_0:=E(T,T)$ (independent of $T$ by homogeneity), and $W:=\sum_{y\in\mathcal{P}}b_yq_y(1-q_y)$.

\begin{lemma}\label{lem-zero-one}
Assume a point structure $(\phi,I)$ with parameters $(p,d,\zeta)$ satisfying~\eqref{eq-const}. Let $E\in\mathcal{A}_\mathbb{C}$ be a non-zero Hermitian idempotent with $E\le F_1$ and $GE=\nu_EE$ ($\nu_E>0$), and adopt the notation above. Then $\Pi_E$ is an orthogonal projection, $\langle a_T,a_U\rangle=\nu_EE(T,U)$, and for every block $T$,
\begin{equation}\label{eq-zo}
\sum_{x\notin T}|a_T(x)|^2\le10\zeta p^2,\qquad\|a_T\|^2=\nu_Ee_0\ge\frac1{8L_I^2}.
\end{equation}
Moreover, 
\begin{equation}\label{eq-zo-avg}
W\le16\zeta p^2n,\qquad\sum_{T\in\mathcal{T}}\sum_{y\in T}|e_y(T)|^2\le16\zeta^2p^3n,\qquad\Big|\sum_{T\in\mathcal{T}}\sum_{y\in T}e_y(T)\Big|\le4\zeta p^2n.
\end{equation}
\end{lemma}
\begin{proof}
Proof idea: because $a_T=\Pi_E\mathbf{1}_T$ has small $L^2$ tail outside $T$ (Step~1), $\sum_{y\in T}(a_T(y)-|a_T(y)|^2)\approx0$; meanwhile~(P2) keeps $a_T(y)\approx q_y$ on average, forcing $W=\sum_y b_y q_y(1-q_y)$ to be small (Step~3), while the $H_I$-diameter bound (Step~2) prevents $q_{\max}<\frac12$ (Step~4).

Since $GE=\nu_EE$ and $G,E$ are Hermitian, also $EG=\nu_EE$, so $\Pi_E$ is an orthogonal projection with $\tr\Pi_E=\tr E=ne_0$. Put $u_x=\Pi_E\delta_x$ (so $q_x=\|u_x\|^2$) and $q_{\max}=\max_xq_x$. As $\mathbf{1}_T=B^T\delta_T$,
\[a_T=B^TE\delta_T,\qquad\langle a_T,a_U\rangle=\nu_EE(T,U).\]
Thus $\|a_T\|^2=\nu_Ee_0$ for all $T$, and $\sum_{x\in T}a_T(x)=\langle\mathbf{1}_T,\Pi_E\mathbf{1}_T\rangle=\|a_T\|^2$.

\emph{Step 1: tail bound.} Since $ne_0=\sum_{x\in\mathcal{P}}q_x\le|\mathcal{P}|q_{\max}$ and $|\mathcal{P}|b_{\min}\le pn$, we have $b_{\min}e_0\le pq_{\max}$. Lemma~\ref{lem-tail} with $H=E$ therefore gives
\begin{equation}\label{eq-tail}
\sum_{x\notin T}|a_T(x)|^2\le10\zeta p\,b_{\min}e_0\le10\zeta p^2q_{\max}\le10\zeta p^2.
\end{equation}

\emph{Step 2: lower bound from $H_I$-diameter.} For any pair $T=A\cup\{x\}$, $T'=A\cup\{x'\}$ of color in $I$, we have $\mathbf{1}_T-\mathbf{1}_{T'}=\delta_x-\delta_{x'}$, so $\|u_x-u_{x'}\|^2=\|a_T-a_{T'}\|^2\le4\nu_Ee_0$. By Lemma~\ref{lem-parts}(1), every part $Y$ has $H_I$-diameter at most $L_I$, so $\|u_x-u_y\|\le2L_I\sqrt{\nu_Ee_0}$ for all $x,y\in Y$. Moreover, $B\mathbf{1}_{Y}=k_{Y}\mathbf{1}$ and $E\perp\mathbf{1}$ give $\sum_{y\in Y}u_y=\nu_E^{-1}B^TEB\mathbf{1}_{Y}=0$, so $u_x$ is the average of $u_x-u_y$ over $y\in Y$. Hence $q_x=\|u_x\|^2\le4L_I^2\nu_Ee_0$ for every $x$, giving $\|a_T\|^2=\nu_Ee_0\ge q_{\max}/(4L_I^2)$.

\emph{Step 3: global zero--one average~\eqref{eq-zo-avg}.} For $y\in T$, write $e_y(T)=a_T(y)-q_y=\sum_{z\in T\setminus\{y\}}\Pi_E(y,z)$. Since $\Pi_E$ is an orthogonal projection, $\sum_{z\ne y}|\Pi_E(y,z)|^2=q_y(1-q_y)$; by~(P2), $C(y,z)\le\zeta b_{\min}$ for $z\ne y$ and $\sum_{z\ne y}C(y,z)=(p-1)b_y$, so $\sum_{z\ne y}C(y,z)^2\le\zeta pb_y^2$. By Cauchy--Schwarz, for every $y\in\mathcal{P}$,
\[\Big|\sum_{T\ni y}e_y(T)\Big|\le\sum_{z\ne y}C(y,z)|\Pi_E(y,z)|\le b_y\sqrt{\zeta p\,q_y(1-q_y)},\]
\begin{equation}\label{eq-ey2}
\sum_{T\ni y}|e_y(T)|^2\le(p-1)\sum_{z\ne y}C(y,z)|\Pi_E(y,z)|^2\le\zeta p\,b_{\min}\,q_y(1-q_y).
\end{equation}
Summing over $y\in\mathcal{P}$ (using Cauchy--Schwarz with $\sum_y b_y=pn$ for the first, and $b_{\min}\le b_y$ for the second) gives
\begin{equation}\label{eq-ey-sum}
\sum_{y\in\mathcal{P}}\Big|\sum_{T\ni y}e_y(T)\Big|\le p\sqrt{\zeta nW},\qquad\sum_{T\in\mathcal{T}}\sum_{y\in T}|e_y(T)|^2\le\zeta pW.
\end{equation}
Now, for every block $T$, $\sum_{y\in T}(a_T(y)-|a_T(y)|^2)=\sum_{x\notin T}|a_T(x)|^2$. Taking real parts with $a_T(y)=q_y+e_y(T)$ gives
\[\sum_{y\in T}\Big(q_y(1-q_y)+(1-2q_y)\operatorname{Re}e_y(T)-|e_y(T)|^2\Big)=\sum_{x\notin T}|a_T(x)|^2.\]
Summing over all $n$ blocks $T$ and applying $|1-2q_y|\le1$,~\eqref{eq-ey-sum}, and~\eqref{eq-tail} yields
\[(1-\zeta p)W\le p\sqrt{\zeta nW}+10\zeta p^2n.\]
If $W>16\zeta p^2n$, then $p\sqrt{\zeta nW}+10\zeta p^2n<(\frac14+\frac58)W=\frac78W\le(1-\zeta p)W$ (as $\zeta p<\frac18$), a contradiction. Hence $W\le16\zeta p^2n$, and substituting this into~\eqref{eq-ey-sum} gives~\eqref{eq-zo-avg}.

\emph{Step 4: ruling out $q_{\max}<\frac12$.} Suppose $q_{\max}<\frac12$. Then $q_y\le2q_y(1-q_y)$ for all $y\in\mathcal{P}$, so $\sum_y b_yq_y\le2W\le32\zeta p^2n$. Averaging $\|a_T\|^2=\sum_{y\in T}|q_y+e_y(T)|^2+\sum_{x\notin T}|a_T(x)|^2$ over all $n$ blocks $T$ and using $|q_y+e_y(T)|^2\le2q_y^2+2|e_y(T)|^2$,~\eqref{eq-ey2} (with $q_y(1-q_y)\le q_y$ and $b_{\min}\sum_y q_y\le|\mathcal{P}|b_{\min}q_{\max}\le pnq_{\max}$), and~\eqref{eq-tail} gives
\[\|a_T\|^2\le\frac{2q_{\max}}n\sum_{y\in\mathcal{P}}b_yq_y+\frac{2\zeta pb_{\min}}n\sum_{y\in\mathcal{P}}q_y+10\zeta p^2q_{\max}\le76\zeta p^2q_{\max}.\]
Comparing with Step~2 ($\|a_T\|^2\ge q_{\max}/(4L_I^2)$) and dividing by $q_{\max}>0$ yields $304\zeta p^2L_I^2\ge1$, contradicting~\eqref{eq-const}. Thus $q_{\max}\ge\frac12$, and Step~2 gives $\|a_T\|^2\ge\frac1{8L_I^2}$, completing~\eqref{eq-zo}.
\end{proof}

Lemma~\ref{lem-zero-one} shows that $\Pi_E$ looks like a $\{0,1\}$-diagonal projection on average, so on almost every block $T$ the vector $a_T=\Pi_E\mathbf{1}_T$ approximates the indicator of $T\cap P_E$, where $P_E=\{x:q_x\ge\frac12\}$. We next rule out $1\le |T\cap P_E|\le p-1$ via a coherent $I$-walk to an $(r-1)$-pair, forcing $|T\cap P_E|=p$ and $\nu_E e_0\approx p$.

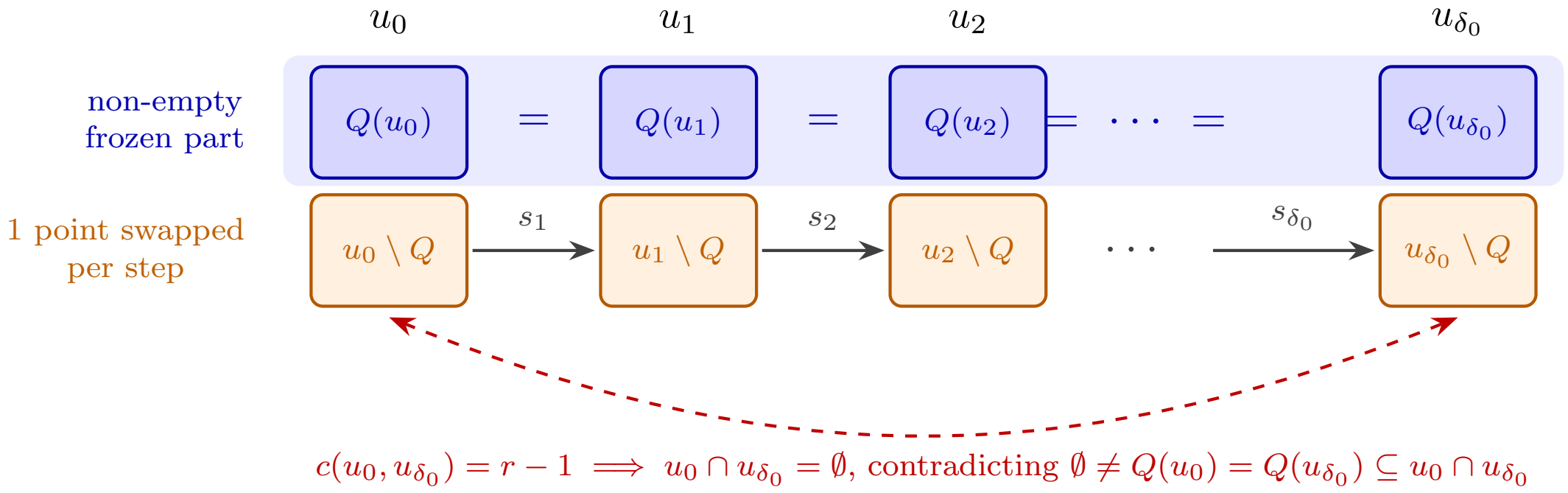
\begin{figure}[ht]
\centering
\begin{tikzpicture}[
  >=Stealth,
  font=\footnotesize,
  lbl/.style={align=center}
]
  \fill[blue!8, rounded corners=4pt] (-0.25, 1.08) rectangle (11.25, 2.25);

  \foreach \x/\name/\botlbl in {0/u_0/A_0, 2.6/u_1/A_1, 5.2/u_2/A_2, 9.6/u_{\delta_0}/A_{\delta_0}} {
    \draw[fill=blue!16, draw=blue!65!black, line width=0.8pt, rounded corners=3pt] (\x, 1.15) rectangle (\x+1.4, 2.15);
    \node[font=\scriptsize\bfseries, text=blue!70!black] at (\x+0.7, 1.65) {$Q(\name)$};
    \draw[fill=orange!12, draw=orange!70!black, line width=0.8pt, rounded corners=3pt] (\x, 0.0) rectangle (\x+1.4, 1.0);
    \node[font=\scriptsize, text=orange!75!black] at (\x+0.7, 0.5) {$\name\setminus Q$};
    \node[font=\footnotesize\bfseries] at (\x+0.7, 2.55) {$\name$};
  }

  \draw[->, thick, black!75] (1.45, 0.5) -- (2.55, 0.5) node[midway, above=1pt, font=\scriptsize] {$s_1$};
  \draw[->, thick, black!75] (4.05, 0.5) -- (5.15, 0.5) node[midway, above=1pt, font=\scriptsize] {$s_2$};
  \node[font=\normalsize, text=black!75] at (7.4, 0.5) {$\cdots$};
  \draw[->, thick, black!75] (8.1, 0.5) -- (9.55, 0.5) node[midway, above=1pt, font=\scriptsize] {$s_{\delta_0}$};

  \node[font=\small\bfseries, text=blue!70!black] at (2.0, 1.65) {$=$};
  \node[font=\small\bfseries, text=blue!70!black] at (4.6, 1.65) {$=$};
  \node[font=\normalsize, text=blue!70!black] at (7.4, 1.65) {$=\ \cdots\ =$};

  \node[lbl, font=\scriptsize, text=blue!70!black, anchor=east] at (-0.45, 1.65) {non-empty\\frozen part};
  \node[lbl, font=\scriptsize, text=orange!75!black, anchor=east] at (-0.45, 0.5) {1 point swapped\\per step};

  \draw[<->, dashed, thick, red!75!black] (0.7, -0.1) to[out=-22, in=-158]
    node[below=2pt, font=\scriptsize, text=red!75!black, fill=white, inner sep=2pt]
    {$c(u_0, u_{\delta_0}) = r-1 \implies u_0 \cap u_{\delta_0} = \emptyset$, contradicting $\emptyset \ne Q(u_0)=Q(u_{\delta_0})\subseteq u_0\cap u_{\delta_0}$}
    (10.3, -0.1);
\end{tikzpicture}
\caption{Eliminating $1\le h\le p-1$ in Lemma~\ref{lem-corner-round}: both $T\cap P_E$ and $T\setminus P_E$ are non-empty on good blocks, and along every good $t_0$- or $t_0^*$-edge the single swapped point stays on one side, freezing the other side $Q(u_a)$. An all-good walk to an $(r-1)$-pair then yields a contradiction.}\label{fig-corner-walk}
\end{figure}

\begin{lemma}\label{lem-corner-round}
Under the hypotheses of Lemma~\ref{lem-zero-one}, $\nu_Ee_0>p-\frac14$.
\end{lemma}
\begin{proof}

Put $P_E=\{x\in\mathcal{P}:q_x\ge\frac12\}$ and $\tau_1=(10\sqrt p\,L_I)^{-1}$.

\emph{Step 1: good blocks and constant intersection.} Call a block $T$ \emph{bad} ($T\in\mathcal{B}$) if $\sum_{y\in T}q_y(1-q_y)>\tau_1/2$ or $\sum_{y\in T}|e_y(T)|^2>\tau_1^2$, and \emph{good} otherwise. By Markov's inequality and~\eqref{eq-zo-avg}, since $\zeta\le\frac1{1000p^4(2d+1)^2}$ (from~\eqref{eq-const}),
\[\frac{|\mathcal{B}|}n\le\frac{32\zeta p^2}{\tau_1}+\frac{16\zeta^2p^3}{\tau_1^2}=320\zeta p^{7/2}(2d+1)+1600\zeta^2p^6(2d+1)^2<\frac1{2(d+1)}.\]
On any good block $T\notin\mathcal{B}$, every $y\in T$ satisfies $\min(q_y,1-q_y)\le2q_y(1-q_y)\le\tau_1$ and $|e_y(T)|\le\tau_1$, hence $|a_T(y)-\mathbf{1}[y\in P_E]|\le2\tau_1$. Summing over $y\in T$ gives
\[\big|\nu_Ee_0-|T\cap P_E|\big|\le2p\tau_1=\frac1{5\sqrt p\,(2d+1)}<\frac14.\]
Since $\nu_Ee_0$ is independent of $T$, the integer $h:=|T\cap P_E|$ is constant over all good blocks $T\notin\mathcal{B}$. If $h=0$, then any good block $T$ has $\|a_T\|^2\le4p\tau_1^2+10\zeta p^2\le\frac1{20L_I^2}<\frac1{8L_I^2}$, contradicting~\eqref{eq-zo}; hence $h\ge1$.

For any two good blocks $T,U\notin\mathcal{B}$, split $\nu_EE(T,U)=\langle a_T,a_U\rangle$ over $T\cap U$, $T\setminus U$, and $\mathcal{P}\setminus T$. For $x\in T\cap U$, $\overline{a_T(x)}a_U(x)$ lies within $(2+2\tau_1)(2\tau_1)\le6\tau_1$ of $\mathbf{1}[x\in P_E]$; on $\mathcal{P}\setminus T$ and $T\setminus U$, Cauchy--Schwarz,~\eqref{eq-zo}, and $\|a_T\|,\|a_U\|\le\sqrt p$ bound each sum by $p^{3/2}\sqrt{10\zeta}$. Using $\zeta\le10^{-5}p^{-6}$,
\[\big|\nu_EE(T,U)-|T\cap U\cap P_E|\big|\le6p\tau_1+2p^{3/2}\sqrt{10\zeta}<\frac14.\]
Thus $|T\cap U\cap P_E|$ is constant over all good pairs $(T,U)$ of any given color.

\emph{Step 2: coherent walk eliminates $1\le h\le p-1$.} Suppose $1\le h\le p-1$, so both $T\cap P_E$ (size $h$) and $T\setminus P_E$ (size $p-h$) are non-empty for every good block $T$. Pick a color $t_0\in I$. For a uniformly random $t_0$-edge $(T,T')$, each endpoint is uniform on $V$, so at least a $1-2|\mathcal{B}|/n>0$ fraction are good; since $|T\cap T'|=p-1$, the common value $h_{t_0}$ of $|T\cap T'\cap P_E|$ on good $t_0$-edges lies in $\{h-1,h\}$. Put $Q(T):=T\cap P_E$ if $h_{t_0}=h$, and $Q(T):=T\setminus P_E$ if $h_{t_0}=h-1$. Then $Q(T)$ is a non-empty subset of $T$ for every good $T$, and because $T$ and $T'$ differ by a single point (outside $P_E$ when $h_{t_0}=h$, and inside $P_E$ when $h_{t_0}=h-1$), we have $Q(T)=Q(T')$ on every good $t_0$-edge (and by symmetry, every good $t_0^*$-edge).

Since $X_{t_0,t_0^*}$ has undirected diameter at most $d$, choose $\delta_0\in\{1,\ldots,d\}$ and a sequence $(s_1,\ldots,s_{\delta_0})\in\{t_0,t_0^*\}^{\delta_0}$ so that the set $\mathcal{W}$ of walks $(u_0,\ldots,u_{\delta_0})$ with $c(u_{j-1},u_j)=s_j$ and $c(u_0,u_{\delta_0})=r-1$ is non-empty. By homogeneity, for each $0\le a\le\delta_0$ the number of walks in $\mathcal{W}$ with $u_a=v$ is
\[(A_{s_{a+1}}\cdots A_{s_{\delta_0}}A_{r-1}A_{s_1}\cdots A_{s_a})(v,v),\]
independent of $v$. Hence in a uniformly random walk in $\mathcal{W}$, every $u_a$ is uniform on $V$, so by the union bound the probability that some $u_a\in\mathcal{B}$ is at most $(\delta_0+1)|\mathcal{B}|/n\le(d+1)|\mathcal{B}|/n<1$. Thus some walk $(u_0,\ldots,u_{\delta_0})\in\mathcal{W}$ consists entirely of good blocks; then $Q(u_0)=Q(u_1)=\cdots=Q(u_{\delta_0})\ne\emptyset$, so $u_0\cap u_{\delta_0}\ne\emptyset$, contradicting $c(u_0,u_{\delta_0})=r-1$ (Figure~\ref{fig-corner-walk}).

Therefore $h=p$, and the first display above gives $\nu_Ee_0>p-\frac14$.
\end{proof}

Since every non-zero Hermitian idempotent $E\le F_1$ with $GE=\nu_EE$ already consumes almost the entire total point-degree sum $\sum_y b_y=pn$, no two orthogonal ones can coexist, yielding spectral rigidity of $F_1$.

\begin{theorem}[spectral rigidity of $F_1$]\label{thm-corner}
Assume a point structure $(\phi,I)$ with parameters $(p,d,\zeta)$ satisfying~\eqref{eq-const}. Then:
\begin{enumerate}
\item $G$ has a single eigenvalue $\nu$ on $F_1$.
\item $F_1\mathcal{A}_\mathbb{C}F_1=\mathbb{C}F_1$ (and hence $F_1\mathcal{A}F_1=\mathbb{R}F_1$). Thus for every $H\in\mathcal{A}_\mathbb{C}$ there is a scalar $\theta(H)\in\mathbb{C}$ with $F_1HF_1=\theta(H)F_1$, and $\theta(H)\in\mathbb{R}$ when $H\in\mathcal{A}$.
\item $C(x,y)$ ($x\ne y$) depends only on the parts of $x$ and $y$. Writing $C_{Y}$ for its value on a part $Y$ (with $C_{Y}=0$ if $k_{Y}=1$), we have $b_{Y}-C_{Y}=\nu$.
\end{enumerate}
\end{theorem}
\begin{proof}
Let $E\in\mathcal{A}_\mathbb{C}$ be any non-zero Hermitian idempotent with $E\le F_1$ and $GE=\nu_EE$. By Lemma~\ref{lem-corner-round}, $\nu_Ee_0>p-\frac14$, and~\eqref{eq-zo-avg} gives
\[\frac1n\sum_{y\in\mathcal{P}}b_yq_y=\nu_Ee_0-\frac1n\sum_{T\in\mathcal{T}}\sum_{y\in T}e_y(T)>p-\frac14-4\zeta p^2>p-\frac13.\]
Two orthogonal such idempotents $E,E'$ would give $\Pi_E\Pi_{E'}=0$, so $q_y(E)+q_y(E')\le1$ for all $y\in\mathcal{P}$; summing against $b_y$ yields $2(p-\frac13)n<\sum_yb_y=pn$, a contradiction (as $p\ge2$). Since the spectral projections of $G$ on $\operatorname{im}F_1$ are pairwise orthogonal idempotents in $\mathcal{A}_\mathbb{C}$ below $F_1$, there is only one, $E=F_1$, proving~(1). Consequently every Hermitian idempotent $E\le F_1$ in $\mathcal{A}_\mathbb{C}$ satisfies $GE=\nu E$ and hence is $0$ or $F_1$. For any $H\in\mathcal{A}_\mathbb{C}$, the spectral projections of the Hermitian elements $\frac12F_1(H+H^*)F_1$ and $\frac1{2i}F_1(H-H^*)F_1$ lie in $\mathcal{A}_\mathbb{C}$ below $F_1$, so $F_1HF_1\in\mathbb{C}F_1$ (and in $\mathbb{R}F_1$ for real $H$), proving~(2).

For~(3), let $\varphi\in\mathbb{C}^{\mathcal{P}}$ have zero sum on each part. By Lemma~\ref{lem-parts}, $\varphi\perp\ker B$ and $\langle B\varphi,\mathbf{1}\rangle=\langle\varphi,b\rangle=0$, so $B\varphi\in\operatorname{im}F_1$ and $B(C\varphi-\nu\varphi)=0$. Since $\langle C\varphi,\mathbf{1}_{Y}\rangle=k_{Y}\langle B\varphi,\mathbf{1}\rangle=0$ on every part $Y$, we also have $C\varphi=\nu\varphi$. Thus $C-\nu I$ annihilates all such $\varphi$; being symmetric, it is constant on each block of the partition into parts. Testing $\varphi=\delta_x-\delta_y$ for distinct $x,y\in Y$ (possible as $|Y|\ge2$ by Lemma~\ref{lem-parts}(1)) gives $b_{Y}-C_{Y}=\nu$.
\end{proof}

\begin{corollary}\label{cor-regular}
Under the hypotheses of Theorem~\ref{thm-corner}, $C_{Y}\le \zeta b_{\min}$ for every part $Y$, $b_{\min}\le2\nu$, and $b_x/b_y\le1+3\zeta$ for all $x,y\in\mathcal{P}$.
\end{corollary}
\begin{proof}
By~(P2), $C(x,y)\le \zeta b_{\min}$ for $x\ne y$, so $C_Y\le \zeta b_{\min}$ for every part $Y$. By Theorem~\ref{thm-corner}(3), $\nu=b_Y-C_Y\ge b_Y-\zeta b_{\min}$ for every $Y$; choosing $Y$ with $b_Y=b_{\min}$ gives $\nu\ge(1-\zeta)b_{\min}\ge\frac12 b_{\min}$, while $b_Y=\nu+C_Y\le b_{\min}+\zeta b_{\min}$ (and $b_x/b_y\le(1+\zeta)/(1-\zeta)\le1+3\zeta$ as $\zeta<\frac12$).
\end{proof}

The next lemma converts a large point support into linear vertex motion; it is used in Theorems~\ref{thm-frozen}, \ref{thm-dich}, and~\ref{thm-fis}.

\begin{lemma}\label{lem-pts-blocks}
Under the hypotheses of Theorem~\ref{thm-corner}, let $1\ne g\in\Aut(\mathfrak{X})$ and let $W\subseteq\mathcal{P}$ be its support on points.
\begin{enumerate}
\item If some part $Y$ satisfies $|W\cap Y|\ge\gamma|Y|$ ($\gamma>0$), then $g$ moves at least $(\gamma-\zeta p)n$ vertices.
\item If $x\in W\cap Y_0$ lies in a part $Y_0$ and at least $\beta b_{Y_0}$ blocks through $x$ meet $W\setminus\{x\}$ ($\beta>0$), then some part $Y$ satisfies $|W\cap Y|\ge(\beta/p)|Y|$, and hence $g$ moves at least $(\beta/p-\zeta p)n$ vertices.
\end{enumerate}
\end{lemma}
\begin{proof}
(1) Let $Z(T)=|T\cap W\cap Y|$. By Lemma~\ref{lem-parts}(1)--(2), $\sum_TZ=|W\cap Y|b_Y$, and using $(|Y|-1)C_Y=(k_Y-1)b_Y$ we get $\sum_TZ^2\le k_Y|W\cap Y|b_Y$. By Cauchy--Schwarz and $|Y|/k_Y=n/b_Y$, at least $|W\cap Y|b_Y/k_Y\ge\gamma n$ blocks meet $W$. Every block with $gT=T$ that meets $W$ contains a distinct pair $\{w,gw\}$, and by~(P2) at most $|\mathcal{P}|\zeta b_{\min}\le \zeta pn$ blocks contain such a pair; hence $g$ moves at least $(\gamma-\zeta p)n$ vertices.

(2) Let $C_{Y_0,Y}$ be the common value of $C(x,y)$ for $x\in Y_0$, $y\in Y\setminus\{x\}$ (Theorem~\ref{thm-corner}(3)). Counting pairs $(T,y)$ with $x\in T$ and $y\in T\cap(W\setminus\{x\})$ gives $\beta b_{Y_0}\le\sum_YC_{Y_0,Y}|W\cap Y|$, whereas $\sum_YC_{Y_0,Y}|Y|=(p-1)b_{Y_0}+C_{Y_0}\le pb_{Y_0}$ (as $C_{Y_0}\le \zeta b_{\min}\le b_{Y_0}$). Hence some part $Y$ has $|W\cap Y|\ge(\beta/p)|Y|$, and~(1) gives the motion bound.
\end{proof}

Before invoking full replacement, Theorem~\ref{thm-corner} and Lemma~\ref{lem-pts-blocks} already dispose of the frozen-clique case from Lemma~\ref{lem-frozen}.

\begin{theorem}\label{thm-frozen}
Assume a point structure $(\phi,I)$ with parameters $(p,d,\zeta)$ satisfying~\eqref{eq-const}. Suppose every $u\in V$ is equipped with a subset $A(u)\subseteq\phi(u)$ of constant size $1\le a\le p-1$ such that:
\begin{enumerate}
\item $u\mapsto A(u)$ is injective and $A(gu)=g(A(u))$ for every $g\in  \Aut(\mathfrak{X})$;
\item the $V\times V$ matrix $H:=B_AB^T$, where $B_A(u,M)=\mathbf{1}[M\in A(u)]$, lies in $\mathcal{A}$.
\end{enumerate}
Then $\motion(\mathfrak{X})\ge n/(4p^2)$.
\end{theorem}
\begin{proof}
We are going to show that spectral rigidity $F_1HF_1=\theta_HF_1$ forces the frozen-incidence count $b'_M$ to be nearly constant across all points, hence bounded below $b_M$ by $b_M/(2p)$; any automorphism moving $M_0$ must therefore move a second point in every non-frozen block through $M_0$.

Put $b'_M:=|\{u\in V:M\in A(u)\}|=(B_A^T\mathbf{1})_M$ and $S_H:=\frac12(B^TB_A+B_A^TB)$. By Theorem~\ref{thm-corner}(2), $F_1HF_1=\theta_HF_1$ for some $\theta_H\in\mathbb{R}$. For any $\varphi\in\mathbb{R}^{\mathcal{P}}$ with zero sum on every part, $B\varphi\in\operatorname{im}F_1$ and $C\varphi=\nu\varphi$ as in Theorem~\ref{thm-corner}(3), so
\[\nu\,\varphi^TS_H\varphi=\langle B\varphi,B_AC\varphi\rangle=\langle B\varphi,HB\varphi\rangle=\langle B\varphi,F_1HF_1B\varphi\rangle=\theta_H\|B\varphi\|^2=\nu\theta_H\|\varphi\|^2.\]
Dividing by $\nu>0$ gives $\varphi^T(S_H-\theta_HI)\varphi=0$.

For $M\in\mathcal{P}$, $(S_H)_{M,M}=b'_M$ (as $A(u)\subseteq\phi(u)$), while for $M\ne M'$, $0\le(B^TB_A)_{M,M'}\le C(M,M')\le \zeta b_{\min}$, so $(S_H)_{M,M'}\in[0,\zeta b_{\min}]$. Every part $Y$ has $b_Y\le K+1$ (blocks through $M\in Y$ are pairwise non-$(r-1)$), so $|Y|=k_Yn/b_Y\ge n/(K+1)\ge16/\zeta\ge3$ by Lemma~\ref{lem-parts}(2) and~\eqref{eq-const}. For any three distinct points $M_1,M_2,M_3\in Y$, testing $\varphi=e_{M_i}-e_{M_j}$ gives $b'_{M_i}+b'_{M_j}-2\theta_H=2(S_H)_{M_i,M_j}$, hence
\[b'_{M_1}-\theta_H=(S_H)_{M_1,M_2}+(S_H)_{M_1,M_3}-(S_H)_{M_2,M_3}\in[-\zeta b_{\min},\,2\zeta b_{\min}].\]
Thus $\theta_H-\zeta b_{\min}\le b'_M\le\theta_H+2\zeta b_{\min}$ for every $M\in\mathcal{P}$. Summing over $M\in\mathcal{P}$ and using $\sum_Mb'_M=an$, $\sum_Mb_M=pn$, and $b_{\max}\le(1+3\zeta)b_{\min}$ (Corollary~\ref{cor-regular}),
\[\theta_H-\zeta b_{\min}\le\frac{an}{|\mathcal{P}|}=\frac ap\cdot\frac{pn}{|\mathcal{P}|}\le\frac{p-1}p(1+3\zeta)b_{\min}\le\Big(1-\frac1p+3\zeta\Big)b_{\min}.\]
Hence every $M\in\mathcal{P}$ satisfies $b'_M\le(1-\frac1p+6\zeta)b_M$, and thus $b_M-b'_M\ge(\frac1p-6\zeta)b_M\ge\frac{b_M}{2p}$.

Now let $1\ne g\in\Aut(\mathfrak{X})$ have point support $W\subseteq\mathcal{P}$. By injectivity of $\phi$, $W\ne\emptyset$; pick $M_0\in W\cap Y_0$ for some part $Y_0$. For any block $u$ with $M_0\in\phi(u)\setminus A(u)$, we must have $\phi(u)\cap(W\setminus\{M_0\})\ne\emptyset$: otherwise $g$ fixes every point of $A(u)\subseteq\phi(u)\setminus\{M_0\}$, so $A(gu)=g(A(u))=A(u)$, forcing $gu=u$ by injectivity of $A$, whence $g$ preserves $\phi(u)$ while fixing $\phi(u)\setminus\{M_0\}$ and thus fixes $M_0$, a contradiction. By the bound above, at least $b_{Y_0}/(2p)$ blocks through $M_0$ have $M_0\notin A(u)$ and hence meet $W\setminus\{M_0\}$. Applying Lemma~\ref{lem-pts-blocks}(2) with $\beta=1/(2p)$ shows that $g$ moves at least $(\frac1{2p^2}-\zeta p)n\ge n/(4p^2)$ vertices.
\end{proof}

\subsection{Constant block-degree and exchange number}\label{sec-ps-sigma}

From now on we assume a point structure $(\phi,I)$ with parameters $(p,d,\zeta)$ and full replacement satisfying~\eqref{eq-const}. In a product system $\mathcal{T}(m,k,\ell)$, a point $y\notin T$ belonging to a part $Y$ can replace every point of $T\cap Y$, so the number of points of $T$ replaceable by $y$ is constant. Using spectral rigidity $F_1\mathcal{A}F_1=\mathbb{R}F_1$ together with Lemma~\ref{lem-tail}, we next show that this exchange count is already a single constant $\sigma\ge1$ independent of $T$ and $y$, and that the block-degree $b_x$ is constant across all parts. For a block $T\in\mathcal{T}$ and a point $y\notin T$, the \emph{exchange number} of $y$ with $T$ is
\[\sigma_T(y):=|\{x\in T:T-x+y\in\mathcal{T}\}|.\]

\begin{theorem}[constant exchange number]\label{thm-sigma}
Assume a point structure $(\phi,I)$ with parameters $(p,d,\zeta)$ and full replacement satisfying~\eqref{eq-const}. Then:

\begin{enumerate}\setlength{\itemsep}{2pt}\setlength{\parskip}{0pt}
\item There is an integer $\sigma\ge1$ such that $\sigma_T(y)=\sigma$ for all blocks $T$ and all $y\notin T$, and the block-degree $b_x=:b$ is constant across all $x\in\mathcal{P}$.
\item Every part $Y$ satisfies $|Y|/k_{Y}=n/b$, $\sigma\le k_{Y}$, and for every block $T$,
\begin{equation}\label{eq-sum-ell}
\sum_{x\in T\cap Y}\big(|\mathrm{Pen}(T\setminus\{x\})|-1\big)=\sigma(|Y|-k_{Y}).
\end{equation}
\item Every part $Y$ satisfies $|Y|\ge10^6p^6$, and every pencil satisfies $|\mathrm{Pen}(A)|\ge\bar s>10^5p^5$.
\end{enumerate}
\end{theorem}
\begin{proof}
Idea: the matrix $Z=F_1A_{p-1}-\theta F_1\in\mathcal{A}$ (where $A_{p-1}:=A_{S_{p-1}}$) has a point profile $a_U$ that equals $\sigma_U(y)-s_y$ off the block $U$, for explicit scalars $s_y$. By Lemma~\ref{lem-tail}, the off-block $L^2$ norm is less than $\frac12$, so $\sigma_U(y)$ is the integer nearest to $s_y$ independently of $U$; four exact identities then determine $s_y$.

Let $A_{p-1}:=A_{S_{p-1}}$, which is symmetric of degree $k_{p-1}:=k_{S_{p-1}}$; put $\theta=\theta(A_{p-1})$ and $Z=F_1A_{p-1}-\theta F_1\in\mathcal{A}$. Then $F_1Z=Z$ and $Z\mathbf{1}=0=\mathbf{1}^TZ$. Let $a_U=B^TZ\delta_U$. Since $B^TF_1=B^T-\frac1nb_{\mathrm{vec}}\mathbf{1}^T$ (where $b_{\mathrm{vec}}=(b_y)_y$),
\begin{equation}\label{eq-z}
a_U(y)=N_{p-1}(U,y)-s_y-\theta\mathbf{1}[y\in U],\qquad s_y=(k_{p-1}-\theta)b_y/n,
\end{equation}
where $N_{p-1}(U,y)$ is the number of $S_{p-1}$-neighbors of $U$ containing $y$. Thus $a_U(y)=\sigma_U(y)-s_y$ for $y\notin U$, and $a_U(y)=k_{p-1}+1-|\mathrm{Pen}(U\setminus\{y\})|-s_y-\theta$ for $y\in U$. We use four exact identities:
\begin{itemize}\setlength{\itemsep}{2pt}\setlength{\parskip}{0pt}
\item $\|a_U\|^2=\nu(Z^TZ)(U,U)$, since $GZ=\nu Z$;
\item $\sum_{y\in U}a_U(y)=(GZ)(U,U)=\nu Z(U,U)=0$, because $Z$ has constant diagonal and $\tr Z=\tr(F_1A_{p-1}F_1)-\theta\tr F_1=0$;
\item $\sum_Ua_U(y)=e_y^TB^TZ\mathbf{1}=0$;
\item $\sum_{U\ni y}a_U(y)=(Be_y)^TZ(Be_y)=0$, because writing $Be_y=\frac{b_y}n\mathbf{1}+g$ with $g=F_1Be_y\perp\mathbf{1}$ gives $(Be_y)^TZ(Be_y)=\langle g,F_1A_{p-1}F_1g\rangle-\theta\|g\|^2=0$.
\end{itemize}

 By Lemma~\ref{lem-tail} and the first identity, using $b_{\min}\le2\nu$ (Corollary~\ref{cor-regular}),
\[\mathrm{Off}(U):=\sum_{y\notin U}a_U(y)^2\le20\zeta p\|a_U\|^2,\]
so $\mathrm{Off}(U)\le40\zeta p\,\mathrm{On}(U)$, where $\mathrm{On}(U)=\sum_{y\in U}a_U(y)^2$. By Lemma~\ref{lem-parts}(2) and~\eqref{eq-const}, every part $Y$ satisfies $|Y|=k_{Y}n/b_{Y}\ge n/(K+1)\ge16/\zeta\ge10^6p^6$, so $|\mathcal{P}|\ge10^6p^6\ge4p$. Since $\bar s\le|\mathcal{P}|$, we have $k_{p-1}\le p(\bar s+p)\le\frac54p|\mathcal{P}|$, and hence $|\theta|\le k_{p-1}$ and $b_{\max}/n\le2p/|\mathcal{P}|$ give $s_y\le5p^2$; Corollary~\ref{cor-regular} also gives $|s_y-s_{y'}|\le1$.

By the pencil window, the $p$ numbers $a_U(y)$ ($y\in U$) lie in an interval of length $p$ and sum to $0$, so each has absolute value at most $p$, giving $\mathrm{On}(U)\le p^3$. Hence, for every block $U$,
\begin{equation}\label{eq-off}
\sum_{y\notin U}(\sigma_U(y)-s_y)^2\le40\zeta p^4<\tfrac14.
\end{equation}
Thus $\sigma_U(y)$ is the integer nearest to $s_y$ for all $U\not\ni y$; call it $\sigma_y$. Subtracting the fourth identity from the third gives $\sum_{U\not\ni y}(\sigma_y-s_y)=0$, so $s_y=\sigma_y$. Since every $y$ has a pencil-mate, $\sigma_y\ge1$, and since a point replacing a point of $U$ is its pencil-mate, $\sigma_y\le k_{Y}$ for $y\in Y$.

 For any parts $Y,Y'$, $\sigma_{Y}/\sigma_{Y'}=b_{Y}/b_{Y'}\le1+3\zeta$; as these are integers at most $p$, they are equal, and hence $b_x=:b$ is constant. Counting incidences with $Y$ gives $k_{Y}n=b|Y|$. Finally,~\eqref{eq-sum-ell} counts pairs $(x,y)$ with $x\in T\cap Y$, $y\in Y\setminus T$, and $T-x+y\in\mathcal{T}$ in two ways; since $\sigma\ge1$, $k_{Y}\le p$, and $|Y|\ge10^6p^6$, the window gives $p(\bar s+p-2)\ge|Y|-p>5\cdot10^5p^6$, whence $|\mathrm{Pen}(A)|\ge\bar s>10^5p^5$ for every pencil $A$.
\end{proof}

With $b$ constant, $F_1\mathcal{A}F_1=\mathbb{R}F_1$ implies that every non-diagonal color occurs between some block avoiding $y$ and some block containing $y$, for every point $y\in\mathcal{P}$.

\begin{lemma}\label{lem-seen}
Assume a point structure $(\phi,I)$ with parameters $(p,d,\zeta)$ and full replacement satisfying~\eqref{eq-const}. For every color $i\ne0$ and point $y\in\mathcal{P}$, there exist blocks $T\not\ni y$ and $U\ni y$ with $c(T,U)=i$.
\end{lemma}
\begin{proof}
Write $f_y=Be_y=\frac bn\mathbf{1}+g$ with $g\in\operatorname{im}F_1$, and let $N_i(T,y)$ be the number of $U\ni y$ with $c(T,U)=i$. Then
\[\sum_{T\not\ni y}N_i(T,y)=k_ib-\langle f_y,A_if_y\rangle=(k_i-\theta(A_i))\,b(1-b/n).\]
Here $\theta(A_i)=\theta(H)$ for $H=\frac12(A_i+A_{i^*})$, and $\theta(H)<k_i$ since $X_{i,i^*}$ is connected.
\end{proof}

\begin{definition}\label{def-complete-part}
Under the hypotheses of Theorem~\ref{thm-sigma}, a part $Y$ is \emph{complete} if $\sigma=k_Y$, and \emph{incomplete} if $\sigma<k_Y$.
\end{definition}

In a complete part, every $y\in Y\setminus T$ replaces every point of $T\cap Y$, just as in a product system. In an incomplete part, two points cannot be exchanged in too many blocks (Lemma~\ref{lem-m}), which yields the motion bound in Theorem~\ref{thm-dich}. 

Let $m(x,x')$ be the number of $(p-1)$-subsets $A$ with $A\cup\{x\},A\cup\{x'\}\in\mathcal{T}$.

\begin{lemma}\label{lem-m}
Assume a point structure $(\phi,I)$ with parameters $(p,d,\zeta)$ and full replacement satisfying~\eqref{eq-const}. If $x\ne x'$ lie in an incomplete part $Y$ with $k=k_{Y}$, then $m(x,x')\le(1-\frac1{2k})b$.
\end{lemma}
\begin{proof}
Count pairs $(U,z)$ with $U\ni x'$, $x\notin U$, $z\in U$, and $U-z+x\in\mathcal{T}$. By Theorem~\ref{thm-sigma} there are $\sigma(b-C_{Y})$ such pairs. Those with $z=x'$ number $m(x,x')$; those with $z\ne x'$ correspond to a block $W=U-z+x\supseteq\{x,x'\}$ together with $z\in\mathrm{Pen}(W\setminus\{x\})\setminus\{x\}$. Hence
\[m(x,x')=\sigma(b-C_{Y})-\sum_{W\supseteq\{x,x'\}}\big(|\mathrm{Pen}(W\setminus\{x\})|-1\big).\]
By~\eqref{eq-sum-ell} and the pencil window, every $|\mathrm{Pen}(A)|-1\ge\sigma(|Y|-k)/k-p+1$; there are $C_{Y}$ blocks $W\supseteq\{x,x'\}$, and $(|Y|-1)C_{Y}=(k-1)b$. Substituting and using $\sigma\le k-1$ (as $Y$ is incomplete), we obtain
\[m(x,x')\le\sigma b-C_{Y}\Big(\frac{\sigma|Y|}k-p+1\Big)=\sigma b\,\frac{|Y|-k}{k(|Y|-1)}+\frac{(k-1)(p-1)b}{|Y|-1}\le\Big(1-\frac1k+\frac{p^2}{|Y|-1}\Big)b.\]
Since $|Y|\ge10^6p^6>6p^3+2$ (Theorem~\ref{thm-sigma}), the claim follows.
\end{proof}

\subsection{Link rigidity and the product-system dichotomy}\label{sec-ps-dich}

When every part is incomplete ($\sigma<k_Y$), Lemma~\ref{lem-m} already bounds the number of blocks in which a moved point can be swapped alone, which will yield linear motion in Theorem~\ref{thm-dich}. To complete the dichotomy, it remains to handle the case where some part $Y_0$ is complete ($\sigma=k_{Y_0}$) and show that completeness propagates to all parts, forcing $\mathcal{T}=\mathcal{T}(m,k,\ell)$. The mechanism is local: exchanges in $Y_0$ force any two disjoint edges in every link $Y_L$ to have either $2$ or $4$ edges between them, which characterizes complete and complete bipartite graphs via the following elementary lemma.

\begin{lemma}\label{lem-24}
Let $G$ be a graph of minimum degree at least $3$ in which any two vertex-disjoint edges have either $2$ or $4$ edges between them. Then $G$ is complete or complete bipartite.
\end{lemma}
\begin{proof}
Clearly $G$ is connected, since edges in different components have no edges between them.

Suppose $G$ contains a triangle, and let $C_0$ be a maximal clique with $|C_0|\ge3$. If $C_0\ne V(G)$, pick $w\notin C_0$ with a neighbor $u\in C_0$; by maximality $w\not\sim v$ for some $v\in C_0$. For any $z\in C_0\setminus\{u,v\}$, there are $2+\mathbf{1}[w\sim z]$ edges between $wu$ and $vz$, forcing $w\not\sim z$. Thus every vertex outside $C_0$ with a neighbor in $C_0$ has a unique such neighbor. Picking $w'\in N(w)\setminus\{u\}$ (so $w'\notin C_0$) and distinct $v,z\in C_0\setminus\{u\}$, there are $\mathbf{1}[w'\sim v]+\mathbf{1}[w'\sim z]$ edges between $ww'$ and $vz$, forcing $w'$ to have two neighbors in $C_0$, a contradiction. Hence $G$ is complete.

Suppose $G$ is triangle-free. Then any two vertex-disjoint edges have $2$ edges between them, forming a perfect matching. Fix an edge $ab$. Every other vertex has a neighbor outside $\{a,b\}$, so it lies on an edge disjoint from $ab$ and hence in $N(a)\cup N(b)$. Because $G$ is triangle-free, $N(a)$ and $N(b)$ are disjoint independent sets. For any $y\in N(a)\setminus\{b\}$ and $z\in N(b)\setminus\{a\}$, there are $1+\mathbf{1}[y\sim z]$ edges between $ay$ and $bz$, forcing $y\sim z$; thus $G$ is complete bipartite.
\end{proof}

\begin{remark}
Lemma~\ref{lem-24} and Theorem~\ref{thm-nomix} below are local characterizations in the spirit of known ones: a connected graph that is locally $L(K_{s,t})$ with $c_2\le4$ is a Johnson graph or a quotient of one \cite[Thm.~9.1.3]{BCN} (see also \cite[Thm.~2.21]{kivva-geometric}), and Maurer \cite{Maurer73} characterized matroid basis graphs via local neighborhoods. Here, complete or complete bipartite links together with constant exchange number $\sigma$ directly force $\mathcal{T}=\mathcal{T}(m,k,\ell)$ without assuming the matroid axioms.
\end{remark}

\begin{theorem}\label{thm-nomix}
Assume a point structure $(\phi,I)$ with parameters $(p,d,\zeta)$ and full replacement satisfying~\eqref{eq-const}. If some part is complete, then all parts are complete, all parts $Y$ have the same size $m$ and the same $k_{Y}=k$, and $\mathcal{T}=\mathcal{T}(m,k,\ell)$ with $k\ell=p$.
\end{theorem}
\begin{proof}

Let $Y_0$ be a complete part ($\sigma=k_{Y_0}$).

\emph{Step 1: every link is complete or complete bipartite.} Let $i\in S_{p-2}$ be any color of intersection size $p-2$. By Lemma~\ref{lem-seen}, for $y\in Y_0$ there exist blocks $T\not\ni y$ and $U\ni y$ with $c(T,U)=i$. Write $T=L\cup\{x,x'\}$ and $U=L\cup\{y,y'\}$ (with $L=\emptyset$ if $p=2$). Since $|T\cap Y_0|=|U\cap Y_0|$, we may assume $x\in Y_0$.
\begin{itemize}
\item If $y'\in Y_0$, then $x'\in Y_0$, and all four sets $L\cup\{x\text{ or }x',y\text{ or }y'\}$ are blocks (by exchanges in $T$, as $Y_0$ is complete); hence there are $4$ edges of $Y_L$ between $xx'$ and $yy'$.
\item If $y'\notin Y_0$, then $x'\notin Y_0$; now $L\cup\{x',y\}=T-x+y$ and $L\cup\{x,y'\}=U-y+x$ are blocks, while $L\cup\{x,y\}$ and $L\cup\{x',y'\}$ have the wrong number of points in $Y_0$, so there are $2$ edges of $Y_L$ between $xx'$ and $yy'$.
\end{itemize}
By Lemma~\ref{lem-pencil}(2), this count depends only on $i$, so in every link $Y_L$ ($|L|=p-2$) any two vertex-disjoint edges have $2$ or $4$ edges between them (Figure~\ref{fig-link-24}). Since every vertex $x$ of $Y_L$ has degree $|\mathrm{Pen}(L\cup\{x\})|>10^5p^5\ge3$ (Theorem~\ref{thm-sigma}), Lemma~\ref{lem-24} shows that every link $Y_L$ is complete or complete bipartite.

\begin{figure}[ht]
\centering
\begin{tikzpicture}[
  >=Stealth,
  font=\footnotesize,
  lbl/.style={align=center}
]
  \begin{scope}
    \draw[rounded corners=6pt, fill=blue!4, draw=blue!50!black, line width=0.7pt] (-0.55,-0.55) rectangle (5.55,3.85);
    \node[lbl, font=\footnotesize\bfseries, text=blue!65!black] at (2.5,3.52) {Case A: $x,x',y,y'\in Y_0$ {\scriptsize(complete)}};

    \node[circle, fill=blue!75!black, inner sep=2.2pt, label={[left=2pt, font=\footnotesize]$x$}] (ax) at (1.0, 2.55) {};
    \node[circle, fill=blue!75!black, inner sep=2.2pt, label={[left=2pt, font=\footnotesize]$x'$}] (axp) at (1.0, 0.65) {};
    \node[circle, fill=blue!75!black, inner sep=2.2pt, label={[right=2pt, font=\footnotesize]$y$}] (ay) at (4.0, 2.55) {};
    \node[circle, fill=blue!75!black, inner sep=2.2pt, label={[right=2pt, font=\footnotesize]$y'$}] (ayp) at (4.0, 0.65) {};

    \draw[very thick, black!75] (ax) -- (axp);
    \draw[very thick, black!75] (ay) -- (ayp);

    \draw[thick, teal!75!black] (ax) -- (ay);
    \draw[thick, teal!75!black] (ax) -- (ayp);
    \draw[thick, teal!75!black] (axp) -- (ay);
    \draw[thick, teal!75!black] (axp) -- (ayp);

    \node[font=\scriptsize, text=teal!75!black, fill=blue!4, inner sep=2pt] at (2.5, -0.18) {\textbf{$4$ edges} between $xx'$ and $yy'$};
  \end{scope}

  \begin{scope}[xshift=6.5cm]
    \draw[rounded corners=6pt, fill=gray!4, draw=black!55, line width=0.7pt] (-0.3,-0.55) rectangle (5.95,3.85);
    \node[lbl, font=\footnotesize\bfseries, text=black!85] at (2.82,3.52) {Case B: $x,y\in Y_0$,\ \ $x',y'\notin Y_0$};

    \fill[blue!8, rounded corners=4pt] (0.15, 2.0) rectangle (5.65, 3.1);
    \node[anchor=north east, font=\scriptsize, text=blue!65!black] at (5.55, 3.02) {$Y_0$};
    \node[anchor=south east, font=\scriptsize, text=black!65] at (5.55, 0.15) {$\mathcal{P}\setminus Y_0$};

    \node[circle, fill=blue!75!black, inner sep=2.2pt, label={[left=2pt, font=\footnotesize]$x$}] (bx) at (1.1, 2.55) {};
    \node[circle, fill=orange!75!black, inner sep=2.2pt, label={[left=2pt, font=\footnotesize]$x'$}] (bxp) at (1.1, 0.65) {};
    \node[circle, fill=blue!75!black, inner sep=2.2pt, label={[right=2pt, font=\footnotesize]$y$}] (by) at (4.1, 2.55) {};
    \node[circle, fill=orange!75!black, inner sep=2.2pt, label={[right=2pt, font=\footnotesize]$y'$}] (byp) at (4.1, 0.65) {};

    \draw[very thick, black!75] (bx) -- (bxp);
    \draw[very thick, black!75] (by) -- (byp);

    \draw[thick, teal!75!black] (bx) -- (byp);
    \draw[thick, teal!75!black] (bxp) -- (by);

    \draw[dashed, thick, red!75!black] (bx) -- (by) node[midway, fill=blue!8, inner sep=1pt, font=\scriptsize, text=red!75!black] {$\times$ (too many in $Y_0$)};
    \draw[dashed, thick, red!75!black] (bxp) -- (byp) node[midway, fill=gray!4, inner sep=1pt, font=\scriptsize, text=red!75!black] {$\times$ (too few in $Y_0$)};

    \node[font=\scriptsize, text=teal!75!black] at (2.7, -0.18) {\textbf{$2$ edges} between $xx'$ and $yy'$};
  \end{scope}
\end{tikzpicture}
\caption{Exchanges in a complete part $Y_0$ force any two vertex-disjoint edges $xx'$ and $yy'$ in a link $Y_L$ to have either $4$ edges between them (left) or $2$ edges between them (right, where $xy$ and $x'y'$ violate constant $|T\cap Y_0|$). By Lemma~\ref{lem-24}, every link $Y_L$ is therefore complete or complete bipartite.}\label{fig-link-24}
\end{figure}
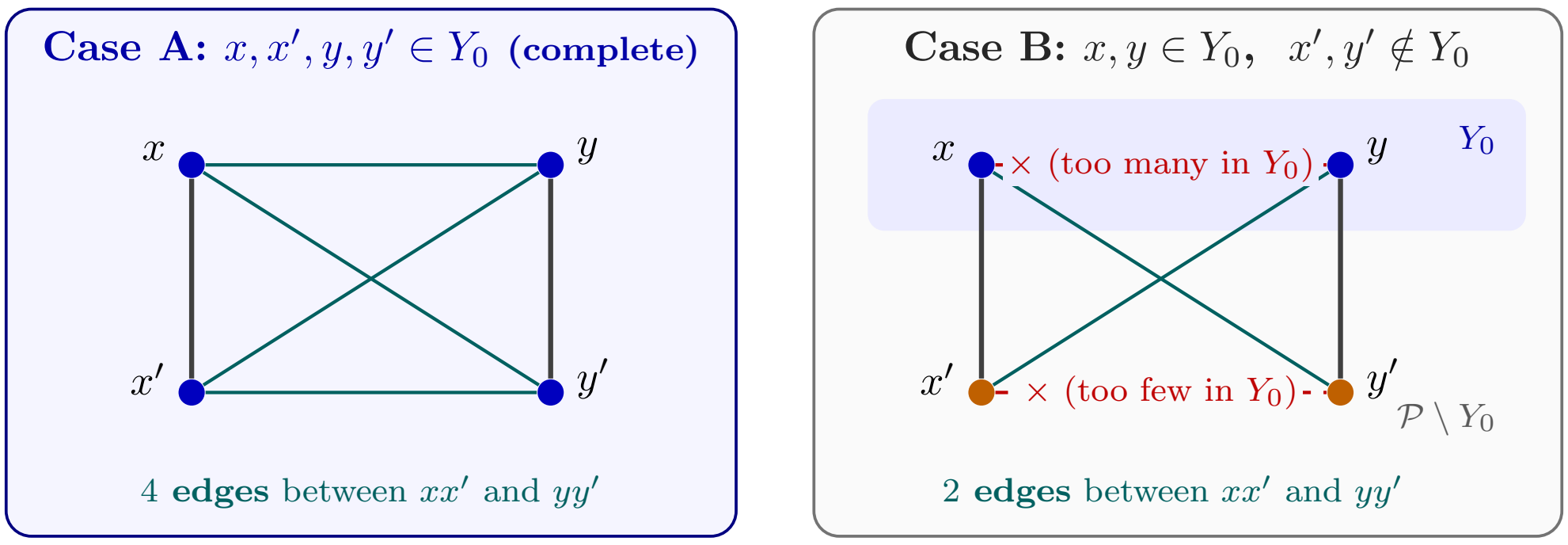

\emph{Step 2: equivalence classes of replaceable points.} For any block $T$ and $x\in T$, put $P(T,x):=\mathrm{Pen}(T\setminus\{x\})\setminus\{x\}$; it is non-empty and disjoint from $T$. For distinct $x,x'\in T$ with $L=T\setminus\{x,x'\}$, we have $\mathrm{Pen}(T\setminus\{x\})=N_{Y_L}(x')$ and $\mathrm{Pen}(T\setminus\{x'\})=N_{Y_L}(x)$. Thus if $Y_L$ is complete then $P(T,x)=P(T,x')$, whereas if $Y_L$ is complete bipartite then $P(T,x)\cap P(T,x')=\emptyset$. Hence $x\equiv_T x'\iff P(T,x)=P(T,x')$ is an equivalence relation on $T$. Any $y\in P(T,x)$ replaces $x'\in T$ iff $y\in P(T,x')$ iff $x'\equiv_T x$; by Theorem~\ref{thm-sigma}, every $\equiv_T$-class therefore has size $\sigma$.

Fix any part $Y$. Every $\equiv_T$-class lies inside a single part. Let $C_1,\ldots,C_q$ be the $\equiv_T$-classes contained in $T\cap Y$, with $P_a:=P(T,x)$ ($x\in C_a$). The sets $P_1,\ldots,P_q$ are pairwise disjoint subsets of $Y\setminus T$, and~\eqref{eq-sum-ell} gives
\[\sigma\sum_{a=1}^q|P_a|=\sum_{x\in T\cap Y}\big(|\mathrm{Pen}(T\setminus\{x\})|-1\big)=\sigma(|Y|-k_Y),\]
so $P_1,\ldots,P_q$ partition $Y\setminus T$ and the sets $A_a(T):=C_a\sqcup P_a$ ($1\le a\le q$) partition $Y$.

\emph{Step 3: walk invariance forces $q=1$.} Let $T'=T-z+z'\in\mathcal{T}$ ($z\in T$, $z'\in P(T,z)$). For any $a$ with $z\notin C_a$, every $x\in C_a$ satisfies $x\not\equiv_T z$, so $Y_{T\setminus\{x,z\}}$ is complete bipartite; since $xz$ and $xz'$ are both edges of $Y_{T\setminus\{x,z\}}$, $z$ and $z'$ lie on the same side, giving $\mathrm{Pen}(T'\setminus\{x\})=\mathrm{Pen}(T\setminus\{x\})$ and $P(T',x)=P_a$. Since every $\equiv_{T'}$-class has size $\sigma=|C_a|$, $C_a$ remains an entire $\equiv_{T'}$-class, so $A_a(T')=A_a(T)$. If $z\in C_b\subseteq Y$, then $A_b(T')=A_b(T)$ as well by complementation.

By connectivity of $X_{S_{p-1}}$, the partition $Y=A_1\sqcup\cdots\sqcup A_q$ is independent of $T$. Every pair of pencil-mates $u,v\in Y$ lies in $A_b(T)=A_b$ for a block $T\ni u$ with $v\in P(T,u)$, so connectedness of the part $Y$ forces $q=1$.

Thus $k_Y=\sigma$ for every part $Y$ (all parts are complete), and Theorem~\ref{thm-sigma} gives $|Y|=\sigma n/b=:m$ for all parts. Exchanging points one at a time inside each part from any single block shows $\mathcal{T}=\mathcal{T}(m,k,\ell)$ with $k=\sigma$ and $k\ell=p$.
\end{proof}

Combining Theorem~\ref{thm-nomix} (when some part is complete) with Lemmas~\ref{lem-m} and~\ref{lem-pts-blocks} (when all parts are incomplete) yields the main structural dichotomy of this section.

\begin{theorem}[product-system dichotomy]\label{thm-dich}
Let $\mathfrak{X}$ be a PCC with a point structure $(\phi,I)$ with parameters $(p,d,\zeta)$ and full replacement satisfying~\eqref{eq-const}. Then either $\mathcal{T}=\mathcal{T}(m,k,\ell)$ with $k\ell=p$, or all parts are incomplete and $\motion(\mathfrak{X})\ge n/(4p^2)$.
\end{theorem}
\begin{proof}
If some part is complete, apply Theorem~\ref{thm-nomix}. Otherwise, let $1\ne g\in\Aut(\mathfrak{X})$ have point support $W\subseteq\mathcal{P}$ (non-empty by injectivity of $\phi$), and pick $x\in W\cap Y_0$, $x'=gx$ for some part $Y_0$. Any block $T\ni x$ with $T\cap W=\{x\}$ satisfies $gT=T-x+x'$, so $T\setminus\{x\}$ is counted by $m(x,x')$. Since pencil-mates lie in a single part, $m(x,x')=0$ if $x'\notin Y_0$; otherwise Lemma~\ref{lem-m} gives $m(x,x')\le(1-\frac1{2k_{Y_0}})b\le(1-\frac1{2p})b$. Thus at least $b/(2p)$ blocks through $x$ meet $W\setminus\{x\}$, and Lemma~\ref{lem-pts-blocks}(2) with $\beta=1/(2p)$ shows that $g$ moves at least $(\frac1{2p^2}-\zeta p)n\ge n/(4p^2)$ vertices (as $\zeta p\le10^{-3}/p^2$).
\end{proof}

\begin{remark}
Theorem~\ref{thm-dich} is a structural counterpart of Babai's Split-or-Johnson procedure \cite[Thms.~7.3.1--7.3.3]{Babai-GI-arxiv}, replacing the algorithmic quasipolynomial dichotomy by an exact product system or linear motion.
\end{remark}

\section{Fissions of product systems}\label{sec-fis}

After Section~\ref{sec-ps}, the only remaining configurations are PCCs on an exact product system $\mathcal{T}(m,k,\ell)$ as in Assumption~\ref{ass-fis} below (Theorem~\ref{thm-sigma} already guarantees $m\ge10^6p^6$).

\begin{assumption}[product-system setup]\label{ass-fis}
$\mathfrak{X}$ is a PCC on $\mathcal{T}=\mathcal{T}(m,k,\ell)$ ($p=k\ell\ge2$, $m\ge9p^2\ge18p\ge4k$, parts $\mathcal{P}_1,\ldots,\mathcal{P}_\ell$) forming a point structure $(\phi,I)$ with parameters $(p,d,\zeta)$ satisfying~\eqref{eq-const} (so Theorem~\ref{thm-corner} and Lemma~\ref{lem-parts} apply, while on $\mathcal{T}(m,k,\ell)$ we automatically have $\sigma=k$ and constant block-degree $b$), and $\mathfrak{M}$ is the finest common fusion of $\mathfrak{X}$ and $\mathfrak{K}=\mathfrak{J}(m,k)^{\otimes\ell}$, with adjacency algebra $\mathcal{A}(\mathfrak{M})=\mathcal{A}\cap\mathcal{A}(\mathfrak{K})$.
\end{assumption}

In \S\ref{sec-fis-harm} we show that $\mathfrak{M}$ is a primitive Cameron sandwich (Proposition~\ref{prop-E}) and recall the harmonic decomposition and finite-difference lemma on $\mathcal{T}(m,k,\ell)$. In \S\ref{sec-nc-F1} we prove unconditionally that $F_1$ is central in $\mathcal{A}$ even in the non-commutative case. If $\mathfrak{X}=\mathfrak{M}$, we are done; otherwise $\mathfrak{X}$ is a proper fission of $\mathfrak{M}$, and we show that the centered adjacency matrices of its split colors annihilate all low-degree harmonic subspaces (\S\ref{sec-fis-boundary}), forcing $\motion(\mathfrak{X})\ge n/(64p^2)$ (\S\ref{sec-fis-motion}). Unlike Sections~\ref{sec-dominant}--\ref{sec-ps}, this stage addresses a phenomenon absent in ranks~$3$ and~$4$ \cite{Babai-str-reg,kivva-rank4}, where every exception is already a Cameron scheme and neither proper fissions nor non-Schurian Cameron sandwiches occur.

\subsection{Cameron sandwiches, harmonic decomposition, and finite differences}\label{sec-fis-harm}

On the product system $\mathcal{T}(m,k,\ell)$, the classes of $\mathfrak{K}=\mathfrak{K}(m,k,\ell)=\mathfrak{J}(m,k)^{\otimes\ell}$ are indexed by intersection vectors $u\in\{0,\ldots,k\}^\ell$ with $u_s=|T\cap U\cap\mathcal{P}_s|$, the Cameron scheme $\mathfrak{C}(m,k,\ell)$ has as classes the $S_\ell$-orbits of these vectors, and the \emph{Cameron graph} $J(m,k)^{\square\ell}$ is the Cartesian product of $\ell$ copies of the Johnson graph $J(m,k)$ (where $T\sim U$ iff $|T\cap U|=p-1$). In terms of adjacency algebras, a configuration $\mathfrak{X}$ is a Cameron sandwich ($\mathfrak{K}\preceq\mathfrak{X}\preceq\mathfrak{C}(m,k,\ell)$) iff $\mathcal{A}(\mathfrak{C}(m,k,\ell))\subseteq\mathcal{A}(\mathfrak{X})\subseteq\mathcal{A}(\mathfrak{K})$.

We first verify that a fusion of $\mathfrak{K}(m,k,\ell)$ is a Cameron sandwich if and only if the intersection size $|T\cap U|$ is a function of color (equivalently, $G\in\mathcal{A}(\mathfrak{X})$).

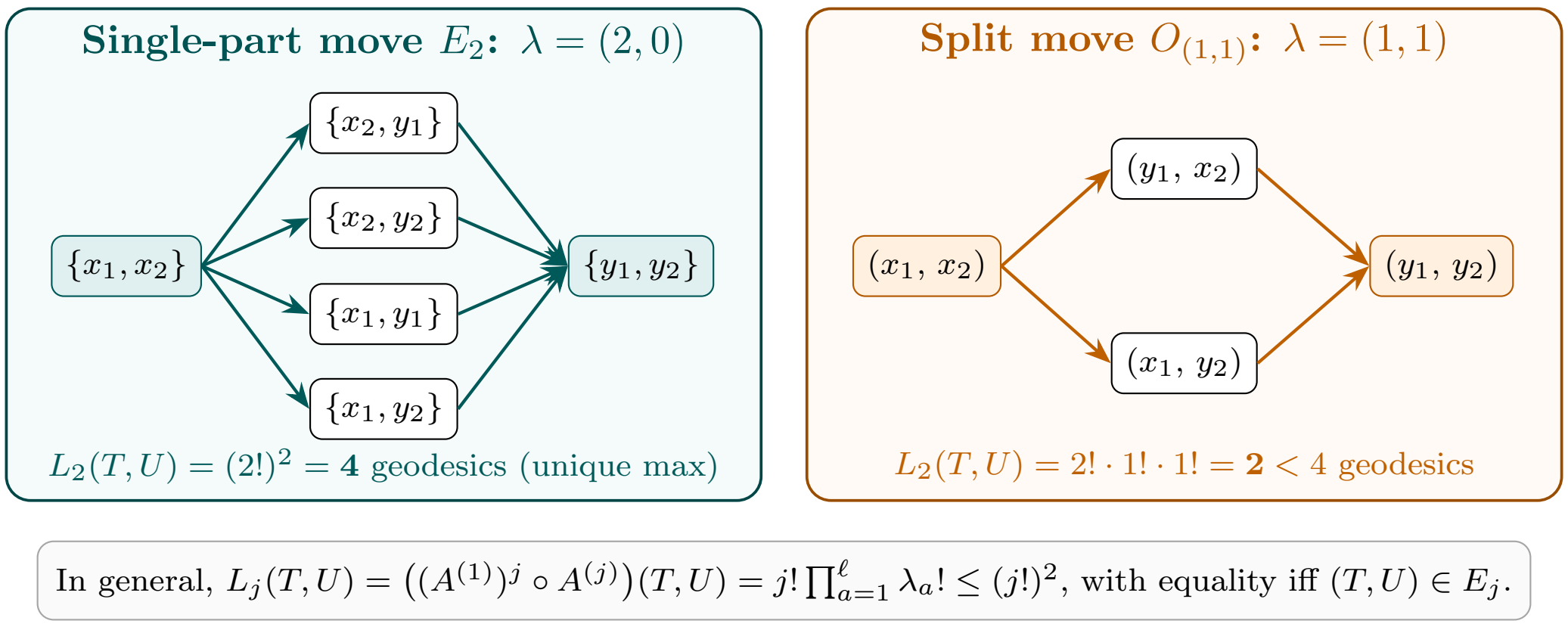
\begin{figure}[ht]
\centering
\begin{tikzpicture}[
  >=Stealth,
  font=\footnotesize,
  nodebox/.style={draw, rounded corners=3pt, inner sep=3.5pt, font=\scriptsize, fill=white},
  lbl/.style={align=center}
]
  \begin{scope}
    \draw[rounded corners=6pt, fill=teal!4, draw=teal!55!black, line width=0.7pt] (-0.4,-1.85) rectangle (6.2,2.45);
    \node[font=\footnotesize\bfseries, text=teal!65!black] at (2.9,2.15) {Single-part move $E_2$: $\lambda=(2,0)$};

    \node[nodebox, fill=teal!12, draw=teal!70!black] (t1) at (0.65, 0.2) {$\{x_1,x_2\}$};
    \node[nodebox, fill=teal!12, draw=teal!70!black] (u1) at (5.15, 0.2) {$\{y_1,y_2\}$};

    \node[nodebox] (m1) at (2.9,  1.45) {$\{x_2,y_1\}$};
    \node[nodebox] (m2) at (2.9,  0.62) {$\{x_2,y_2\}$};
    \node[nodebox] (m3) at (2.9, -0.22) {$\{x_1,y_1\}$};
    \node[nodebox] (m4) at (2.9, -1.05) {$\{x_1,y_2\}$};

    \foreach \m in {m1,m2,m3,m4} {
      \draw[->, thick, teal!70!black] (t1.east) -- (\m.west);
      \draw[->, thick, teal!70!black] (\m.east) -- (u1.west);
    }
    \node[font=\scriptsize, text=teal!70!black] at (2.9, -1.55) {$L_2(T,U)=(2!)^2=\mathbf{4}$ geodesics (unique max)};
  \end{scope}

  \begin{scope}[xshift=7.0cm]
    \draw[rounded corners=6pt, fill=orange!4, draw=orange!60!black, line width=0.7pt] (-0.4,-1.85) rectangle (6.2,2.45);
    \node[font=\footnotesize\bfseries, text=orange!70!black] at (2.9,2.15) {Split move $O_{(1,1)}$: $\lambda=(1,1)$};

    \node[nodebox, fill=orange!12, draw=orange!70!black] (t2) at (0.65, 0.2) {$(x_1,\,x_2)$};
    \node[nodebox, fill=orange!12, draw=orange!70!black] (u2) at (5.15, 0.2) {$(y_1,\,y_2)$};

    \node[nodebox] (n1) at (2.9,  1.05) {$(y_1,\,x_2)$};
    \node[nodebox] (n2) at (2.9, -0.65) {$(x_1,\,y_2)$};

    \draw[->, thick, orange!75!black] (t2.east) -- (n1.west);
    \draw[->, thick, orange!75!black] (n1.east) -- (u2.west);
    \draw[->, thick, orange!75!black] (t2.east) -- (n2.west);
    \draw[->, thick, orange!75!black] (n2.east) -- (u2.west);

    \node[font=\scriptsize, text=orange!75!black] at (2.9, -1.55) {$L_2(T,U)=2!\cdot 1!\cdot 1!=\mathbf{2} < 4$ geodesics};
  \end{scope}

  \node[draw=black!35, fill=gray!4, rounded corners=4pt, inner sep=4.5pt, font=\scriptsize] at (6.4, -2.55)
    {In general, $L_j(T,U)=\big((A^{(1)})^j\circ A^{(j)}\big)(T,U)=j!\prod_{a=1}^\ell\lambda_a!\le(j!)^2$, with equality iff $(T,U)\in E_j$.};
\end{tikzpicture}
\caption{Geodesic counts in $J(m,k)^{\square\ell}$ at distance $j=2$: moving twice in one part gives $(2!)^2=4$ geodesics (left), whereas splitting one step across two parts gives only $2$ geodesics (right). Since $u!\,v!<(u+v)!$, Schur powers isolate the single-part orbits $E_j$ in Step~1 of Proposition~\ref{prop-E}.}\label{fig-geodesics}
\end{figure}

\begin{proposition}[characterization of Cameron sandwiches]\label{prop-E}
Let $k,\ell\ge1$, $m\ge2k$, and $p=k\ell$. A fusion $\mathfrak{X}$ of $\mathfrak{K}(m,k,\ell)$ (i.e.\ $\mathcal{A}(\mathfrak{X})\subseteq\mathcal{A}(\mathfrak{K}(m,k,\ell))$) is a Cameron sandwich ($\mathfrak{K}(m,k,\ell)\preceq\mathfrak{X}\preceq\mathfrak{C}(m,k,\ell)$) if and only if $G\in\mathcal{A}(\mathfrak{X})$ (equivalently, $|T\cap U|$ is a function of $c(T,U)$).
\end{proposition}
\begin{proof}
A Cameron sandwich has $\mathcal{A}(\mathfrak{X})\subseteq\mathcal{A}(\mathfrak{K})$, and $|T\cap U|=\sum_su_s$ is constant on $S_\ell$-orbits.

Conversely, suppose $\mathcal{A}(\mathfrak{X})\subseteq\mathcal{A}(\mathfrak{K})$ and $|T\cap U|$ is a function of $c(T,U)$. Since $\mathfrak{K}$ is symmetric, $\mathfrak{X}$ is symmetric, and for each $s\in\{0,1,\ldots,p\}$ the $0$-$1$ matrix $A^{(s)}$ with $A^{(s)}(T,U)=\mathbf{1}[|T\cap U|=p-s]$ lies in $\mathcal{A}(\mathfrak{X})$. We first isolate the single-part orbits $E_j$ by counting geodesics in the Cameron graph $J(m,k)^{\square\ell}$ (where $u!\,v!<(u+v)!$ gives a unique maximum on $E_j$), and then recover every $S_\ell$-orbit by Schur-product induction on the number of active parts. For $1\le j\le k$, let $E_j$ be the $S_\ell$-orbit of intersection vectors $(k-j,k,\ldots,k)$ (pairs agreeing on $\ell-1$ parts and meeting in $k-j$ points in the remaining part).

\emph{Step 1: $A_{E_j}\in\mathcal{A}(\mathfrak{X})$ for $1\le j\le k$.} Put $L_j:=(A^{(1)})^j\circ A^{(j)}\in\mathcal{A}(\mathfrak{X})$, where $\circ$ is the Schur product. In the Cameron graph $X_{E_1}=J(m,k)^{\square\ell}$ (with adjacency matrix $A^{(1)}$), the distance between $T$ and $U$ is $\sum_{a=1}^\ell\lambda_a=p-|T\cap U|$, where $\lambda_a:=k-|T_a\cap U_a|$. For $(T,U)$ at distance $j$ (so $A^{(j)}(T,U)=1$ and $\sum_a\lambda_a=j$), a walk of length $j$ in $X_{E_1}$ from $T$ to $U$ interleaves $\ell$ independent coordinate geodesics in $\binom{j}{\lambda_1,\ldots,\lambda_\ell}$ ways, and in $J(m,k)$ there are $(\lambda_a!)^2$ geodesics of length $\lambda_a$ (independently ordering the $\lambda_a$ elements removed and added). Hence
\[L_j(T,U)=\frac{j!}{\prod_{a=1}^\ell\lambda_a!}\prod_{a=1}^\ell(\lambda_a!)^2=j!\prod_{a=1}^\ell\lambda_a!.\]
Since $u!\,v!<(u+v)!$ for all integers $u,v\ge1$, we have $L_j(T,U)\le(j!)^2$, with equality iff $\lambda$ has a single non-zero entry, i.e.\ $(T,U)\in E_j$ (non-empty as $m\ge2k\ge k+j$; see Figure~\ref{fig-geodesics}). Thus $E_j$ is the unique level set of $L_j$ of value $(j!)^2$; since $\mathcal{A}(\mathfrak{X})$ is closed under Schur products, $A_{E_j}\in\mathcal{A}(\mathfrak{X})$.

\emph{Step 2: $A_{O_\lambda}\in\mathcal{A}(\mathfrak{X})$ for every $S_\ell$-orbit $O_\lambda$.} Index $S_\ell$-orbits of intersection size $p-s$ ($1\le s\le p$) by partitions $\lambda=(\lambda_1\ge\cdots\ge\lambda_t\ge1)\vdash s$ with $\lambda_1\le k$ and $t\le\ell$, where $(T,U)\in O_\lambda$ iff the non-zero values of $k-|T_a\cap U_a|$ form the multiset $\lambda$. We induct on $t$. For $t=1$, $O_{(s)}=E_s$ is Step~1. For $t\ge2$, put
\[L_\lambda=(A_{E_{\lambda_1}}A_{E_{\lambda_2}}\cdots A_{E_{\lambda_t}})\circ A^{(s)}\in\mathcal{A}(\mathfrak{X}).\]
If $L_\lambda(T,U)>0$ with $|T\cap U|=p-s$, there is a walk $T=W_0,W_1,\ldots,W_t=U$ with $(W_{i-1},W_i)\in E_{\lambda_i}$ acting on part $a_i$. For each part $a$, $k-|T_a\cap U_a|\le\sum_{i:a_i=a}\lambda_i$; summing over $a$ gives $s\le\sum_{i=1}^t\lambda_i=s$, so equality holds for every $a$. Hence the number of parts where $T_a\ne U_a$ is $|\{a_1,\ldots,a_t\}|\le t$, with equality iff $a_1,\ldots,a_t$ are pairwise distinct, in which case $(T,U)\in O_\lambda$ and $L_\lambda(T,U)=\prod_{q\ge1}m_q(\lambda)!>0$ (where $m_q(\lambda)$ is the multiplicity of $q$ in $\lambda$). Every other non-zero entry of $L_\lambda$ lies on an orbit $O_\nu$ ($\nu\vdash s$) with fewer than $t$ parts. By induction $A_{O_\nu}\in\mathcal{A}(\mathfrak{X})$ for all such $\nu$; subtracting $\sum_{\nu:\,\mathrm{parts}(\nu)<t}(L_\lambda\circ A_{O_\nu})$ from $L_\lambda$ leaves a positive multiple of $A_{O_\lambda}$ in $\mathcal{A}(\mathfrak{X})$. Thus $\mathcal{A}(\mathfrak{C}(m,k,\ell))\subseteq\mathcal{A}(\mathfrak{X})\subseteq\mathcal{A}(\mathfrak{K}(m,k,\ell))$.
\end{proof}

\begin{corollary}[$2$-WL stabilization of the Cameron graph]\label{cor-2wl}
For every $k,\ell\ge1$ and $m\ge2k$, the coherent closure ($2$-dimensional Weisfeiler--Leman stabilization~\cite{WL68,Chen-Ponomarenko}) of the Cameron graph $J(m,k)^{\square\ell}$ is the Cameron scheme $\mathfrak{C}(m,k,\ell)$.
\end{corollary}
\begin{proof}
The coherent closure $\mathfrak{W}$ of $J(m,k)^{\square\ell}=X_{E_1}$ contains every distance-$s$ matrix $A^{(s)}$ of $J(m,k)^{\square\ell}$ (since $\dist(T,U)=p-|T\cap U|$), so $G\in\mathcal{A}(\mathfrak{W})$. Since $S_m^{(k)}\wr S_\ell\le\Aut(J(m,k)^{\square\ell})$, $\mathcal{A}(\mathfrak{W})\subseteq\mathcal{A}(\mathfrak{C}(m,k,\ell))\subseteq\mathcal{A}(\mathfrak{K}(m,k,\ell))$, and Proposition~\ref{prop-E} gives equality.
\end{proof}

\begin{remark}[Cameron sandwiches]\label{rem-sandwich}
For $k=1$, Eberhard \cite[\S2]{Eberhard-sandwich} shows that (for $m\ge3^\ell+4$) Hamming sandwiches $[m]^S$ correspond to \emph{set association schemes} $S$ on $[\ell]$ (partitions of $2^{[\ell]}$ closed under the induced fusion algebra): $[m]^S$ is primitive iff the singletons form one cell, $\Aut([m]^S)=S_m\wr\Aut(S)$, and $[m]^S$ is Schurian iff $S$ is. In his exhaustive study by Hamming dimension, every primitive Hamming sandwich with $\ell\le7$ is Schurian, while non-Schurian primitive Hamming sandwiches first arise at dimensions $\ell=8,9$ (starting at rank~$24$; \cite[\S3]{Eberhard-sandwich}). More generally, primitive fusions of $\mathfrak{J}(m,k)^{\otimes\ell}$ for sufficiently large $m$ are classified by Eberhard and Muzychuk~\cite{Eberhard-Muzychuk}; Proposition~\ref{prop-E} above assumes $G\in\mathcal{A}(\mathfrak{X})$ but holds for all $m\ge2k$ with an elementary proof.
\end{remark}

We now set up the harmonic decomposition of $\mathcal{T}(m,k,\ell)$. On a single part $\mathcal{P}_s$, let $\mathrm{Harm}_{j}(\mathcal{P}_s)$ ($0\le j\le k$) be the space of degree-$j$ harmonic functions on $\binom{\mathcal{P}_s}{k}$ (functions in the span of $\{z_A:|A|\le j\}$ orthogonal to $\{z_A:|A|<j\}$, where $z_A(U)=\mathbf{1}[A\subseteq U]$). The algebra $\mathcal{A}(\mathfrak{K})$ is spanned by the matrices $M_a$ ($a\in\{0,\ldots,k\}^\ell$) with $M_a(Q,U)=\prod_s\binom{u_s}{a_s}$ (where $u_s=|Q\cap U\cap\mathcal{P}_s|$), and its eigenspaces are $H_a=\bigotimes_s\mathrm{Harm}_{a_s}(\mathcal{P}_s)$ \cite{Delsarte,Dunkl76,Filmus-slice}. Setting
\[W_j=\operatorname{span}\{z_A:|A|\le j\}=\bigoplus_{|a|\le j}H_a,\]
for $0\le j\le p$ (with $W_{-1}=\{0\}$) let $F_j$ be the orthogonal projection onto $W_j\ominus W_{j-1}$. Since $W_1=\operatorname{im}B$, $F_1$ agrees with the projection defined in Section~\ref{sec-ps}; more generally, since $W_j$ is the image of $(Q,U)\mapsto\binom{|Q\cap U|}j\in\mathcal{A}$, we have $F_j\in\mathcal{A}\cap\mathcal{A}(\mathfrak{K})=\mathcal{A}(\mathfrak{M})$.

The harmonic filtration $(W_j)$ lets us test when an operator in $\mathcal{A}$ already belongs to $\mathcal{A}(\mathfrak{K})$. We need two elementary finite-difference tools: first, a function in $W_q$ vanishing on all blocks meeting $Q$ in fewer than $u$ points vanishes identically if $q<u$ and is a linear combination of the indicators $z_A$ ($A\subseteq Q$, $|A|=u$) if $q=u$ (Lemma~\ref{lem-diff}); second, an operator $X=F_jXF_j$ agreeing with an $\mathcal{A}(\mathfrak{K})$-matrix below intersection size $j$ must lie in $\mathcal{A}(\mathfrak{K})$ (Lemma~\ref{lem-type-inv}).

\begin{lemma}\label{lem-diff}
On $\mathcal{T}(m,k,\ell)$ with $m\ge3k$, let $Q$ be a block, $u\ge0$, and let $g\in W_q$ vanish on all blocks $U$ with $|U\cap Q|<u$.
\begin{enumerate}
\item If $q<u$, then $g=0$.
\item If $q=u$, then $g=\sum_{A\subseteq Q,\,|A|=u}c_Q(A)z_A$ for some function $c_Q$.
\end{enumerate}
\end{lemma}
\begin{proof}
A function of degree at most $q$ is annihilated by a product of $q+1$ differences $1-\tau_i$ along transpositions. Let $U_0$ be a block with $U_0\cap Q=A=\{q_1,\ldots,q_a\}$. Choose distinct points $y_i\notin Q\cup U_0$ with $y_i$ in the part of $q_i$, let $\tau_i$ be the transposition $(q_i\,y_i)$ acting on blocks, and put $\Delta=\prod_{i=1}^a(1-\tau_i)$ (where $(\tau f)(U)=f(\tau U)$). Then $(\Delta g)(U_0)=\sum_{J\subseteq[a]}(-1)^{|J|}g(\tau_JU_0)$ with $\tau_JU_0\cap Q=A\setminus\{q_i:i\in J\}$. Since $\tau_iz_S=z_{\tau_iS}$, we have $\Delta z_S=0$ unless $S$ contains exactly one of $q_i,y_i$ for every $i$, so $\Delta$ annihilates $W_q$ whenever $a>q$.

(1) Taking $U_0\in\supp(g)$ with $a=|U_0\cap Q|$ minimal gives $a\ge u>q$, and all terms with $J\ne\emptyset$ vanish, so $g(U_0)=(\Delta g)(U_0)=0$.

(2) For $a=u$, again $g(U_0)=(\Delta g)(U_0)$. Writing $g=\sum_S\gamma(S)z_S$, only transversals $S$ of $\{q_i,y_i\}_{i=1}^u$ contribute, with $(\Delta z_S)(U_0)=(-1)^{|S\setminus A|}$. Thus $g(U_0)$ depends only on $A$ (for two blocks $U_0,U_1$ meeting $Q$ in $A$, choose the same $y_i$ outside $Q\cup U_0\cup U_1$, possible since $m\ge3k$); call this value $c_Q(A)$. Then $g-\sum_{|A|=u}c_Q(A)z_A\in W_u$ vanishes on $|U\cap Q|\le u$, so it is $0$ by~(1).
\end{proof}

\begin{lemma}\label{lem-type-inv}
On $\mathcal{T}(m,k,\ell)$ with $m\ge3k$ and $1\le j\le p$, let $X$ be a real operator with $X=F_jXF_j$, and suppose there exists $P\in\mathcal{A}(\mathfrak{K})$ with rows in $W_{j-1}$ such that both $X$ and $X^T$ agree with $P$ on all pairs $(Q,U)$ with $|Q\cap U|<j$. Then $X\in\mathcal{A}(\mathfrak{K})$.
\end{lemma}
\begin{proof}
Lemma~\ref{lem-diff}(2) writes $X=P+M_c$ for a weight $c(A)$ on $j$-sets $A$. Applying $X-P$ to an alternating degree-$(j-1)$ test function $f$ annihilates $X$ and sends $M_c f$ into $W_{j-1}$, where a $j$-fold difference $\Delta$ annihilates it and isolates $c(A)-c(A-x_1+y_1)=0$.

Applying Lemma~\ref{lem-diff}(2) to the rows of $X-P$ and of $X^T-P$ gives
\[X(Q,U)=P(Q,U)+\sum_{A\subseteq Q\cap U,\,|A|=j}c_Q(A)=P(U,Q)+\sum_{A\subseteq Q\cap U,\,|A|=j}c'_U(A).\]
If $Q\cap U=A$ with $|A|=j$, then $c_Q(A)=c'_U(A)$. For any two blocks $Q,Q'\supseteq A$ there is a block $U$ with $U\cap Q=U\cap Q'=A$ (as $m\ge3k$), so $c_Q(A)=c(A)$ is independent of $Q$, and $X=P+M_c$ where $M_c(Q,U)=\sum_{A\subseteq Q\cap U,\,|A|=j}c(A)$.

We show that $c$ depends only on the part-size vector (type) of $A$. Fix a $j$-subset $A=\{x_1,\ldots,x_j\}$ of a block and $y_1\notin A$ in the part of $x_1$. Since $m\ge3k$, choose distinct points $y_2,\ldots,y_j,w_2,\ldots,w_j$ outside $A\cup\{y_1\}$ with $y_i,w_i$ in the part of $x_i$ ($2\le i\le j$), and pick a block $Q_0\supseteq A$ avoiding $\{y_1,\ldots,y_j\}$. Put
\[f:=\sum_{J\subseteq\{2,\ldots,j\}}(-1)^{|J|}z_{B_J}\in W_{j-1},\qquad B_J:=\{w_i:i\in J\}\cup\{x_i:i\in\{2,\ldots,j\}\setminus J\}\]
(so $f=z_\emptyset=\mathbf{1}\in W_0$ when $j=1$), and let $\Delta:=\prod_{i=1}^j(1-\tau_i)$ with $\tau_i=(x_i\,y_i)$. Since $X=F_jXF_j$ annihilates $W_{j-1}$ and the columns of $P$ lie in $W_{j-1}$, the function $g:=M_c f=-Pf$ lies in $W_{j-1}$, so $(\Delta g)(Q_0)=0$ as in Lemma~\ref{lem-diff}.

Expanding $g=M_c f$ gives $g(Q)=\sum_{|S|=j}c(S)\beta(S)z_S(Q)$, where
\[\beta(S):=\sum_{J\subseteq\{2,\ldots,j\}}(-1)^{|J|}|\{U\in\mathcal{T}:U\supseteq S\cup B_J\}|.\]
Only transversals $S$ of $\{x_i,y_i\}_{i=1}^j$ contribute to $(\Delta g)(Q_0)$, with $(\Delta z_S)(Q_0)=(-1)^{|S\setminus A|}$. If $y_{i_0}\in S$ for some $i_0\ge2$, then $x_{i_0},w_{i_0}\notin S$ lie in the same part, so $S\cup B_J$ and $S\cup B_{J\cup\{i_0\}}$ have the same type and cancel pairwise, giving $\beta(S)=0$. Thus only $S_1=A$ (sign $+1$) and $S_2=A-x_1+y_1$ (sign $-1$) survive, and by inclusion--exclusion
\[\beta(S_1)=\beta(S_2)=|\{U\in\mathcal{T}:U\supseteq A,\;U\cap\{w_2,\ldots,w_j\}=\emptyset\}|>0\]
(as $m\ge2k$). Therefore $0=(\Delta g)(Q_0)=\beta(S_1)(c(A)-c(A-x_1+y_1))$, so $c(A)=c(A-x_1+y_1)$. Since single-point exchanges inside parts act transitively on $j$-sets of a given type, $c$ is constant on types, hence $M_c\in\mathcal{A}(\mathfrak{K})$ and $X=P+M_c\in\mathcal{A}(\mathfrak{K})$.
\end{proof}

\subsection{Centrality of \texorpdfstring{$F_1$}{F1} in the non-commutative case}\label{sec-nc-F1}

Since $\mathfrak{M}$ is a fusion of the primitive $\mathfrak{X}$ with $G\in\mathcal{A}(\mathfrak{M})$, Proposition~\ref{prop-E} shows that $\mathfrak{M}$ is a primitive Cameron sandwich. Before analyzing proper fissions $\mathfrak{X}\ne\mathfrak{M}$, we prove unconditionally that $F_1$ is central in $\mathcal{A}$ (which is immediate when $\mathcal{A}$ is commutative; readers interested only in association schemes or commutative configurations may skip the proof of Theorem~\ref{thm-nc-F1}).

\begin{lemma}\label{lem-nc-straddle}
Under Assumption~\ref{ass-fis}, if $F_1$ is not central in $\mathcal{A}$, then there exist $j\ge2$ and $0\ne Z\in\mathcal{A}$ with $Z=F_jZF_1$. Such $Z$ is orthogonal to $\mathcal{A}(\mathfrak{K})$ in the trace form, and vanishes on every color that is a class of $\mathfrak{M}$.
\end{lemma}
\begin{proof}
Since $\sum_{j=0}^pF_j=I$ and $F_0AF_1=AF_0F_1=0$ for all $A\in\mathcal{A}$ (as $F_0=J/n$ is central), we have $AF_1=F_1AF_1+\sum_{j\ge2}F_jAF_1$ and $F_1A=F_1AF_1+\sum_{j\ge2}(F_jA^TF_1)^T$. Thus if $F_1$ is not central, some $A\in\mathcal{A}$ and $j\ge2$ give $0\ne Z:=F_jAF_1\in\mathcal{A}$ (replacing $A$ by $A^T$ if needed), and $Z=F_jZF_1$. For any $M\in\mathcal{A}(\mathfrak{K})$, which commutes with $F_1,F_j$, we have $\tr(Z^TM)=\tr(F_1Z^TF_jM)=\tr(Z^TMF_jF_1)=0$. Since $Z$ is constant on colors and $\mathcal{A}(\mathfrak{M})\subseteq\mathcal{A}(\mathfrak{K})$, $Z$ vanishes on every color whose adjacency matrix lies in $\mathcal{A}(\mathfrak{M})$.
\end{proof}

To rule out such an intertwiner $Z=F_jZF_1$, we will show that for every point $x\in\mathcal{P}$ the column $ZB\delta_x\in\operatorname{im}F_j$ vanishes on all blocks not containing $x$. The following elementary lemma shows that no non-zero harmonic function of degree $j$ can be supported on the blocks containing a single point $x$.

\begin{lemma}[star lemma]\label{lem-nc-star}
On $\mathcal{T}(m,k,\ell)$ with $m\ge2k+1$, let $x\in\mathcal{P}$ be a point, and let $j\ge0$. If $f\in\operatorname{im}F_j$ vanishes on every block not containing $x$, then $f=0$.
\end{lemma}
\begin{proof}
\emph{Case $\ell=1$.} For $j=0$, $f$ is constant and vanishes somewhere; for $j>k$, $F_j=0$. Let $1\le j\le k$. Since $\operatorname{im}F_j=W_j\ominus W_{j-1}$ and $W_j=\operatorname{span}\{z_C:|C|=j\}$, write $f=\sum_{|C|=j}\gamma(C)z_C$. On the $k$-subsets of $[m]\setminus\{x\}$, $\sum_{C\not\ni x}\gamma(C)z_C=0$. Because $j\le k$ and $j+k\le m-1$, the inclusion matrix of $j$-sets into $k$-sets of $[m]\setminus\{x\}$ has full column rank \cite{Gottlieb,Kantor72}, forcing $\gamma(C)=0$ for all $C\not\ni x$. Hence $f(Q)=\mathbf{1}[x\in Q]\,g(Q\setminus\{x\})$, where $g(R)=\sum_{C'\subseteq R,\,|C'|=j-1}\gamma(C'\cup\{x\})$ lies in $W'_{j-1}$ (degree-$\le j-1$ functions on $(k-1)$-subsets of $[m]\setminus\{x\}$). On the other hand, for every $C'\subseteq[m]\setminus\{x\}$ with $|C'|\le j-1$, $0=\langle f,z_{C'}\rangle=\sum_{R\supseteq C'}g(R)$, so $g\perp W'_{j-1}$ and hence $g=0$.

\emph{General $\ell$.} Let $x\in\mathcal{P}_s$. Expanding $f\in\operatorname{im}F_j=\bigoplus_{|a|=j}\bigotimes_t\mathrm{Harm}_{a_t}(\mathcal{P}_t)$ along an orthonormal basis of $\bigotimes_{t\ne s}\mathrm{Harm}_{a_t}(\mathcal{P}_t)$, each coefficient lies in $\mathrm{Harm}_{j-|a_{-s}|}(\mathcal{P}_s)$ and vanishes on $k$-subsets of $\mathcal{P}_s$ not containing $x$, so it vanishes by the $\ell=1$ case.
\end{proof}

\begin{theorem}\label{thm-nc-F1}
Under Assumption~\ref{ass-fis}, $F_1$ is central in $\mathcal{A}$.
\end{theorem}
\begin{proof}
An intertwiner $Z=F_jZF_1$ ($j\ge2$) maps points to blocks via $\Psi=ZB$; condition~(P3) forces $\Psi(Q,\cdot)$ to be constant ($\omega_s(Q)$) outside $Q$ on each part $\mathcal{P}_s$ (Step~1). Exact orthogonality identities express $ZZ^T$ on disjoint pairs via $\langle w(Q),w(U)\rangle$ (Step~2), a second-moment and spread bound forces $w\equiv0$ (Step~3), and Lemma~\ref{lem-nc-star} then forces $ZB=0$ (Step~4).

Suppose $F_1$ is not central. Lemma~\ref{lem-nc-straddle} gives $j\ge2$ and $0\ne Z=F_jZF_1\in\mathcal{A}$; put $\Psi=ZB$.

\emph{Step 1: constancy of $\Psi$ outside $Q$.} Since $GF_1=\nu F_1$ (Theorem~\ref{thm-corner}), we have $ZG=\nu Z$, so $Z=\nu^{-1}\Psi B^T$ (i.e.\ $\nu Z(Q,U)=\sum_{z\in U}\Psi(Q,z)$) and $\Psi\Psi^T=\nu ZZ^T$. Since $F_jB=0$ and $F_j\mathbf{1}=0$, we also have $B^TZ=0$, $B^T\Psi=0$, and $Z\mathbf{1}=0=\mathbf{1}^TZ$.

For any $x,x'\in\mathcal{P}_s\setminus Q$, among the $b$ blocks through $x$, at most $(p+1)\zeta b_{\min}$ meet $Q\cup\{x'\}$ (by~(P2)), at most $\zeta b_{\min}$ have color $\ne r-1$ from $Q$, and at most $\zeta b_{\min}$ map under $U\mapsto U-x+x'$ to a block of color $\ne r-1$ from $Q$ (by~(P3) at $x'$). Hence some block $U\ni x$ avoids $Q\cup\{x'\}$ and satisfies $c(Q,U)=c(Q,U-x+x')=r-1$, giving $0=\nu(Z(Q,U)-Z(Q,U-x+x'))=\Psi(Q,x)-\Psi(Q,x')$. Denote this common value by $\omega_s(Q)$, and put $\beta_s(Q)=\sum_{x\in Q\cap\mathcal{P}_s}\Psi(Q,x)$ and $w(Q)=(\omega_s(Q))_{s=1}^\ell\in\mathbb{R}^\ell$.

\emph{Step 2: exact identities.}
\begin{itemize}\setlength{\itemsep}{2pt}\setlength{\parskip}{0pt}
\item From $Z\mathbf{1}=0$ and $B\mathbf{1}_{\mathcal{P}_s}=k\mathbf{1}$, we get $\beta_s(Q)+(m-k)\omega_s(Q)=0$.
\item For any block $U$ disjoint from $Q$, $\nu Z(Q,U)=k\Omega(Q)$ where $\Omega(Q)=\sum_s\omega_s(Q)$. Taking $U\in N_{r-1}(Q)$ shows $\Omega=\nu z_{r-1}/k$ is constant; since $Z\perp\mathcal{A}(\mathfrak{K})$ (Lemma~\ref{lem-nc-straddle}), the sum of $Z$ over all disjoint pairs is $0$, forcing $\Omega=0$. If $\ell=1$ this already gives $w\equiv0$ and we jump to Step~4; assume $\ell\ge2$.
\item Let $\mathcal{C}_s(Q)$ be the set of blocks $U$ with $U\cap\mathcal{P}_s=Q\cap\mathcal{P}_s$ and $U$ disjoint from $Q$ in all other parts. For $U\in\mathcal{C}_s(Q)$, $\nu Z(Q,U)=\beta_s(Q)+k\sum_{t\ne s}\omega_t(Q)=-m\,\omega_s(Q)$, so $\omega_s(Q)=-\frac\nu m z_{c(Q,U)}$, where $z_i$ is the value of $Z$ on color $i$.
\item For disjoint $Q,U$, splitting points into $Q$, $U$, and the rest gives $\nu(ZZ^T)(Q,U)=(\Psi\Psi^T)(Q,U)=\sum_s\omega_s(Q)\omega_s(U)(-2(m-k)+(m-2k))=-m\langle w(Q),w(U)\rangle$.
\item Summing $0=(\mathbf{1}^T\Psi)(x)=(B^T\Psi)(x,x)+\sum_{U\not\ni x}\omega_s(U)=\sum_{U\not\ni x}\omega_s(U)$ over $x\in\mathcal{P}_s$ gives $\sum_U\omega_s(U)=0$.
\end{itemize}

\emph{Step 3: second moment and spread.} Put $\beta(Q,U)=\langle w(Q),w(U)\rangle$ and $a_Q=\|w(Q)\|^2$. Since $ZZ^T\in\mathcal{A}$, $\beta$ takes a constant value $\beta_0$ on $(r-1)$-pairs, and $\sum_U\beta(Q,U)=0$. Thus $k_{r-1}\beta_0=-\sum_{U\in\Gamma[Q]}\beta(Q,U)$, so $nk_{r-1}^2\beta_0^2\le(K+1)\sum_Q\sum_{U\in\Gamma[Q]}\beta(Q,U)^2$. Since $\beta(Q,U)^2\le a_Qa_U$ and $a^T(I+A_\Gamma)a\le(K+1)\|a\|^2$, we get $\sum_{Q,U}\beta(Q,U)^2\le2(K+1)\sum_Qa_Q^2$. On the other hand, writing $M_w$ for the matrix with rows $w(Q)$,
\[\sum_{Q,U}\beta(Q,U)^2=\|M_w^TM_w\|_F^2\ge\frac{(\tr M_w^TM_w)^2}\ell=\frac1\ell\Big(\sum_Qa_Q\Big)^2.\]

Let $a_{\max}=\max_Qa_Q=a_{Q_0}$, pick $s$ with $\omega_s(Q_0)^2\ge a_{\max}/\ell$, and pick $U_0\in\mathcal{C}_s(Q_0)$ with $i=c(Q_0,U_0)$. Since $\mathfrak{M}$ is a Cameron sandwich, every $i$-pair $(Q,U)$ lies in $\mathcal{C}_{s'}(Q)$ for some $s'$, giving $\omega_{s'}(Q)=-\frac\nu m z_i=\omega_s(Q_0)$ and hence $a_Q\ge a_{\max}/\ell$ for every $Q$. Therefore $n^2a_{\max}^2/\ell^3\le2(K+1)na_{\max}^2$, forcing $a_{\max}=0$ since $2\ell^3(K+1)<n$ by~\eqref{eq-const}.

\emph{Step 4: conclusion via the star lemma.} Thus $w\equiv0$, so $ZB\delta_x\in\operatorname{im}F_j$ vanishes on all blocks not containing $x$. By Lemma~\ref{lem-nc-star}, $ZB\delta_x=0$ for every $x$, so $ZB=0$ and hence $Z=ZF_1=0$ (as $\operatorname{im}F_1\subseteq\operatorname{im}B$), a contradiction.
\end{proof}

\subsection{The boundary level}\label{sec-fis-boundary}

If $\mathfrak{X}=\mathfrak{M}$, then $\mathfrak{X}$ is a primitive Cameron sandwich and we are done.

\begin{definition}[the boundary level]\label{def-u0}
Suppose $\mathfrak{X}\ne\mathfrak{M}$. Let $u_0\le p-1$ be the least intersection size of a class of $\mathfrak{M}$ that is a union of at least two colors of $\mathfrak{X}$, and let $\mathcal{R}$ be such a class of $\mathfrak{M}$ of intersection size $u_0$ (identified with the set of colors of $\mathfrak{X}$ contained in it). For each color $a\in\mathcal{R}$, put $w_a:=k_a/k_{\mathcal{R}}$ and $\widetilde A_a:=A_a-w_aA_{\mathcal{R}}$.
\end{definition}

Every color of intersection size below $u_0$ is a class of $\mathfrak{M}$, hence undirected. Each $\widetilde A_a$ sums to $0$ over every class of $\mathfrak{M}$, so $\widetilde A_a\perp\mathcal{A}(\mathfrak{M})$ in the trace inner product. Because colors below intersection size $u_0$ are already classes of $\mathfrak{M}$, the finite-difference lemmas of \S\ref{sec-fis-harm} force $\mathcal{A}$ to agree with $\mathcal{A}(\mathfrak{M})$ on all harmonic levels below $u_0$ and on the diagonal corner at level $u_0$; consequently, the centered split-color matrices $\widetilde A_a$ ($a\in\mathcal{R}$) are invisible at low harmonic degrees.

\begin{proposition}\label{prop-low}
Under Assumption~\ref{ass-fis} with $\mathfrak{X}\ne\mathfrak{M}$:
\begin{enumerate}
\item For $i<u_0$, $\mathcal{A}F_i\subseteq\mathcal{A}(\mathfrak{M})$, and $F_i$ is central in $\mathcal{A}$.
\item $F_{u_0}\mathcal{A}F_{u_0}\subseteq\mathcal{A}(\mathfrak{M})$.
\item For every color $a\in\mathcal{R}$, $\widetilde A_aF_i=0=F_i\widetilde A_a$ for $i<u_0$ and for $i=1$, and $F_{u_0}\widetilde A_aF_{u_0}=0$ if $u_0\ge1$.
\end{enumerate}
\end{proposition}
\begin{proof}
(1) Let $X\in\mathcal{A}F_i$. Its rows lie in $W_i\subseteq W_{u_0-1}$, and $X$ is constant on all classes of $\mathfrak{K}$ of intersection size below $u_0$ (as these lie in single colors). By M\"obius inversion on $\{0,\ldots,k\}^\ell$ there exists $P=\sum_{|a|<u_0}c_aM_a\in\mathcal{A}(\mathfrak{K})$, with rows in $W_{u_0-1}$, agreeing with $X$ on intersection sizes below $u_0$. By Lemma~\ref{lem-diff}(1), $X=P\in\mathcal{A}(\mathfrak{M})$. For any $Y\in\mathcal{A}$, both $YF_i$ and $F_iY=(Y^TF_i)^T$ lie in the commutative algebra $\mathcal{A}(\mathfrak{M})\ni F_i$, so $YF_i=F_iYF_i=F_iY$.

(2) For $u_0=0$, $F_0\mathcal{A}F_0=\mathbb{R}J\subseteq\mathcal{A}(\mathfrak{M})$; now let $j=u_0\ge1$ and $X=F_jXF_j\in\mathcal{A}$. Let $P$ be as in~(1), built from the values of $X$ on intersection sizes below $j$; since those colors are undirected, $P$ also serves for $X^T$. Since $m\ge9p^2\ge3k$, Lemma~\ref{lem-type-inv} gives $X\in\mathcal{A}\cap\mathcal{A}(\mathfrak{K})=\mathcal{A}(\mathfrak{M})$.

(3) For $i<u_0$, $X=\widetilde A_aF_i\in\mathcal{A}(\mathfrak{M})$ by~(1), so $\|X\|_F^2=\langle\widetilde A_a,X\rangle=0$. If $u_0\ge1$, $X=F_{u_0}\widetilde A_aF_{u_0}\in\mathcal{A}(\mathfrak{M})$ by~(2), and again $\|X\|_F^2=\langle\widetilde A_a,X\rangle=0$. By Theorem~\ref{thm-nc-F1}, $F_1$ is central in $\mathcal{A}$, so $\widetilde A_aF_1=F_1\widetilde A_aF_1=\theta(\widetilde A_a)F_1$ by Theorem~\ref{thm-corner}(2), and $\theta(\widetilde A_a)\tr F_1=\langle F_1,\widetilde A_a\rangle=0$. Taking transposes (using $\widetilde A_a^T=\widetilde A_{a^*}$ with $a^*\in\mathcal{R}$) gives the left-multiplication identities.
\end{proof}

Centrality of $F_1$ also yields an exact formula for the number of $i$-neighbors of a block $T$ containing any point $y$, which we will use both to pick share-$(p-1)$ pairs avoiding an automorphism's support and to count distinguishing blocks in \S\ref{sec-fis-motion}.

\begin{lemma}\label{lem-comm}
Under Assumption~\ref{ass-fis}, $A_iF_1=\theta_iF_1$ with $\theta_{i^*}=\theta_i<k_i$ for every color $i\ne0$, and the number $N_i(T,y)$ of blocks $U\ni y$ with $c(T,U)=i$ satisfies
\begin{equation}\label{eq-Nc}
N_i(T,y)=(k_i-\theta_i)\frac bn+\theta_i\mathbf{1}[y\in T]\qquad\text{for all }T,y.
\end{equation}
In particular, $N_i(T,y)\ge1$ for all $y\notin T$.
\end{lemma}
\begin{proof}
By Theorem~\ref{thm-nc-F1}, $F_1$ is central in $\mathcal{A}$, so $A_iF_1=F_1A_iF_1=\theta_iF_1$ and $\theta_{i^*}F_1=(F_1A_iF_1)^T=\theta_iF_1$. Thus $\theta_i=\theta(H)$ for $H=\frac12(A_i+A_{i^*})$, a Rayleigh quotient of $H$ on $\operatorname{im}F_1\perp\mathbf{1}$; since $X_{i,i^*}$ is connected, $\theta_i<k_i$. Applying $A_i$ to $Be_y=\frac bn\mathbf{1}+g$ ($g\in\operatorname{im}F_1$, as in Lemma~\ref{lem-seen}) yields~\eqref{eq-Nc}.
\end{proof}

\subsection{Harmonic invisibility and fission motion}\label{sec-fis-motion}

To show that any non-trivial automorphism $g$ of a proper fission $\mathfrak{X}\ne\mathfrak{M}$ has large point support $W$, we look for a pair $(T_0,gT_0)$ of intersection size $p-1$ along which the centered matrices $\widetilde A_a$ ($a\in\mathcal{R}$) have small correlation, so that many $\mathcal{R}$-neighbors distinguish $T_0$ from $gT_0$ and must therefore intersect $W$. We first verify that every color $i\in S_{p-1}$ occurs equally often for all ordered pairs $(x,y)$ of distinct points in a part (Lemma~\ref{lem-dir}), and then convert the harmonic invisibility of Proposition~\ref{prop-low}(3) into an upper bound on the average correlation $\psi_i$ along colors $i\in S_{p-1}$ (Lemma~\ref{lem-fg}).

We now assume $\mathfrak{X}\ne\mathfrak{M}$ and put $s=p-u_0\ge1$ and $\Phi=k_{\mathcal{R}}\sum_aw_a(1-w_a)>0$, the sum over the colors $a\in\mathcal{R}$. Recall $S_{p-1}$ is the set of share-$(p-1)$ colors, with $k_{p-1}:=k_{S_{p-1}}$ and $A_{p-1}:=A_{S_{p-1}}$. For $x\ne y$ and $i\in S_{p-1}$, let $m_i(x,y)$ be the number of $(p-1)$-subsets $A$ with $c(A\cup\{x\},A\cup\{y\})=i$, and put $w'_i:=k_i/k_{p-1}$.

\begin{lemma}\label{lem-dir}
Under Assumption~\ref{ass-fis}, for every $i\in S_{p-1}$:
\begin{enumerate}
\item for any block $W$ and $y\in W$, the number of $i$-neighbors of $W$ not containing $y$ is $k_i/p$;
\item $m_i(x,y)=w'_im(x,y)$ for all $x\ne y$ in the same part;
\item $w'_i\ge1/k$.
\end{enumerate}
\end{lemma}
\begin{proof}
(1) By~\eqref{eq-Nc}, the number of $i$-neighbors of $W$ containing $y\in W$ is independent of $W$ and $y$; every $i$-neighbor omits exactly one of the $p$ points of $W$.

(2) Let $Q_i=B^TA_iB$ and $x\ne y$. A pair $(T,U)$ of color $i$ with $x\in T$, $y\in U$ either has $x\notin U$, $y\notin T$ (contributing $m_i(x,y)$), or has some block $W\in\{T,U\}$ containing $\{x,y\}$. By~(1), each block $W\supseteq\{x,y\}$ contributes $k_i$ pairs of the second kind ($k_i/p$ with $U=W, y\notin T$; $k_i/p$ with $T=W, x\notin U$; and $k_i-2k_i/p$ with both containing $\{x,y\}$). Hence $Q_i(x,y)=m_i(x,y)+k_iC(x,y)$. For any $\varphi$ with zero sum on each part, Theorem~\ref{thm-corner}(3) gives $B\varphi\in\operatorname{im}F_1$ and $C\varphi=\nu\varphi$, so $Q_i\varphi=\theta_i\nu\varphi=Q_i^T\varphi$. Thus $Q_i-\theta_i\nu I$ is constant on each part-block, so $m_i(x,y)=:m_i$ is constant on pairs in a part. By~(1), $(m-1)m_i=bk_i/p$, so $m_i$ is proportional to $k_i$.

(3) Every $i$-neighbor of $T$ has one point outside $T$, so $k_i=\sum_{y\notin T}N_i(T,y)\ge|\mathcal{P}|-p=\ell(m-k)$ by Lemma~\ref{lem-comm}, while $k_{p-1}=p(m-k)$.
\end{proof}

\begin{lemma}\label{lem-fg}
Under Assumption~\ref{ass-fis} with $\mathfrak{X}\ne\mathfrak{M}$, for the colors $a\in\mathcal{R}$:
\begin{enumerate}
\item Put $\eta_{ij}=\sum_a\|F_i\widetilde A_aF_j\|_F^2$. Then $\eta_{ij}=\eta_{ji}$, and $\eta_{ij}=0$ unless $i+j\ge2u_0+1$.
\item $\theta_a=w_a\theta_{\mathcal{R}}$, and $N_a(T,z)=w_aN_{\mathcal{R}}(T,z)$ for all blocks $T$ and points $z$.
\item $N_{\mathcal{R}}(T,z)=u_0k_{\mathcal{R}}/p$ for $z\in T$, and $N_{\mathcal{R}}(T,z)=n_{\mathcal{R}}:=sk_{\mathcal{R}}/(|\mathcal{P}|-p)$ for $z\notin T$.
\item $\psi_i:=\sum_a(\widetilde A_a\widetilde A_a^T)(T_0,T_1)$ depends only on $i=c(T_0,T_1)$, and $\sum_{i\in S_{p-1}}w'_i\psi_i\le\frac{s-1/2}p\Phi$.
\end{enumerate}
\end{lemma}
\begin{proof}
(1) Since $\widetilde A_a^T=\widetilde A_{a^*}$ and ${}^*$ permutes the colors in $\mathcal{R}$, we have $\eta_{ij}=\eta_{ji}$. By Proposition~\ref{prop-low}(3), $\eta_{ij}=0$ if $\min(i,j)<u_0$ and $\eta_{u_0u_0}=0$ if $u_0\ge1$; also $\eta_{0j}=\eta_{j0}=0$ since $\widetilde A_a\mathbf{1}=0=\mathbf{1}^T\widetilde A_a$. Thus every non-zero $\eta_{ij}$ has $i,j\ge\max(u_0,1)$ and $(i,j)\ne(u_0,u_0)$, whence $i+j\ge2u_0+1$.

(2) $\widetilde A_aF_1=0$ gives $A_aF_1=w_aA_{\mathcal{R}}F_1$; apply~\eqref{eq-Nc} and $k_a=w_ak_{\mathcal{R}}$.

(3) By~\eqref{eq-Nc}, $N_{\mathcal{R}}(T,\cdot)$ is constant on $T$ and off $T$; every $\mathcal{R}$-neighbor of $T$ meets it in $u_0$ points and has $s$ points outside it.

(4) The matrix $R:=\sum_a\widetilde A_a\widetilde A_a^T$ lies in $\mathcal{A}$, so $\psi_i$ is its value on color $i$, $\sum_{i\in S_{p-1}}w'_i\psi_i=\tr(A_{p-1}R)/(nk_{p-1})$, and
\[R(T,T)=\sum_a\big(k_a(1-w_a)^2+(k_{\mathcal{R}}-k_a)w_a^2\big)=\Phi,\]
giving $\sum_{i,j}\eta_{ij}=\tr R=n\Phi$. On $H_v$ ($v\in\{0,\ldots,k\}^\ell$), $A_{p-1}$ is the adjacency matrix of the Cartesian product $J(m,k)^{\square\ell}$, so it acts by the sum of Johnson eigenvalues $\sum_{t=1}^\ell[(k-v_t)(m-k-v_t)-v_t]\le(m-k)(p-|v|)$ \cite{Delsarte,BCN}, and $k_{p-1}=p(m-k)$, so $F_iA_{p-1}F_i\preceq k_{p-1}(1-\frac ip)F_i$. Since $A_{p-1}\in\mathcal{A}(\mathfrak{K})$ commutes with all $F_i$, setting $X^{(a)}_{ij}=F_i\widetilde A_aF_j$ and using $\eta_{ij}=\eta_{ji}$ yields
\[\tr(A_{p-1}R)=\sum_{a,i,j}\tr\big((X^{(a)}_{ij})^TA_{p-1}X^{(a)}_{ij}\big)\le k_{p-1}\sum_{i,j}\Big(1-\frac ip\Big)\eta_{ij}=k_{p-1}\sum_{i,j}\Big(1-\frac{i+j}{2p}\Big)\eta_{ij}.\]
By~(1), only terms with $i+j\ge2u_0+1$ survive, so $\tr(A_{p-1}R)\le k_{p-1}\big(1-\frac{2u_0+1}{2p}\big)n\Phi=k_{p-1}\frac{s-1/2}p\,n\Phi$.
\end{proof}

With the uniform directional counts of Lemma~\ref{lem-dir} and the decorrelation bound of Lemma~\ref{lem-fg}(4) in hand, we can now prove the fission theorem.

\begin{figure}[ht]
\centering
\begin{tikzpicture}[
  >=Stealth,
  font=\footnotesize,
  scale=0.92, transform shape,
  lbl/.style={align=center}
]
  \draw[rounded corners=5pt, fill=teal!7, draw=teal!65!black, line width=0.8pt] (-2.1, 2.35) rectangle (2.1, 3.25);
  \node[lbl, text=teal!70!black] at (0, 2.8) {\textbf{$A$} ($|A|=p-1$)\\{\scriptsize $A\cap W=\emptyset\implies gA=A$}};

  \node[draw=blue!70!black, fill=blue!8, rounded corners=5pt, inner sep=5pt, lbl] (T0) at (-3.85, 1.25) {\textbf{$T_0 = A\cup\{w_0\}$}};
  \node[draw=blue!70!black, fill=blue!8, rounded corners=5pt, inner sep=5pt, lbl] (T1) at ( 3.85, 1.25) {\textbf{$T_1 = A\cup\{w_1\} = gT_0$}};

  \draw[->, thick, blue!70!black] (T0.east) -- (T1.west)
    node[midway, above=2pt, font=\scriptsize, text=blue!70!black] {$g$ ($w_0\mapsto w_1$, $i_0\in S_{p-1}$)};

  \node[draw=orange!75!black, fill=orange!10, rounded corners=5pt, inner sep=6pt, lbl] (U) at (0, -1.15)
    {\textbf{Distinguishing block $U\in\mathcal{D}\subseteq\mathcal{R}(T_0)\cap\mathcal{R}(T_1)$}\\{\scriptsize avoids $\{w_0,w_1\}$,\quad $c(T_0,U)\ne c(T_1,U)$}};

  \draw[thick, red!75!black] (T0.south) -- (U.north west) node[midway, below left, font=\scriptsize, text=red!75!black] {color $a$};
  \draw[thick, purple!75!black] (T1.south) -- (U.north east) node[midway, below right, font=\scriptsize, text=purple!75!black] {color $b\ne a$};

  \draw[rounded corners=5pt, fill=red!4, draw=red!55!black, line width=0.7pt] (6.15, -1.65) rectangle (10.95, 1.85);
  \node[lbl, font=\scriptsize, text width=4.3cm] at (8.55, 0.1)
    {\textbf{Why $U$ must hit $W\setminus\{w_0,w_1\}$:}\\[5pt]
     If $U\cap W=\emptyset$, then $gU=U$, so\\[3pt]
     $c(T_1,U)=c(gT_0,gU)=c(T_0,U)$,\\[3pt]
     contradicting $a\ne b$.\\[6pt]
     Double-counting $|\mathcal{D}|$ against $|W|$ then forces $|W|\ge\Omega(m/p^2)$ and $\motion(\mathfrak{X})\ge n/(64p^2)$.};
\end{tikzpicture}
\caption{Linear motion of a proper fission (Theorem~\ref{thm-fis}): picking a $W$-avoiding $(p-1)$-subset $A$ yields an $S_{p-1}$-pair $T_0=A\cup\{w_0\}$, $T_1=A\cup\{w_1\}=gT_0$. Harmonic invisibility guarantees many distinguishing blocks $U\in\mathcal{D}$ with $c(T_0,U)\ne c(T_1,U)$, each of which must meet $W\setminus\{w_0,w_1\}$.}\label{fig-fission-motion}
\end{figure}
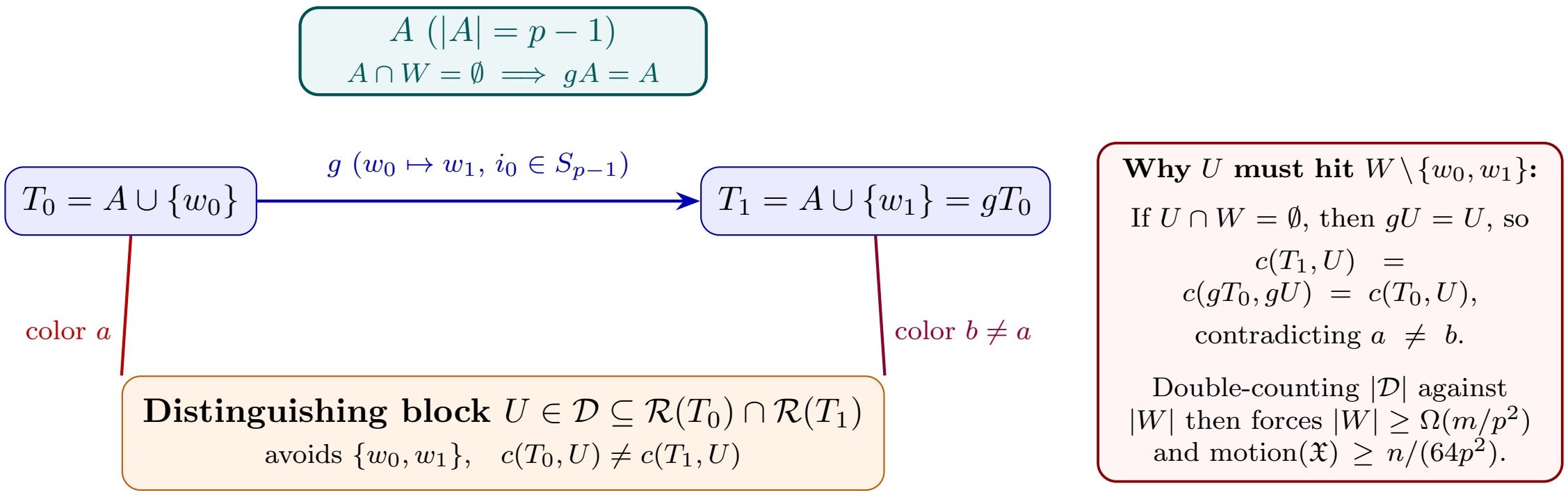

\begin{theorem}[fission theorem]\label{thm-fis}
Let $\mathfrak{X}$ be a PCC on $\mathcal{T}(m,k,\ell)$ ($p=k\ell\ge2$, $m\ge9p^2$) forming a point structure $(\phi,I)$ with parameters $(p,d,\zeta)$ satisfying~\eqref{eq-const}. Then either $\mathfrak{X}$ is a primitive Cameron sandwich, or $\motion(\mathfrak{X})\ge n/(64p^2)$.
\end{theorem}
\begin{proof}
If $\mathfrak{X}=\mathfrak{M}$, then $\mathfrak{X}$ is a primitive Cameron sandwich by Proposition~\ref{prop-E}. Suppose $\mathfrak{X}\ne\mathfrak{M}$.

Let $1\ne g\in\Aut(\mathfrak{X})$ have point support $W\subseteq\mathcal{P}$, and put $w_*=(|\mathcal{P}|-p)/(16p^2)$. We show $|W|\ge w_*$. Since $w_*\le m$, we may assume $g$ preserves each part. Pick $w_0\in W$ and $w_1=gw_0$ in $\mathcal{P}_1$, and suppose $|W|<w_*$.

\emph{Step 1: choice of an $S_{p-1}$-pair.} By Lemma~\ref{lem-fg}(4), some color $i_0\in S_{p-1}$ has $\psi_{i_0}\le\frac{s-1/2}p\Phi$. By Lemma~\ref{lem-dir}, at least $m(w_0,w_1)/k$ $(p-1)$-subsets $A$ give color $i_0$ in the direction $(w_0,w_1)$. Every such $A$ avoids $\{w_0,w_1\}$, and any $A$ meeting $W$ in $w$ yields a block $A\cup\{w_0\}\supseteq\{w,w_0\}$, so at most $\sum_{w\in W\setminus\{w_0,w_1\}}C(w,w_0)$ of them meet $W$. Since $C(w,w_0)\le2k\,m(w_0,w_1)/m$ and $w_*\le m/(16pk)$, some $A$ avoids $W$. Put $T_0=A\cup\{w_0\}$ and $T_1=A\cup\{w_1\}=gT_0$.

\emph{Step 2: counting distinguishing blocks.} Let $\mathcal{C}$ be the set of blocks $U\in\mathcal{R}(T_0)$ avoiding $w_0,w_1$; each such $U$ has the same intersection vector with $T_0$ and $T_1$, so $U\in\mathcal{R}(T_1)$. Put $\mathcal{D}=\{U\in\mathcal{C}:c(T_0,U)\ne c(T_1,U)\}$. For $U\in\mathcal{C}$ and $j\in\{0,1\}$, $\widetilde A_a(T_j,U)=\mathbf{1}[c(T_j,U)=a]-w_a$, so
\[\sum_a\widetilde A_a(T_0,U)\widetilde A_a(T_1,U)=\tfrac12\Big[\sum_a\widetilde A_a(T_0,U)^2+\sum_a\widetilde A_a(T_1,U)^2\Big]-\mathbf{1}[U\in\mathcal{D}].\]
Since $\sum_{U\in\mathcal{R}(T)}\sum_a\widetilde A_a(T,U)^2=\Phi$ and the part of this sum over blocks $U\ni z$ equals $\Phi N_{\mathcal{R}}(T,z)/k_{\mathcal{R}}$ by Lemma~\ref{lem-fg}(2), removing $U\ni w_0$ and $U\ni w_1$ via Lemma~\ref{lem-fg}(3) gives
\[\sum_{U\in\mathcal{C}}\sum_a\widetilde A_a(T_0,U)^2\ge\Phi\Big(1-\frac{u_0}p-\frac{n_{\mathcal{R}}}{k_{\mathcal{R}}}\Big)=\Phi\Big(\frac sp-\frac{n_{\mathcal{R}}}{k_{\mathcal{R}}}\Big),\]
and the same bound for $T_1$. Every block $U\in(\mathcal{R}(T_0)\cap\mathcal{R}(T_1))\setminus\mathcal{C}$ contains both $w_0$ and $w_1$ (since $|U\cap T_0|=|U\cap T_1|=u_0$); by $2|xy|\le x^2+y^2$, the sum over such $U$ is at most $\Phi n_{\mathcal{R}}/k_{\mathcal{R}}$ in absolute value. Summing the identity over $\mathcal{C}$ therefore yields
\[|\mathcal{D}|\ge\Phi\Big(\frac sp-\frac{2n_{\mathcal{R}}}{k_{\mathcal{R}}}\Big)-\psi_{i_0}\ge\Phi\Big(\frac1{2p}-\frac{2s}{|\mathcal{P}|-p}\Big)\ge\frac\Phi{4p},\]
using $m\ge9p^2$.

\emph{Step 3: lower bound on $|W|$ and motion.} Every $U\in\mathcal{D}$ must meet $W\setminus\{w_0,w_1\}$ (else $gU=U$ and $c(T_1,U)=c(gT_0,gU)=c(T_0,U)$; see Figure~\ref{fig-fission-motion}), at some point outside $T_0\cup T_1$. Let $a_{\max}$ maximize $w_a$ over $a\in\mathcal{R}$; for each $U\in\mathcal{D}$, at least one of $c(T_0,U),c(T_1,U)$ differs from $a_{\max}$. By Lemma~\ref{lem-fg}(2)--(3), $|\mathcal{D}|\le2|W|\,n_{\mathcal{R}}\sum_{a\ne a_{\max}}w_a$. Since $w_a\le\frac12$ for $a\ne a_{\max}$ (as $\sum_a w_a=1$), we have $\Phi\ge\frac12k_{\mathcal{R}}\sum_{a\ne a_{\max}}w_a>0$, forcing $|W|\ge k_{\mathcal{R}}/(16pn_{\mathcal{R}})=(|\mathcal{P}|-p)/(16ps)\ge w_*$, a contradiction.

Thus $|W|\ge w_*$, so some part $Y$ satisfies $|W\cap Y|\ge(m-k)/(16p^2)\ge m/(32p^2)$, and Lemma~\ref{lem-pts-blocks}(1) with $\gamma=\frac1{32p^2}$ gives that $g$ moves at least $(\frac1{32p^2}-\zeta p)n\ge n/(64p^2)$ vertices.
\end{proof}

\section{Uniform motion across all ranks and diameters}\label{sec-uniform-tools}

Sections~\ref{sec-dominant}--\ref{sec-fis} already complete the proof of Theorem~\ref{thm-main} whenever every non-diagonal symmetrized constituent has undirected diameter at most $d$. To remove all rank and diameter assumptions in Theorem~\ref{thm-uniform}, we must overcome two dual obstacles: (i) when no color is dominant, Lemma~\ref{lem-cc-dominant} degrades as $1/d$, so we need a diameter-free lower bound on $D_{\min}(\mathfrak{X})$; and (ii) when color $r-1$ is dominant ($k_{r-1}\ge(1-\varepsilon)n$), we need an upper bound on $\operatorname{diam}(X_{i,i^*})$ purely in terms of $n$ and $\varepsilon$. In \S\ref{sec-unif-engines} we build three elementary, rank- and diameter-free global tools---a distinguishing-from-multiplicity bound, a ball-covering lemma, and a global color isoperimetric inequality---and in \S\ref{sec-unif-dual} we apply the same ball-covering lemma to resolve both regimes.

\subsection{Three diameter-free tools}\label{sec-unif-engines}

Throughout this section, $\mathfrak{X}=(V,c)$ is a PCC of arbitrary rank $r\ge3$ on $n$ vertices with $\alpha:=D_{\min}(\mathfrak{X})/n$. First, we need a diameter-free bound on the second singular value $\sigma_2(A_{\mathcal{I}})$ of any union of color classes in terms of $\alpha$. Because every non-trivial projection $E\in\mathcal{A}_\mathbb{C}$ embeds $V$ injectively into $\operatorname{im}E$, Cauchy--Schwarz forces $\operatorname{rank}E\ge 1/\alpha$, which immediately controls $\sigma_2(A_{\mathcal{I}})$.

\begin{proposition}[distinguishing-from-multiplicity bound]\label{prop-mult-motion}
Let $\mathfrak{X}$ be a PCC on $n$ vertices with $\alpha:=D_{\min}(\mathfrak{X})/n$.
\begin{enumerate}
\item For every non-zero orthogonal projection $E\in\mathcal{A}_\mathbb{C}$ with $E\ne\frac1n J$,
\[\motion(\mathfrak{X})\ge D_{\min}(\mathfrak{X})\ge\frac n{\operatorname{rank}E}.\]
\item For every color subset $\mathcal{I}\subseteq\{0,\ldots,r-1\}$,
\[\sigma_2(A_{\mathcal{I}}):=\|A_{\mathcal{I}}|_{\mathbf{1}^\perp}\|_{\mathrm{op}}\le\sqrt{\alpha\,k_{\mathcal{I}}(n-k_{\mathcal{I}})}.\]
\end{enumerate}
\end{proposition}
\begin{proof}
(1) Put $m:=\operatorname{rank}E$, and write $\delta_x\in\mathbb{C}^V$ for the standard basis vector at $x$. Since $E\in\mathcal{A}_\mathbb{C}$ and $\mathfrak{X}$ is homogeneous, $E_{xx}=\frac{\tr E}n=\frac mn$ for all $x\in V$. Define $u\sim_E v\iff E\delta_u=E\delta_v$. Because $\|E(\delta_u-\delta_v)\|_2^2=2(\frac mn-\operatorname{Re}E_{uv})$ depends only on $c(u,v)$, $\sim_E$ is a coherent equivalence relation; it is not universal (else $E\in\{0,\frac1n J\}$), so by primitivity it is equality. Fix any color $i\ne0$ and a pair $(u,v)\in R_i$, and put $f:=E(\delta_u-\delta_v)\in\mathbb{C}^V$; then $f\ne0$. Since $Ef=f$ and $E^*=E=E^2$, Cauchy--Schwarz gives 
\[|f(w)|^2=|\langle E\delta_w,f\rangle|^2\le E_{ww}\|f\|_2^2=\frac mn\|f\|_2^2\] for all $w\in V$; summing over $w\in\supp(f)$ yields $|\supp(f)|\ge n/m$. Finally, $f(w)=E_{wu}-E_{wv}=0$ whenever $c(w,u)=c(w,v)$, so $D(i)\ge|\supp(f)|\ge n/m$.

(2) If $k_{\mathcal{I}}\in\{0,n\}$ or $\sigma_2(A_{\mathcal{I}})=0$, the bound is trivial. Otherwise $\sigma_2(A_{\mathcal{I}})^2>0$ is the largest eigenvalue of $A_{\mathcal{I}}^*A_{\mathcal{I}}\in\mathcal{A}_\mathbb{C}$ on $\mathbf{1}^\perp$, and its spectral projection $E$ on $\mathbf{1}^\perp$ is a non-zero orthogonal projection in $\mathcal{A}_\mathbb{C}$ orthogonal to $J$. By~(1), $\operatorname{rank}E\ge1/\alpha$. Taking traces in $A_{\mathcal{I}}^*A_{\mathcal{I}}\succeq k_{\mathcal{I}}^2(\frac1n J)+\sigma_2(A_{\mathcal{I}})^2E$ gives
\[k_{\mathcal{I}}^2+\frac1\alpha\,\sigma_2(A_{\mathcal{I}})^2\le k_{\mathcal{I}}^2+(\operatorname{rank}E)\,\sigma_2(A_{\mathcal{I}})^2\le\tr(A_{\mathcal{I}}^*A_{\mathcal{I}})=nk_{\mathcal{I}},\]
and rearranging yields $\sigma_2(A_{\mathcal{I}})\le\sqrt{\alpha\,k_{\mathcal{I}}(n-k_{\mathcal{I}})}$.
\end{proof}

\begin{remark}
Injectivity of the spherical representation $v\mapsto E\delta_v$ in a primitive association scheme is classical (see e.g.\ \cite[\S2.3]{BCN}); the new content of Proposition~\ref{prop-mult-motion}(1) is the support bound $|\supp(f)|\ge n/\operatorname{rank}E$ without group assumptions. In the Schurian case, it follows from the $G$-set uncertainty principle of Goldstein--Guralnick--Isaacs~\cite{GGI} and Donoho--Stark~\cite{Donoho-Stark}.
\end{remark}

Second, we isolate a purely graph-theoretic volume-doubling lemma: in any graph whose $t$-balls have uniform size $b_t$, a single large relative volume jump $b_{T_0+s}/b_{T_0}\ge\Lambda$ forces exponential growth across dyadic scales, bounding $(T_0+s)/s$ by a power of $n$.

\begin{lemma}[ball covering]\label{lem-ball-cover}
Let $Y$ be a connected undirected graph on $n$ vertices in which every closed $t$-ball $B_t(x):=\{u\in V:\dist_Y(x,u)\le t\}$ has size $b_t$ independent of $x$.
\begin{enumerate}
\item For all integers $1\le u\le T_0$ and $s\ge0$,
\[\frac{b_{T_0+s}}{b_{T_0}}\le\frac{b_{2u+s}}{b_u}.\]
\item Consequently, if $1\le s\le T_0$ and $b_{T_0+s}/b_{T_0}\ge\Lambda>1$, then
\[\frac{T_0+s}s<2\,n^{\ln2/\ln\Lambda}.\]
\end{enumerate}
\end{lemma}
\begin{proof}
(1) Fix $x\in V$ and count pairs $(w,z)\in B_{T_0}(x)\times B_{T_0+s}(x)$ with $\dist_Y(w,z)\le2u+s$. Each $w\in B_{T_0}(x)$ has at most $|B_{2u+s}(w)|=b_{2u+s}$ partners $z$. Conversely, for each $z\in B_{T_0+s}(x)$, pick $w_0\in B_{T_0-u}(x)$ on a shortest $Y$-path from $x$ to $z$ with $\dist_Y(w_0,z)\le u+s$ (taking $w_0=z$ if $\dist_Y(x,z)\le T_0-u$, and the vertex at distance $T_0-u$ from $x$ otherwise); then $B_u(w_0)\subseteq B_{T_0}(x)$ supplies at least $b_u$ partners $w$ with $\dist_Y(w,z)\le2u+s$. Hence $b_{T_0+s}b_u\le b_{T_0}b_{2u+s}$.

(2) Put $J:=\lfloor\log_2(\frac{T_0+s}s)\rfloor\ge1$ and $u_j:=(2^{j+1}-1)s$ for $j\ge0$, so $u_0=s$ and $u_{j+1}=2u_j+s$. For every $0\le j\le J-1$ we have $1\le u_j\le(2^J-1)s\le T_0$, so~(1) gives $b_{u_{j+1}}\ge\Lambda b_{u_j}$. Multiplying over $0\le j\le J-1$ yields $n\ge b_{u_J}\ge\Lambda^J b_s>\Lambda^J$ (as $b_s\ge2$ by connectivity). Thus $J<\frac{\ln n}{\ln\Lambda}$, and $\log_2(\frac{T_0+s}s)<J+1<\frac{\ln n}{\ln\Lambda}+1$ gives the claim.
\end{proof}

\begin{remark}
Lemma~\ref{lem-ball-cover} is a graph-theoretic analogue of the Ruzsa covering lemma \cite[\S2.4]{Tao-Vu} and standard volume-doubling arguments in vertex-transitive graphs: a single large relative volume jump at radius $T_0$ forces exponential growth across dyadic scales, bounding $(T_0+s)/s$ by a power of $n$.
\end{remark}

Next, we combine Proposition~\ref{prop-mult-motion}(2) with a double count on a minimal-distinguishing constituent $Y=X_{i_0,i_0^*}$ to obtain a global isoperimetric inequality for unions of color neighborhoods; in particular, this bounds the number of radii where the ball density $\beta_t=b_t/n$ stays bounded away from $0$ and $1$.

For a PCC $\mathfrak{X}$ on $n$ vertices with $\alpha:=D_{\min}(\mathfrak{X})/n\le\frac12$, pick $i_0\ne0$ with $D(i_0)=\alpha n$, and put $Y:=X_{i_0,i_0^*}$ (of degree $k_Y:=k_{i_0,i_0^*}\in\{k_{i_0},2k_{i_0}\}$ and undirected diameter $L\ge1$). For $t\ge0$ set $b_t:=|B_t(x)|$ (in $Y$), $\beta_t:=b_t/n$, and $t_0:=\min\{t\ge0:b_t\ge2\alpha n\}$. For non-empty $U\subseteq V$, let $\Phi_Y(U):=e_Y(U,V\setminus U)/(k_Y|U|)$, where $e_Y(U,V\setminus U)$ counts ordered $Y$-edges from $U$ to $V\setminus U$.

\begin{lemma}[color isoperimetry]\label{lem-color-isop}
In the setup above, $1\le t_0\le L$, and:
\begin{enumerate}\setlength{\itemsep}{2pt}\setlength{\parskip}{0pt}
\item For every $\mathcal{I}\subseteq\{0,\ldots,r-1\}$ with $k_{\mathcal{I}}=\beta n\in(0,n)$,
\[\Phi_Y(N_{\mathcal{I}}(x))>\frac{1-\beta}{4t_0}.\]
\item The ball-growth profile satisfies
\[\sum_{t=0}^{L-1}\beta_t(1-\beta_t)<4\alpha t_0.\]
Moreover, if $k_i\le(1-\varepsilon)n$ for every color $i$, then $t_0>\frac\varepsilon{4\alpha}$.
\end{enumerate}
\end{lemma}
\begin{proof}
Idea: double counting relates boundary conductance to the single-step change $|N_{\mathcal{I}}(x)\setminus N_{\mathcal{I}}(x')|$. Small conductance $\phi$ keeps $N_{\mathcal{I}^*}(y)$ close to $N_{\mathcal{I}^*}(x)$ on the ball $B_t(x)$ for $t\approx\frac{1-\beta}{4\phi}$, forcing a large $L^2$ norm for $A_{\mathcal{I}}^T(\mathbf{1}_U-\beta\mathbf{1})$ that contradicts Proposition~\ref{prop-mult-motion}(2) unless $b_t<2\alpha n$ (1); summing this isoperimetric bound over distance shells yields~(2).

Since $D(i_0)\ge2$, $2\alpha n\ge4>1=b_0$ and $2\alpha n\le n=b_L$, so $1\le t_0\le L$.

\emph{Double-counting identities.} Summing $e_Y(N_i(x),V\setminus N_i(x))$ over all $i$ and $x\in V$ counts triples $(x,u,w)$ such that $(u,w)$ is an ordered $Y$-edge and $c(x,u)\ne c(x,w)$, which equals $nk_Y\,D(i_0)=n^2k_Y\alpha$. By homogeneity the inner sum is independent of $x$, so dividing by $n^2k_Y$ gives $\sum_{i=0}^{r-1}\frac{k_i}n\Phi_Y(N_i(x))=\alpha$. Similarly, for any non-empty $\mathcal{I}\subseteq\{0,\ldots,r-1\}$, $|N_{\mathcal{I}}(x)\setminus N_{\mathcal{I}}(x')|$ takes a single value on ordered $Y$-edges $(x,x')$; summing over all $nk_Y$ ordered $Y$-edges $(x,x')$ and rewriting $c(x,u)\in\mathcal{I}\iff x\in N_{\mathcal{I}^*}(u)$ yields
\[nk_Y\,|N_{\mathcal{I}}(x)\setminus N_{\mathcal{I}}(x')|=\sum_{u\in V}e_Y\big(N_{\mathcal{I}^*}(u),V\setminus N_{\mathcal{I}^*}(u)\big)=nk_Y\,k_{\mathcal{I}^*}\Phi_Y(N_{\mathcal{I}^*}(u)),\]
so $|N_{\mathcal{I}}(x)\setminus N_{\mathcal{I}}(x')|=k_{\mathcal{I}}\,\Phi_Y(N_{\mathcal{I}^*}(u))$ (as $k_{\mathcal{I}^*}=k_{\mathcal{I}}$).

(1) Put $m:=k_{\mathcal{I}}=\beta n$ and $\phi:=\Phi_Y(N_{\mathcal{I}}(x))>0$. Applying the second identity above to $\mathcal{I}^*$ along a shortest $Y$-path from $x$ to any $y\in B_t(x)$ gives $|N_{\mathcal{I}^*}(x)\setminus N_{\mathcal{I}^*}(y)|\le tm\phi$, so $|N_{\mathcal{I}^*}(x)\cap N_{\mathcal{I}^*}(y)|-\beta m\ge m(1-\beta-t\phi)$. Set $U:=N_{\mathcal{I}^*}(x)$ ($|U|=m$); then $(A_{\mathcal{I}}^T\mathbf{1}_U)(y)=|N_{\mathcal{I}^*}(x)\cap N_{\mathcal{I}^*}(y)|$ and $\|\mathbf{1}_U-\beta\mathbf{1}\|_2^2=m(1-\beta)$. By Proposition~\ref{prop-mult-motion}(2),
\[\sum_{y\in V}\big(|N_{\mathcal{I}^*}(x)\cap N_{\mathcal{I}^*}(y)|-\beta m\big)^2=\|A_{\mathcal{I}}^T(\mathbf{1}_U-\beta\mathbf{1})\|_2^2\le\sigma_2(A_{\mathcal{I}})^2\,m(1-\beta)\le\alpha m^2(1-\beta)^2n.\]
Put $t:=\lfloor\frac{1-\beta}{4\phi}\rfloor$. If $t=0$, then $\frac{1-\beta}{4\phi}<1\le t_0$. If $t\ge1$, every $y\in B_t(x)$ contributes at least $\frac9{16}(1-\beta)^2m^2$ to the sum, forcing $b_t\le\frac{16}9\alpha n<2\alpha n$, so $t\le t_0-1$ and hence $\frac{1-\beta}{4\phi}<t+1\le t_0$.

(2) Each ball $B_t(x)$ and distance shell $S_{t+1}(x):=\{u\in V:\dist_Y(x,u)=t+1\}$ is a union of color neighborhoods $N_i(x)$ (write $S_{t+1}$ for the colors of $S_{t+1}(x)$). For $0\le t\le L-1$, every $Y$-edge leaving $B_t(x)$ enters $S_{t+1}(x)$, so~(1) applied to $B_t(x)$ gives
\[\sum_{j\in S_{t+1}}\frac{k_j}n\Phi_Y(N_j(x))\ge\frac{e_Y(B_t(x),V\setminus B_t(x))}{k_Yn}=\beta_t\Phi_Y(B_t(x))>\frac{\beta_t(1-\beta_t)}{4t_0}.\]
Summing over $0\le t\le L-1$ and applying the first double-counting identity yields $\alpha>\frac1{4t_0}\sum_{t=0}^{L-1}\beta_t(1-\beta_t)$. Finally, applying~(1) to every single color $i$ and substituting into the same identity gives $\alpha>\frac1{4t_0}\sum_i\frac{k_i}n(1-\frac{k_i}n)\ge\frac\varepsilon{4t_0}$, so $t_0>\frac\varepsilon{4\alpha}$.
\end{proof}

\subsection{Dual diameter-free bounds: non-dominant motion and dominant diameters}\label{sec-unif-dual}

We now apply Lemma~\ref{lem-ball-cover} in both regimes. In the non-dominant regime, Lemma~\ref{lem-color-isop}(2) forces the ball density $\beta_t$ to cross the interval $[\varepsilon/4,3/4]$ in few steps $s$, which Lemma~\ref{lem-ball-cover}(2) converts into a diameter-free lower bound on $D_{\min}(\mathfrak{X})$.

\begin{theorem}\label{thm-nondom-uniform}
Let $\mathfrak{X}$ be a PCC on $n$ vertices (of arbitrary rank and arbitrary constituent diameters) such that every color satisfies $k_i\le(1-\varepsilon)n$, where $0<\varepsilon\le\frac12$. Then
\[\motion(\mathfrak{X})\ge D_{\min}(\mathfrak{X})\ge\frac{\varepsilon}{102}\,n^{\,1-\ln2/\ln(3/\varepsilon)}.\]
\end{theorem}
\begin{proof}
Put $\alpha:=D_{\min}(\mathfrak{X})/n$. If $\alpha>3\varepsilon/152$ the bound holds trivially (as $3/152>1/102$), so assume $\alpha\le3\varepsilon/152$; in particular $\alpha\le\frac12$. Let $Y,L,b_t,\beta_t,t_0$ be as in Lemma~\ref{lem-color-isop}. By Lemma~\ref{lem-color-isop}(2),
\[\sum_{t=0}^{L-1}\beta_t(1-\beta_t)<4\alpha t_0,\qquad t_0>\frac{\varepsilon}{4\alpha}\ge\frac{152}{12}>12.\]
Put $T:=4/\varepsilon\ge8$, so $2\alpha\le\varepsilon/4=1/T$. Let $t_-$ be the largest $t$ with $\beta_t<1/T$ and $t_+$ the smallest $t$ with $\beta_t>\frac34$ (these exist since $\beta_0=1/n<1/T$ and $\beta_L=1$, and $t_-<t_+$). Since $\beta_{t_0-1}<2\alpha\le1/T$, we have $t_-\ge t_0-1\ge t_0/2$.

Every $t$ with $t_-<t<t_+$ satisfies $\beta_t\in[1/T,\frac34]$ and lies in $[0,L-1]$. By concavity, $\beta_t(1-\beta_t)\ge\min\{\frac1T(1-\frac1T),\frac3{16}\}\ge\frac3{4T}$ (as $T\ge4$). Putting $s:=t_+-t_-\ge1$, we obtain $s-1<\frac{16}{3}T\alpha t_0$; since $T\alpha t_0=4\alpha t_0/\varepsilon>1$, this gives $s<\frac{19}{3}T\alpha t_0$. As $T\alpha=4\alpha/\varepsilon\le3/38$, we have $s<\frac{19}{3}T\alpha t_0\le t_0/2\le t_-$, and
\[\frac{b_{t_-+s}}{b_{t_-}}=\frac{b_{t_+}}{b_{t_-}}>\frac{3n/4}{n/T}=\frac{3T}4=\frac3\varepsilon.\]
Applying Lemma~\ref{lem-ball-cover}(2) with $T_0=t_-$ and $\Lambda=3/\varepsilon$ gives $(t_-+s)/s<2\,n^{\ln2/\ln(3/\varepsilon)}$. On the other hand,
\[\frac{t_-+s}{s}>\frac{t_-}{s}>\frac{t_0/2}{\frac{19}{3}\cdot\frac4\varepsilon\cdot\alpha t_0}=\frac{3\varepsilon}{152\,\alpha},\]
so $\alpha>\frac{3\varepsilon}{304}\,n^{-\ln2/\ln(3/\varepsilon)}>\frac{\varepsilon}{102}\,n^{-\ln2/\ln(3/\varepsilon)}$.
\end{proof}

Dually, when a single undirected color $c_0$ is dominant ($K\le\varepsilon k_{c_0}$), the $t$-ball in any other constituent $X_{i,i^*}$ increases by a factor of at least $1/(2\varepsilon)$ in a single step from radius $\dist_{i,i^*}(c_0)-1$ to $\dist_{i,i^*}(c_0)$, so the same ball-covering lemma immediately bounds $\operatorname{diam}(X_{i,i^*})$.

\begin{theorem}\label{thm-dom-diam}
Let $\mathfrak{X}$ be a PCC of rank $r\ge3$ on $n$ vertices and let $c_0\ne0$ be an undirected color with $K:=n-1-k_{c_0}\le\varepsilon k_{c_0}$ ($0<\varepsilon\le\frac14$). Then for every color $i\in\{1,\ldots,r-1\}\setminus\{c_0\}$,
\[\dist_{i,i^*}(c_0)<2\,n^{\ln2/\ln(1/(2\varepsilon))},\qquad\operatorname{diam}(X_{i,i^*})\le2\,\dist_{i,i^*}(c_0).\]
\end{theorem}
\begin{proof}
Since $K\ge1$ and $k_{c_0}\ge K/\varepsilon\ge4$, we have $2k_{c_0}-n=k_{c_0}-K-1>0$, so every two vertices share a $c_0$-neighbor, giving $\operatorname{diam}(X_{i,i^*})\le2\,\dist_{i,i^*}(c_0)$. If $\dist_{i,i^*}(c_0)=1$, the bound is trivial. Otherwise put $T_0:=\dist_{i,i^*}(c_0)-1\ge1$. By coherence and minimality of $\dist_{i,i^*}(c_0)$, $B_{T_0}(x)\subseteq V\setminus N_{c_0}(x)$ while $N_{c_0}(x)\subseteq B_{T_0+1}(x)$, so $b_{T_0}\le K+1\le2\varepsilon k_{c_0}$ and $b_{T_0+1}\ge k_{c_0}$, giving $b_{T_0+1}/b_{T_0}\ge\frac1{2\varepsilon}$. Applying Lemma~\ref{lem-ball-cover}(2) with $s=1$ and $\Lambda=\frac1{2\varepsilon}$ yields $\dist_{i,i^*}(c_0)=T_0+1<2\,n^{\ln2/\ln(1/(2\varepsilon))}$.
\end{proof}

\section{Proofs of the main theorems}\label{sec-main}

We now assemble Sections~\ref{sec-dominant}--\ref{sec-uniform-tools} to prove Theorems~\ref{thm-main}, \ref{thm-uniform}, and~\ref{thm-thickness}.

\begin{proof}[Proof of Theorem~\ref{thm-main}]
Let $\mathfrak{X}$ be primitive of rank $r\ge3$ on $n\ge n_0(d)$ vertices (with constituents ordered by degree), such that every non-diagonal symmetrized constituent $X_{i,i^*}$ has undirected diameter at most $d\ge2$.
\begin{enumerate}\setlength{\itemsep}{2pt}\setlength{\parskip}{0pt}
\item \emph{Dominance.} By Lemma~\ref{lem-cc-dominant} with $\varepsilon=10^{-15}d^{-8}$, either $\motion(\mathfrak{X})\ge\frac\varepsilon{2d}n\ge\gamma(d)\,n$, or Assumption~\ref{ass-dominant} holds.
\item \emph{Geometric extraction.} By Theorem~\ref{thm-extract}, either $\motion(\mathfrak{X})\ge\frac\kappa3n$, or $\mathfrak{X}$ carries a point structure of width $2\le p\le d$ with full replacement satisfying~\eqref{eq-const}, or a point structure of width $2\le p\le d$ satisfying~\eqref{eq-const} with frozen cliques $u\mapsto A(u)$. In the frozen case, Theorem~\ref{thm-frozen} gives $\motion(\mathfrak{X})\ge n/(4p^2)$.
\item \emph{Point-structure rigidity.} In the full-replacement case, Theorem~\ref{thm-dich} gives either $\motion(\mathfrak{X})\ge n/(4p^2)$ or $\mathcal{T}=\mathcal{T}(m,k,\ell)$ with $k\ell=p\le d$, in which case Theorem~\ref{thm-sigma} forces $m=|\mathcal{P}_1|\ge10^6p^6\ge9p^2$.
\item \emph{Fission rigidity.} By Theorem~\ref{thm-fis}, either $\motion(\mathfrak{X})\ge n/(64p^2)$, or $\mathfrak{X}$ is a primitive Cameron sandwich on $\mathcal{T}(m,k,\ell)$ with $2\le k\ell\le d$.
\end{enumerate}
Every motion bound above is at least $\gamma(d)\,n$ (Appendix~\ref{sec-constants}).
\end{proof}

\begin{proof}[Proof of Theorem~\ref{thm-uniform}]
If $3\le n<e^{157}$, then $x:=\sqrt{\ln n}<13$, so $\exp(-13x)\,n=\exp(x^2-13x)<1<2\le\motion(\mathfrak{X})$. Assume now that $n\ge e^{157}$ (so $x>12.5$), order the constituents by degree, and set
\[a:=\sqrt{(\ln2)/8},\qquad d:=\lceil4e^{ax}\rceil,\qquad \varepsilon:=10^{-15}d^{-8},\qquad K:=n-1-k_{r-1}.\]
Then $4e^{ax}\le d\le5e^{ax}$, $\varepsilon<\frac14$, and $n\ge n_0(d)=(10^{15}d^8+1)^2$ (verified in Appendix~\ref{sec-constants}).

\emph{Case 1: $K>\varepsilon k_{r-1}$.} Then every color $i$ satisfies $k_i\le k_{r-1}<(1-\frac\varepsilon2)n$. Applying Theorem~\ref{thm-nondom-uniform} with $\varepsilon/2\le\frac12$ and using $\ln(6/\varepsilon)>8\ln d\ge8ax$ (so $n^{-\ln2/\ln(6/\varepsilon)}>e^{-(\ln2)x^2/(8ax)}=e^{-ax}$) gives
\[\motion(\mathfrak{X})\ge D_{\min}(\mathfrak{X})\ge\frac{\varepsilon}{204}\,n^{\,1-\ln2/\ln(6/\varepsilon)}>\frac{10^{-15}}{204\cdot5^8}\,e^{-9ax}n>e^{-13x}n,\]
where the final inequality is verified in Appendix~\ref{sec-constants}.

\emph{Case 2: $K\le\varepsilon k_{r-1}$.} Then $2k_{r-1}>n$, so color $r-1$ is undirected and $\operatorname{diam}(X_{r-1})\le2<d$. Since $\ln(1/(2\varepsilon))>8\ln d>8ax$, Theorem~\ref{thm-dom-diam} (with $c_0=r-1$) gives, for every $i\in\{1,\ldots,r-2\}$,
\[\operatorname{diam}(X_{i,i^*})\le2\,\dist_{i,i^*}(r-1)<4n^{\ln2/\ln(1/(2\varepsilon))}<4e^{(\ln2)x/(8a)}=4e^{ax}\le d.\]
Thus Assumption~\ref{ass-dominant} holds, and Steps~2--4 of the proof of Theorem~\ref{thm-main} yield either
\[\motion(\mathfrak{X})\ge10^{-16}d^{-9}n\ge10^{-16}5^{-9}e^{-9ax}n>e^{-13x}n\]
(Appendix~\ref{sec-constants}), or a primitive Cameron sandwich on some $\mathcal{T}(m,k,\ell)$ with $2\le k\ell\le d$ and $m\ge10^6(k\ell)^6\ge2k$ (whence $n=\binom{m}{k}^\ell\ge2^{k\ell}$ and $k\ell\le\log_2 n$).
\end{proof}

\begin{remark}
For $n\ge e^{157}$, the proof of Theorem~\ref{thm-uniform} actually establishes the sharper bound $\motion(\mathfrak{X})\ge 10^{-23}\exp\!\big(-2.65\sqrt{\ln n}\big)\,n$.
\end{remark}

\begin{proof}[Proof of Theorem~\ref{thm-thickness}]
By Wielandt's theorem \cite{Wielandt} (see also \cite{Babai-str-reg-2}), any permutation group of degree $n$ with minimal degree at least $\gamma n$ has thickness $O(\gamma^{-1}\log n)$. Part~(a) follows immediately from Theorem~\ref{thm-uniform}. For part~(b), every non-diagonal symmetrized constituent of a PCC of rank $r\ge3$ has undirected diameter at most $d:=r-1$; when $n\ge n_0(r-1)$, Theorem~\ref{thm-main} and Wielandt's theorem give $\theta(\Aut(\mathfrak{X}))=O(r^9\log n)$, while when $n<n_0(r-1)=O(r^{16})$, part~(a) gives $\theta(\Aut(\mathfrak{X}))\le\exp(O(\sqrt{\ln r}))=O(r^9\log n)$.
\end{proof}

\section{Polylogarithmic motion for primitive translation schemes}\label{sec-translation}

In this section we prove Theorem~\ref{thm-translation}. Recall that a \emph{translation scheme} is a coherent configuration $\mathfrak{X}=(G,c)$ on a finite abelian group $G$ (written additively) in which $c(x,y)$ depends only on $y-x$; equivalently, its color classes are $\{(x,y):y-x\in T_i\}$ for a partition $G=\{0\}\sqcup T_1\sqcup\cdots\sqcup T_{r-1}$ forming a Schur ring over $G$ (not assumed Schurian). For any self-paired color set $I=I^*$, the graph $X_I$ is the Cayley graph $\mathrm{Cay}(G,S\setminus\{0\})$ with $S=\{0\}\cup\bigcup_{i\in I}T_i=-S$, whose closed $t$-balls have size $b_t=|tS|$ (the $t$-fold sumset). When $\mathfrak{X}$ is primitive, $S$ generates $G$.

The only obstacle to a polylogarithmic bound in Section~\ref{sec-uniform-tools} is that the general ball-covering inequality (Lemma~\ref{lem-ball-cover}) bounds $T_0/s$ subpolynomially rather than logarithmically. For abelian Cayley graphs, Macaulay's theorem on Hilbert functions rules out large volume jumps ($b_{t+1}\ge3b_t$) at radii $t>\log_2 n$ and replaces Lemma~\ref{lem-ball-cover} with a logarithmic bound.

\subsection{Macaulay's theorem and ball growth in abelian Cayley graphs}

Let $R=\bigoplus_{j\ge0}R_j$ be a standard graded commutative algebra over a field (so $R_0$ is the base field and $R$ is generated as an $R_0$-algebra by $R_1$), and let $H(j):=\dim R_j$. Every integer $m\ge1$ has a unique \emph{$j$-binomial representation}
\[m=\binom{a_j}{j}+\binom{a_{j-1}}{j-1}+\cdots+\binom{a_i}{i},\qquad a_j>a_{j-1}>\cdots>a_i\ge i\ge1.\]
Put $m^{\langle j\rangle}:=\sum_{u=i}^j\binom{a_u+1}{u+1}$. By Macaulay's theorem \cite[Theorem~4.2.10]{Bruns-Herzog},
\begin{equation}\label{eq-macaulay}
H(j+1)\le H(j)^{\langle j\rangle}\qquad\text{for every }j\ge1.
\end{equation}

\begin{lemma}\label{lem-mac-ratio}
For $j\ge1$ and $m\ge1$ with $j$-binomial representation as above,
\[m^{\langle j\rangle}\le m\Big(2+\frac{a_j-j}{j+1}\Big).\]
Consequently, if $H(j+1)\ge3H(j)\ge3$, then $H(j)\ge\binom{2j+1}{j}\ge2^j$.
\end{lemma}
\begin{proof}
By Pascal's identity, $m^{\langle j\rangle}=m+\sum_{u=i}^j\binom{a_u}{u+1}$. For $i\le u<j$, we have $a_u\le a_{u+1}-1$ and hence $\binom{a_u}{u+1}\le\binom{a_{u+1}}{u+1}$; summing over $u<j$ gives at most $m$. For $u=j$, $\binom{a_j}{j+1}=\binom{a_j}{j}\frac{a_j-j}{j+1}\le m\frac{a_j-j}{j+1}$, proving the first inequality.

If $H(j+1)\ge3H(j)\ge3$, then~\eqref{eq-macaulay} gives $3\le2+\frac{a_j-j}{j+1}$, so $a_j\ge2j+1$ and $H(j)\ge\binom{a_j}{j}\ge\binom{2j+1}{j}$. Since $\binom{2j+1}{j}$ is the largest of the $2j+2$ binomial coefficients summing to $2^{2j+1}$, we have $\binom{2j+1}{j}\ge\frac{4^j}{j+1}\ge2^j$.
\end{proof}

\begin{proposition}[ball growth in abelian Cayley graphs]\label{prop-NA}
Let $G$ be a finite abelian group of order $n$, let $0\in S=-S$ generate $G$, and let $b_t=|tS|$.
\begin{enumerate}
\item If $t\ge1$ and $b_{t+1}\ge3b_t$, then $t\le\log_2 n$.
\item If $R\ge0$, $s\ge1$, and $b_{R+s}\ge9b_R$, then $R<s(\log_2 n+1)$.
\end{enumerate}
\end{proposition}
\begin{proof}
(1) Let $F_t:=\operatorname{span}_{\mathbb{Q}}(tS)\subseteq\mathbb{Q}[G]$, and consider the graded subalgebra $\mathcal{R}:=\bigoplus_{t\ge0}F_tz^t\subseteq\mathbb{Q}[G][z]$. Since $G$ is abelian, $\mathcal{R}$ is commutative; since $F_0=\mathbb{Q}$ and $F_t=F_1F_{t-1}$ (as $tS=S+(t-1)S$), $\mathcal{R}$ is standard graded. Because the elements of $G$ are linearly independent in $\mathbb{Q}[G]$, we have $\dim_{\mathbb{Q}}F_t=b_t$. Lemma~\ref{lem-mac-ratio} therefore gives $n\ge b_t\ge2^t$.

(2) Apply~(1) to $S':=sS$, which is symmetric, contains $0$, generates $G$, and has ball sizes $b'_j=b_{js}$. Set $q:=\lfloor R/s\rfloor$. Then $b'_q\le b_R$ and $b'_{q+2}\ge b_{R+s}\ge9b'_q$, so some $j\in\{q,q+1\}$ satisfies $b'_{j+1}\ge3b'_j$. If $q\ge1$, then $j\ge1$ and~(1) yields $q\le j\le\log_2 n$; if $q=0$, then $q\le\log_2 n$ trivially. Hence $R<(q+1)s\le s(\log_2 n+1)$.
\end{proof}

\subsection{Proof of Theorem~\ref{thm-translation}}

\begin{proof}[Proof of Theorem~\ref{thm-translation}]
Put $\mathsf{L}:=\log_2 n+1$ and $\alpha:=D_{\min}(\mathfrak{X})/n$, and order the non-diagonal colors by degree ($k_1\le\cdots\le k_{r-1}$), with $K:=n-1-k_{r-1}$.

\emph{Step 1: non-dominant regime.} Suppose $k_i\le(1-\varepsilon)n$ for every color $i$, where $0<\varepsilon\le1$. We claim that $\alpha\ge\varepsilon/(180\mathsf{L})$.

Since $\varepsilon/(180\mathsf{L})<\frac1{20}$, we may assume $\alpha\le\frac1{20}$. Let $Y=X_{i_0,i_0^*}$, $b_t$, $\beta_t=b_t/n$, $t_0$, and $L$ be as in Lemma~\ref{lem-color-isop}; here $Y$ is an abelian Cayley graph. For $\theta\in(0,1)$, set $r_\theta:=\min\{t:b_t\ge\theta n\}$, and put
\[R:=r_{1/10}-1,\qquad s:=r_{9/10}-r_{1/10}+1.\]
Then $b_R<n/10$ and $b_{R+s}=b_{r_{9/10}}\ge9n/10>9b_R$, so Proposition~\ref{prop-NA}(2) gives $R<s\mathsf{L}$. Each of the $s-1$ radii $t$ with $r_{1/10}\le t<r_{9/10}\le L$ satisfies $\beta_t(1-\beta_t)\ge0.09$, so Lemma~\ref{lem-color-isop}(2) yields $s-1<4\alpha t_0/0.09<45\alpha t_0$. Moreover, since $2\alpha\le\frac1{10}$, the definitions of $t_0$ and $r_{1/10}$ give $t_0\le r_{1/10}$, so
\[t_0-1\le R<\mathsf{L}(45\alpha t_0+1),\]
while $t_0>\varepsilon/(4\alpha)$ by Lemma~\ref{lem-color-isop}(2). If $45\alpha t_0\ge1$ and $t_0\ge2$, then $t_0/2\le t_0-1<90\alpha t_0\mathsf{L}$, giving $\alpha>1/(180\mathsf{L})$. If $45\alpha t_0\ge1$ and $t_0=1$, then $\alpha>\varepsilon/4$. Finally, if $45\alpha t_0<1$, then $t_0<2\mathsf{L}+1\le3\mathsf{L}$ and $\alpha>\varepsilon/(4t_0)>\varepsilon/(12\mathsf{L})$. In all cases $\alpha\ge\varepsilon/(180\mathsf{L})$.

\emph{Step 2: dominant diameters.} Suppose $1\le K\le\varepsilon k_{r-1}$ with $\varepsilon\le\frac16$. Fix any color $i\notin\{0,r-1\}$, let $Y_i=X_{i,i^*}$, and put $\delta:=\dist_{i,i^*}(r-1)$. If $\delta\ge2$, set $T_0:=\delta-1$. Since distance in $Y_i$ is determined by color, $B_{T_0}(x)\subseteq V\setminus N_{r-1}(x)$ and $N_{r-1}(x)\subseteq B_\delta(x)$, so
\[\frac{b_{T_0+1}}{b_{T_0}}\ge\frac{k_{r-1}}{K+1}\ge\frac1{2\varepsilon}\ge3.\]
Proposition~\ref{prop-NA}(1) gives $T_0\le\log_2 n$, whence $\delta\le\mathsf{L}$ in all cases. Since $2k_{r-1}>n$, any two vertices share an $(r-1)$-neighbor, so $\operatorname{diam}(Y_i)\le2\delta\le2\mathsf{L}$; also $\operatorname{diam}(X_{r-1})\le2$.

\emph{Step 3: assembly.} Put $D:=\lceil2\mathsf{L}\rceil\le3\log_2 n$ and $\varepsilon:=10^{-15}D^{-8}<\frac16$. Since $\ln n\ge180$, we have $\ln(10^{15}D^8+1)\le44.03+8\ln\log_2 n$ and $\ln n\ge88.06+16\ln\log_2 n$, so $n\ge n_0(D)=(10^{15}D^8+1)^2$.
\begin{itemize}\setlength{\itemsep}{2pt}\setlength{\parskip}{0pt}
\item If $K>\varepsilon k_{r-1}$, then every color has $k_i<(1-\frac\varepsilon2)n$. Step~1 with $\varepsilon/2$ and $\mathsf{L}\le D/2$ gives
\[\motion(\mathfrak{X})\ge D_{\min}(\mathfrak{X})\ge\frac{\varepsilon n}{360\mathsf{L}}\ge\frac{\varepsilon n}{180D}\ge5\cdot10^{-18}D^{-9}n.\]
\item Otherwise $1\le K\le\varepsilon k_{r-1}$. Step~2 bounds every non-diagonal symmetrized constituent diameter by $D$, so Theorem~\ref{thm-main} yields either $\motion(\mathfrak{X})\ge10^{-16}D^{-9}n$, or a primitive Cameron sandwich on $\mathcal{T}(m,k,\ell)$ with $2\le k\ell\le D$ (and $m\ge2k$, forcing $n=\binom{m}{k}^\ell\ge2^{k\ell}$ and hence $k\ell\le\log_2 n$).
\end{itemize}
Since $5\cdot10^{-18}D^{-9}\ge5\cdot10^{-18}\cdot3^{-9}(\log_2 n)^{-9}>10^{-22}(\log_2 n)^{-9}$, the motion bound follows, and Wielandt's theorem \cite{Wielandt} gives $\theta(\Aut(\mathfrak{X}))=O((\log n)^{10})$.
\end{proof}

\section*{Acknowledgments}
The development of the proofs in this paper was assisted by AI tools, primarily Gemini~Neon. Over the course of several weeks, building on the strategy of the rank-$4$ case~\cite{kivva-rank4}, the author worked with AI assistance through the cases of ranks $5$, $6$, and $7$, and then used AI tools to extract and generalize the common proof techniques to arbitrary rank. The paper was subsequently rewritten for better presentation of the results.

\appendix
\section{Constants and the threshold \texorpdfstring{$n_0(d)$}{n0(d)}}\label{sec-constants}

We collect the parameter dependencies and elementary inequalities used in \S\S\ref{sec-prelim}--\ref{sec-extract}, valid for every $d\ge2$ (and in particular for $d=r-1$ in fixed rank $r\ge3$).

\begin{center}
\small
\begin{tabular}{llp{7.6cm}}
\hline
Parameter & Value & Role / Bottleneck \\
\hline
$d$ & $\ge2$ & Upper bound on $\operatorname{diam}(X_{i,i^*})$ for $i\ne0$ \\
$\kappa$ & $10^{-5}d^{-2}$ & Equalization (\S\ref{sec-small}) and rounding (\S\ref{sec-maxcliques}) \\
$\varepsilon$ & $10^{-15}d^{-8}$ & Dominance threshold; bottleneck $d(200+1/\eta)\varepsilon\le\kappa/8$ in Theorem~\ref{thm-caseII} \\
$\zeta$ & $32\varepsilon$ ($p=2$) or $32d\varepsilon$ & Point-structure defect in~\eqref{eq-const}: $\zeta\le10^{-6}d^{-6}$ \\
$n_0(d)$ & $(10^{15}d^8+1)^2$ & Forces $K\ge\sqrt n-1\ge1/\varepsilon$ (Lemma~\ref{lem-cc-param}) \\
$\gamma(d)$ & $10^{-16}d^{-9}$ & Motion bound ($\le\min\{\frac\varepsilon{2d},\frac13,\frac\kappa3,\frac1{64d^2}\}$) \\
\hline
\end{tabular}
\end{center}

Every inequality used in the proofs follows directly from $d\ge2$ and $\varepsilon=10^{-15}d^{-8}=10^5\kappa^4$:
\[\zeta\le3.2\cdot10^{-14}d^{-7}\le10^{-6}d^{-6},\qquad\frac\kappa3+2\sqrt{\varepsilon}+408d^2\varepsilon\le\frac\kappa2,\]
and, with $\eta=\kappa/(64d^3)$ as in Theorem~\ref{thm-caseII} (so $d\varepsilon/\eta=64d^4\varepsilon/\kappa=6.4\cdot10^{-9}d^{-2}$),
\begin{equation}\label{eq-eps}
d\Big(200+\frac1\eta\Big)\varepsilon\le\frac\kappa8,\qquad201d\varepsilon<\frac\kappa{32d^2},\qquad\varepsilon\le\frac\kappa{10^4d^2}.
\end{equation}
In Lemma~\ref{lem-heavy}(2), $\frac\kappa{1024d^4}>9\cdot10^{-9}d^{-6}>6\varepsilon$, which with $\mu\le\varepsilon K$ and $K\ge1/\varepsilon$ gives $h>6\varepsilon K\ge3\mu+3$. In \S\ref{sec-small}, since $\kappa\le2.5\cdot10^{-6}$ and $2\sqrt\varepsilon<2\cdot10^{-9}$, we have $\eta_0=\frac{2\kappa}3+2\sqrt{\varepsilon}<1.7\cdot10^{-6}$, $\eta_1=2\eta_0+426\varepsilon<3.5\cdot10^{-6}$, and $12(2\eta_0+\sqrt{2\eta_1})<0.033<1/24$, so $k_{S\setminus B'}\le K/24$. In Section~\ref{sec-ps}, since $2\le p\le d$, we have $(p+d)^2\le4d^2$ and $(2d+1)^2\le\frac{25}4d^2$, so~\eqref{eq-const} ($\zeta\le10^{-6}d^{-6}$) implies $10^5p^4(p+d)^2\zeta<1$, $\zeta\le\frac1{1000p^4(2d+1)^2}$, and $\zeta\le\frac1{10^5p^6}$; in particular $\zeta p\le10^{-3}/p^2$, $\zeta p<\frac18$, $40\zeta p^4<\frac14$, and $304\zeta p^4(2d+1)^2<1$. The motion bounds produced by the stages are $\frac{\varepsilon}{2d}$, $\frac13$, $\frac\kappa3$, $\frac1{4p^2}$, and $\frac1{64p^2}$ ($2\le p\le d$); the smallest is $\frac{\varepsilon}{2d}=5\cdot10^{-16}d^{-9}>10^{-16}d^{-9}=\gamma(d)$. Finally, for $n\ge n_0(d)$ under Assumption~\ref{ass-dominant}, Lemma~\ref{lem-cc-param} gives $\mu\ge1$, $\operatorname{diam}(\Gamma)=2$, and $K\ge\sqrt n-1\ge1/\varepsilon$, which yields~\eqref{eq-mu-absorb} ($\mu+1\le2\varepsilon K=2\cdot10^{-10}\kappa d^{-6}K$), covers every lower bound on $K$ used in \S\S\ref{sec-dominant}--\ref{sec-extract}, and via~\eqref{eq-const} yields $|Y|\ge10^6p^6\ge9p^2$ and $|\mathrm{Pen}(A)|>10^5p^5$ in Theorem~\ref{thm-sigma}.

For Theorem~\ref{thm-uniform}, when $n\ge e^{157}$ we have $x=\sqrt{\ln n}>12.5$, $a=\sqrt{(\ln2)/8}$ ($8a<2.355$ and $9a<2.65$), and $d=\lceil4e^{ax}\rceil\le5e^{ax}$, so $\ln(10^{15}d^8+1)\le\ln(2\cdot10^{15}\cdot5^8)+8ax<48.12+2.355x$; since $x^2\ge96.24+4.71x$ for $x\ge12.5$, this gives $n\ge n_0(d)=(10^{15}d^8+1)^2$. Moreover, both $\frac{10^{-15}}{204\cdot5^8}$ and $10^{-16}5^{-9}$ exceed $10^{-23}>e^{-53}$, so both Case~1 and Case~2 give $\motion(\mathfrak{X})>e^{-53-2.65x}n>e^{-13x}n$ for $x>12.5$.

\bibliographystyle{siam}
\bibliography{references}

\end{document}